\documentclass[12pt]{amsart}
\usepackage[top=3cm,bottom=3cm,outer=2cm,inner=2cm,marginpar=1.5cm]{geometry}

\usepackage{amsmath, amssymb, amsfonts, url, color}
\usepackage[colorlinks=true, linkcolor=blue, citecolor=purple, urlcolor=lightgray]{hyperref}	
\usepackage{newpxtext} 
\usepackage{verbatim}
\usepackage{kotex}
\usepackage{tikz-cd}
\usepackage{mathtools}
\usepackage{mathrsfs} 
\usepackage{color}
\usepackage{multirow, url}
\usepackage{tikz}
\usetikzlibrary{shapes.geometric, arrows}
\usetikzlibrary{shapes}
\usepackage{xcolor}
\usepackage[normalem]{ulem}  
\usepackage{pb-diagram,pb-xy}
\usepackage[all]{xy}
\usepackage{tikz}
\usepackage{subcaption}
\usetikzlibrary{positioning, arrows.meta}

\tikzset{
    startstop/.style={
        rectangle,
        rounded corners,
        minimum width=3cm,
        minimum height=1cm,
        text centered,
        draw=black,
    },
    arrow/.style={
        thick,
        ->,
        >=Stealth
    }
}

\newtheorem{theorem}{Theorem}[section]
\newtheorem{lemma}[theorem]{Lemma}
\newtheorem{proposition}[theorem]{Proposition}
\newtheorem{corollary}[theorem]{Corollary}
\newtheorem*{remark*}{Remark}

\numberwithin{equation}{section}

\theoremstyle{definition}
\newtheorem{definition}[theorem]{Definition}

\newtheorem*{question*}{Question}
\newtheorem{example}[theorem]{Example}
\newtheorem{remark}[theorem]{Remark}
\newtheorem{convention}[theorem]{Convention}

\newtheorem{thmx}{Theorem}

\makeatletter
\newcommand{\ie}{\emph{i.e.}\@ifnextchar.{\!\@gobble}{}}
\newcommand{\eg}{\emph{e.g.}\@ifnextchar.{\!\@gobble}{}}
\newcommand{\etc}{etc\@ifnextchar.{}{.\@}}

\makeatother

\newcommand{\R}{\mathbb{R}}
\newcommand{\C}{\mathbb{C}}
\newcommand{\Z}{\mathbb{Z}}

\def\mcal{\mathcal}

\definecolor{lightskyblue}{rgb}{0.53, 0.81, 0.98}
\definecolor{lightgreen}{rgb}{0.56, 0.93, 0.56}
\definecolor{unmellowyellow}{rgb}{1.0, 1.0, 0.4}
\definecolor{darkgreen}{rgb}{0.0, 0.2, 0.13}
\definecolor{carnationpink}{rgb}{1.0, 0.65, 0.79}
\definecolor{chromeyellow}{rgb}{1.0, 0.65, 0.0}
\definecolor{champagne}{rgb}{0.97, 0.91, 0.81}
\newcommand{\git}{\mathbin{/\mkern-6mu/}}

\title[Maximal torus actions on Gelfand--Zeitlin systems]{Maximal torus actions on Gelfand--Zeitlin systems}

\author{Jinju Choi}
\address{Department of Mathematics, Pusan National University, Busan, Republic of Korea}
\email{jinju7845@gmail.com}

\author{Yoosik Kim}
\address{Department of Mathematics and Institute of Mathematical Science, Pusan National University, Busan, Republic of Korea}
\email{yoosik@pusan.ac.kr}


\subjclass[2020]{}

\thanks{This research was supported by the National Research Foundation of Korea (NRF) grant funded by the Korea government (MSIT) (RS-2025-16069532 and RS-2020-NR049535).}

\begin{document}
	
\begin{abstract}
We describe the maximal torus action on the fibers of the Gelfand--Zeitlin system. In particular, we provide a combinatorial algorithm describing this maximal torus action on the direct product decompositions of these fibers constructed by Carlson--Lane \cite{CL21}. As an application, we develop methods for describing the topology of fibers of the residual completely integrable systems on weight varieties. For Grassmannians of two dimensional subspaces, we recover Bouloc's description~\cite{Bou18} on the topology of fibers of caterpillar bending systems via the Gelfand--MacPherson correspondence.
\end{abstract}

\maketitle
		
\tableofcontents

\section{Introduction}

In~\cite{GM82}, Gelfand and MacPherson relate projective linear group orbits of spanning configurations of $n$ points in $\mathbb{CP}^{k-1}$ to torus orbits in the corresponding open subset of $\mathrm{Gr}(k,\mathbb{C}^n)$. In terms of GIT quotients, as formulated by Kapranov~\cite{Kap93}, this correspondence asserts that the quotient of $(\C P^{k-1})^n$ by the diagonal $\mathrm{SL}(k, \C)$-action is isomorphic to the quotient of the Grassmannian $\mathrm{Gr}(k, \C^n)$ by the maximal torus of $\mathrm{SL}(n, \C)$ for compatible choices of linearizations.

The Gelfand--MacPherson correspondence can also be expressed in terms of symplectic reductions$\colon$ for compatible choices of symplectic forms and moment-map levels, the symplectic reduction $(\C P^{k-1})^n \git  \mathrm{SU}(k)$ is isomorphic to the symplectic reduction $\mathrm{Gr}(k, \C^n) \git \mathrm{T}$ where $\mathrm{T}$ denotes the maximal torus of $\mathrm{SU}(n)$. In particular, when $k=2$, the symplectic reduction $(\C P^{1})^n \git  \mathrm{SU}(2)$ can be identified with the symplectic reduction of $(\mathrm{S}^2)^n$ by the diagonal $\mathrm{SO}(3)$-action. The latter admits a geometric interpretation as the moduli space of $n$-gons in the Euclidean space $\R^3$ modulo orientation-preserving isometries. Kapovich--Millson~\cite{KM96} and Klyachko~\cite{Kly94} introduced bending flows on this moduli space, which rotate one part of the polygon about a diagonal while keeping the other part fixed. Moreover, the length functions of the diagonals in a triangulation define a completely integrable system, known as the \emph{bending system}. Flaschka and Millson~\cite{FM05} generalized the bending Hamiltonian flows to arbitrary $k$.
			 
The Grassmannian can be realized as a coadjoint $\mathrm{U}(n)$-orbit $\mathcal{O}$, which can be identified with the space of Hermitian matrices having a prescribed spectrum of eigenvalues. The coadjoint action of $\mathrm{U}(n)$ on $\mathcal{O}$ is given by conjugation and induces an action of its maximal torus on $\mathcal{O}$. The coadjoint orbit $\mathcal{O}$ carries a completely integrable system constructed via Thimm's method in \cite{Thi81, GS83b}, known as the \emph{Gelfand--Zeitlin} (GZ for short) \emph{system}. In~\cite{GS83a}, Guillemin and Sternberg showed that each component of the GZ system generates a Hamiltonian circle action on the smooth locus. In particular, the effective torus action induced by the coadjoint $\mathrm{U}(n)$-action is a subtorus action of the Hamiltonian torus action generated by the GZ system. Moreover, each fiber is invariant under the torus action. 

Symplectic reductions of Grassmannians, and more generally of partial flag varieties, by a maximal torus are known as weight varieties and were studied by Knutson~\cite{Knu96}. The Gelfand--MacPherson correspondence extends to the associated completely integrable systems as shown in~\cite{HK97, FM05}. More precisely, the residual completely integrable systems on the symplectic reduction of a coadjoint orbit by the maximal torus coincide with the corresponding bending systems. From this perspective, it is important to understand the maximal torus actions on the GZ systems not only for studying the residual completely integrable systems on weight varieties but also for understanding the corresponding bending systems on GIT quotients of configuration spaces in projective spaces.

The main purpose of this paper is to describe the maximal torus action on the GZ system on partial flag manifolds and to investigate applications of this description.

The GZ system shares several features with the moment map of a symplectic toric manifold. Its image is a convex polytope, called the GZ polytope. On its smooth regular locus, the components of the GZ system form a collection of action variables. In particular, the fiber over any point in the interior of the GZ polytope is a Lagrangian torus orbit. 

In contrast, fibers over boundary points of the GZ polytope can have more complicated topology. Each such fiber is a smooth isotropic submanifold and is Lagrangian in certain cases. The topology of the fibers of the GZ system $\Phi$ has been studied in~\cite{CKO20, BMZ18, CL21}. In particular, the topology of GZ fibers is closely related to the combinatorics of the associated ladder diagram $\Gamma$ and each GZ fiber admits an iterated bundle structure as described in \cite{CKO20}. Building on this bundle structure, Carlson and Lane \cite{CL21} described GZ fibers in terms of balanced products, providing an explicit and convenient framework for studying their topology.

We briefly outline the underlying combinatorial procedure based on the description of Carlson and Lane; a more detailed procedure will be given in Section~\ref{sec_gzfibersproductspaces}. For each point $\mathbf{u}$ in the GZ polytope $\Delta = \Phi(\mathcal{O})$, there is a unique face $f$ of $\Delta$ whose relative interior contains $\mathbf{u}$. By \cite{ACK18}, this face determines an admissible diagram $\Gamma_f$ of $\Gamma$. The admissible diagram $\Gamma_f$ decomposes $\Gamma$ into blocks $\mathsf{B}_1, \dots, \mathsf{B}_\sigma$. Each block $\mathsf{B}_j$ determines a corresponding balanced product $\mathcal{F}(\mathsf{B}_j)$ consisting of unitary groups. Moreover, the GZ fiber over $\mathbf{u}$ is diffeomorphic to the product of these balanced products,
\begin{equation}\label{equ_diffeomorphismGZs}
\Phi^{-1}(\mathbf{u}) \simeq \mathcal{F}(\mathsf{B}_1) \times \dots \times \mathcal{F}(\mathsf{B}_\sigma).
\end{equation}

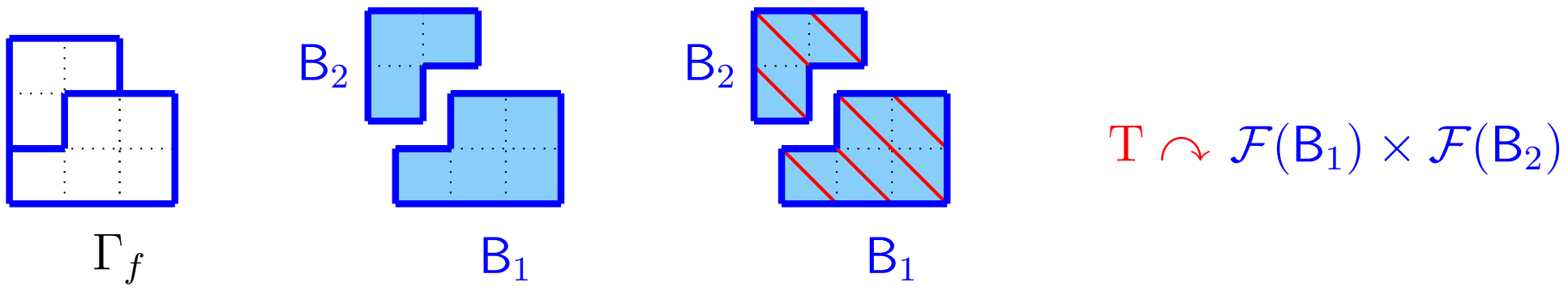
\begin{figure}[h]
\begin{center}
\vspace{0.1cm}
\begin{tikzpicture}[scale=0.45]

\def\temp{0}
\draw[thin, dotted] (0+\temp,0) grid (2+\temp,3);
\draw[thin, dotted] (2+\temp,0) grid (3+\temp,2);

\node at (2+\temp, -1) {$\Gamma_{f}$};




\draw[blue, ultra thick] (0+\temp,0) -- (0+\temp,3);
\draw[blue, ultra thick] (0+\temp,3) -- (2+\temp,3);
\draw[blue, ultra thick] (1+\temp,2) -- (3+\temp,2);
\draw[blue, ultra thick] (1+\temp,1) -- (1+\temp,2);
\draw[blue, ultra thick] (2+\temp,2) -- (2+\temp,3);
\draw[blue, ultra thick] (0+\temp,1) -- (1+\temp,1);
\draw[blue, ultra thick] (0+\temp,1) -- (1+\temp,1);
\draw[blue, ultra thick] (3+\temp,0) -- (3+\temp,2);
\draw[blue, ultra thick] (0+\temp,0) -- (3+\temp,0);

\def\temp{7}
\def\tempa{0.5}

\fill[lightskyblue] (0+\temp-\tempa,1+\tempa) rectangle (1+\temp-\tempa,3+\tempa);
\fill[lightskyblue] (1+\temp-\tempa,2+\tempa) rectangle (2+\temp-\tempa,3+\tempa);

\fill[lightskyblue] (1+\temp,0) rectangle (3+\temp,2);
\fill[lightskyblue] (0+\temp,0) rectangle (1+\temp,1);

\draw[thin, dotted] (1+\temp,0) grid (3+\temp,2);
\draw[thin, dotted] (0+\temp-\tempa, 2+\tempa) -- (1+\temp-\tempa, 2+\tempa);
\draw[thin, dotted] (0+\temp+\tempa, 2+\tempa) -- (0+\temp+\tempa, 3+\tempa);

\node[blue] at (2+\temp, -1) {$\mathsf{B}_1$};
\node[blue] at (-1.3+\temp, 2.5) {$\mathsf{B}_2$};




\draw[blue, ultra thick] (0+\temp,0) -- (0+\temp,1);
\draw[blue, ultra thick] (1+\temp,2) -- (3+\temp,2);
\draw[blue, ultra thick] (1+\temp,1) -- (1+\temp,2);
\draw[blue, ultra thick] (0+\temp,1) -- (1+\temp,1);
\draw[blue, ultra thick] (0+\temp,1) -- (1+\temp,1);
\draw[blue, ultra thick] (3+\temp,0) -- (3+\temp,2);
\draw[blue, ultra thick] (0+\temp,0) -- (3+\temp,0);

\draw[blue, ultra thick] (0+\temp-\tempa,1+\tempa) -- (0+\temp-\tempa,3+\tempa);
\draw[blue, ultra thick] (0+\temp-\tempa,3+\tempa) -- (2+\temp-\tempa,3+\tempa);
\draw[blue, ultra thick] (0+\temp-\tempa,1+\tempa) -- (1+\temp-\tempa,1+\tempa);
\draw[blue, ultra thick] (1-\tempa+\temp,1+\tempa) -- (1-\tempa+\temp,2+\tempa);
\draw[blue, ultra thick] (1+\temp-\tempa,2+\tempa) -- (2+\temp-\tempa,2+\tempa);
\draw[blue, ultra thick] (2-\tempa+\temp,2+\tempa) -- (2-\tempa+\temp,3+\tempa);

\def\temp{14}
\def\tempa{0.5}

\fill[lightskyblue] (0+\temp-\tempa,1+\tempa) rectangle (1+\temp-\tempa,3+\tempa);
\fill[lightskyblue] (1+\temp-\tempa,2+\tempa) rectangle (2+\temp-\tempa,3+\tempa);

\fill[lightskyblue] (1+\temp,0) rectangle (3+\temp,2);
\fill[lightskyblue] (0+\temp,0) rectangle (1+\temp,1);

\draw[thin, dotted] (1+\temp,0) grid (3+\temp,2);
\draw[thin, dotted] (0+\temp-\tempa, 2+\tempa) -- (1+\temp-\tempa, 2+\tempa);
\draw[thin, dotted] (0+\temp+\tempa, 2+\tempa) -- (0+\temp+\tempa, 3+\tempa);

\node[blue] at (2+\temp, -1) {$\mathsf{B}_1$};
\node[blue] at (-1.3+\temp, 2.5) {$\mathsf{B}_2$};




\draw[red, thick] (0+\temp,1) -- (1+\temp,0);
\draw[red, thick] (1+\temp,1) -- (2+\temp,0);
\draw[red, thick] (1+\temp,2) -- (3+\temp,0);
\draw[red, thick] (2+\temp,2) -- (3+\temp,1);

\draw[red, thick] (0+\temp-\tempa,2+\tempa) -- (1+\temp-\tempa,1+\tempa);
\draw[red, thick] (0+\temp-\tempa,3+\tempa) -- (1+\temp-\tempa,2+\tempa);
\draw[red, thick] (1+\temp-\tempa,3+\tempa) -- (2+\temp-\tempa,2+\tempa);

\draw[blue, ultra thick] (0+\temp,0) -- (0+\temp,1);
\draw[blue, ultra thick] (1+\temp,2) -- (3+\temp,2);
\draw[blue, ultra thick] (1+\temp,1) -- (1+\temp,2);
\draw[blue, ultra thick] (0+\temp,1) -- (1+\temp,1);
\draw[blue, ultra thick] (0+\temp,1) -- (1+\temp,1);
\draw[blue, ultra thick] (3+\temp,0) -- (3+\temp,2);
\draw[blue, ultra thick] (0+\temp,0) -- (3+\temp,0);

\draw[blue, ultra thick] (0+\temp-\tempa,1+\tempa) -- (0+\temp-\tempa,3+\tempa);
\draw[blue, ultra thick] (0+\temp-\tempa,3+\tempa) -- (2+\temp-\tempa,3+\tempa);
\draw[blue, ultra thick] (0+\temp-\tempa,1+\tempa) -- (1+\temp-\tempa,1+\tempa);
\draw[blue, ultra thick] (1-\tempa+\temp,1+\tempa) -- (1-\tempa+\temp,2+\tempa);
\draw[blue, ultra thick] (1+\temp-\tempa,2+\tempa) -- (2+\temp-\tempa,2+\tempa);
\draw[blue, ultra thick] (2-\tempa+\temp,2+\tempa) -- (2-\tempa+\temp,3+\tempa);

\def\temp{20}
\def\tempa{0.5}

\node[red, ultra thick] at (1+\temp, 1.1) {$\mathrm{T} \curvearrowright \,\,$};
\node[blue, ultra thick] at (5+\temp, 1) {$\,\, \mathcal{F}(\mathsf{B}_1) \times \mathcal{F}(\mathsf{B}_2)$};

\end{tikzpicture}
\end{center}
\caption{The procedure for describing the maximal torus action on fibers}\label{fig_outline}
\end{figure}

The first main theorem of this paper describes the maximal torus $\mathrm{T}$-action with respect to the above product decomposition. The induced $\mathrm{T}$-action on each factor $\mathcal{F}(\mathsf{B}_j)$ can be determined combinatorially by examining the intersections of the diagonals with the corresponding block. More precisely, we identify circle actions arising from the maximal torus actions on the unitary groups in the balanced products. These circle actions are realized as row and column actions associated with diagonals along which the number of lattice points increases or decreases. Figure~\ref{fig_outline} illustrates this procedure and the details are given in Section~\ref{sec_maxtorusactGZfibers}.

\begin{thmx}[Theorem~\ref{torus-action-on-the-factor}]
For each block $\mathsf{B}_j$, there is a $\mathrm{T}$-action on $\mathcal{F}(\mathsf{B}_j)$ determined combinatorially by the block $\mathsf{B}_j$ such that the diffeomorphism in~\eqref{equ_diffeomorphismGZs} is $\mathrm{T}$-equivariant.
\end{thmx}

We next discuss an application of this theorem to weight varieties, which carry residual completely integrable systems. Since the $\mathrm{T}$-action on each factor in the product decomposition is simpler to describe than that on $\Phi^{-1}(\mathbf{u})$, we can study the topology of the fibers of the residual completely integrable system.

In this paper, we develop methods to understand the topology of these quotients by establishing propositions and illustrating them with examples.  We focus on the cases of $\mathrm{Gr}(2,n)$ and $\mathcal{F}\ell(1,2,n)$. Under the assumption that the induced effective torus action on the fiber is free, we show that the quotient is diffeomorphic to a product of $\mathrm{SO}(3)$, $S^2$, and $S^1$, and we give a combinatorial algorithm for determining the number of factors of each type.

\begin{thmx}[Theorem~\ref{theorem_main} and Corollary~\ref{corollary_main}]
Let $\mathcal{O}$ be the coadjoint orbit through the diagonal matrix with diagonal entries 
$$
\lambda = (\lambda_1 \geq \lambda_2 > \lambda_3 = \dots = \lambda_n)
$$ 
so that $\mathcal{O}$ is diffeomorphic to either $\mathrm{Gr}(2, n)$ or $\mathcal{F}\ell(1,2, n)$.
Let $\Phi \colon \mathcal{O} \to \R^{\dim_\C \mathcal{O}}$ be the Gelfand--Zeitlin system and $\mathrm{T}_\mathrm{eff} \coloneqq (\mathrm{S}^1)^n / \mathrm{diag}(S^1)$.
If the induced $\mathrm{T}_\mathrm{eff}$-action on the fiber $\Phi^{-1}(\mathbf{u})$ is free, then the quotient by this action is diffeomorphic to a product of the form
	\begin{equation}\label{equ_describefibers}
		\Phi^{-1}(\mathbf{u})/ \mathrm{T}_\mathrm{eff} \simeq \mathrm{SO}(3)^{\#_3} \times (\mathrm{S}^2)^{\#_2} \times (\mathrm{S}^1)^{\#_1}
	\end{equation}
where each exponent $\#_j$ can be determined combinatorially.
\end{thmx}

For $\mathrm{Gr}(2,n)$, Hausmann--Knutson~\cite{HK97} identify the residual GZ system with the caterpillar bending system. Thus, in the free-action setting,~\eqref{equ_describefibers} recovers Bouloc's description \cite{Bou18} of the corresponding caterpillar bending fibers. His approach analyzes these fibers through their polygonal representatives.

We also note that two diffeomorphic fibers may have quotients with different diffeomorphism types. A wider variety of topological spaces can arise as fibers of the residual completely integrable systems. Moreover, by considering actions of subtori, the quotient yields a broader range of possible fiber topologies. It would be interesting to classify their diffeomorphism types. Such a classification may also be useful for constructing local models.

The paper is organized as follows. In Section~\ref{sec_preliminaries}, we review the Gelfand--Zeitlin systems on coadjoint orbits and several descriptions of their fibers. In Section~\ref{sec_maximtaltorusGZsystem}, we define the maximal torus action on each of these descriptions and describe the induced action on the product of balanced products. In Section~\ref{sec_topquoGZfibers}, we establish several propositions for determining the diffeomorphism types of the quotients. Finally, in Section~\ref{section_topologybendingGM}, we describe the topology of the quotients of fibers when the coadjoint orbit is $\mathrm{Gr}(2,n)$ or $\mathcal{F}\ell(1,2,n)$.


\subsection*{AI disclosure}

The authors used AI-assisted tools to improve the language and exposition of the manuscript and to assist with proofreading. The initial draft was written by the authors, and no AI-assisted tools were used in the development of the mathematical ideas, results, or proofs. The authors take full responsibility for the content of the manuscript.

\section{Gelfand--Zeitlin systems and Gelfand--Zeitlin fibers}\label{sec_preliminaries}

	In this section, we review coadjoint orbits, the Gelfand--Zeitlin systems defined on them, and several descriptions of their fibers.

\subsection{Torus actions on coadjoint orbits}

Let $\mathrm{G} = \mathrm{U}(n)$ be the unitary group of degree $n$ and let $\mathfrak{g} = \mathfrak{u}(n)$ be its Lie algebra. The coadjoint action $\operatorname{Ad}^{*} \colon \mathrm{G} \times \mathfrak{g}^* \to \mathfrak{g}^*$ is defined by
$$
\operatorname{Ad}^{*} (g, \xi)(X) = \xi(\operatorname{Ad}_{g^{-1}}(X)) = \xi(g^{-1}Xg) \,\, \mbox{for $X \in \mathfrak{g}$}.
$$
We identify $\mathfrak{g}^{*}$ with the space $\mathcal{H}_n$ of $(n \times n)$ Hermitian matrices via the linear isomorphism
$$
\phi \colon \mathcal{H}_n \longrightarrow \mathfrak{g}^{*} \quad \mbox{given by $\phi(H)(X) = \operatorname{tr}(iHX)$ \,\, \mbox{for $H \in \mathcal{H}_n, X \in \mathfrak g$}.}
$$
Let $\mathrm{G}$ act on $\mathcal{H}_n$ by conjugation. Then the map $\phi$ is $\mathrm{G}$-equivariant and hence the coadjoint action on $\mathfrak{g}^{*}$ can be identified with the conjugation action on $\mathcal H_n$.

Let $\lambda=\lambda^{(n)}=(\lambda_1, \dots, \lambda_n)$ be a non-increasing sequence of real numbers of the form
\begin{equation}\label{equ_nonincresingseq}
	\lambda_{1} = \dots = \lambda_{n_1} >  \lambda_{n_1 +1} = \dots = \lambda_{n_2 } > \dots > \lambda_{n_{\upsilon-1}+1}= \dots = \lambda_{n_\upsilon} > \lambda_{n_\upsilon +1} = \dots =  \lambda_{n}. 
\end{equation}
As every Hermitian matrix is unitarily diagonalizable, under the above identification, every coadjoint orbit contains a diagonal matrix $\operatorname{diag}(\lambda)$ for some $\lambda = (\lambda_1, \dots, \lambda_n)$ of the form~\eqref{equ_nonincresingseq}. We denote by $\mathcal{O}_\lambda$ the coadjoint orbit through $\phi(\operatorname{diag}(\lambda)) \in \mathfrak{g}^{*}$, which is identified with	
$$
\mathcal{O}_{\lambda} = \left\{ g \, \operatorname{diag}(\lambda) \, g^{-1} \mid g \in \mathrm{G} \right\} \subseteq \mathcal{H}_n .
$$
The coadjoint orbit $\mathcal{O}_\lambda$ is a symplectic manifold equipped with the $\mathrm{G}$-invariant Kirillov--Kostant--Souriau symplectic form. Note that $\mathcal{O}_\lambda$ is isomorphic to the partial flag variety $\mathcal{F}\ell(n_1, n_2, \dots, n_\upsilon, n)$.

The coadjoint action on $\mathcal{O}_\lambda$ is a Hamiltonian $\mathrm{G}$-action whose moment map is the inclusion
$$
\iota \colon \mathcal{O}_\lambda \longrightarrow \mathfrak{g}^* \simeq \mathcal{H}_n.
$$
We consider the diagonal maximal torus action on $\mathcal{O}_{\lambda}$ induced by the coadjoint $\mathrm{G}$-action. Let
\begin{equation}\label{equ_maximaltorusinG}
	\mathrm{T} \coloneqq \left\{ \mathrm{diag}\bigl(e^{\sqrt{-1} \theta_1}, \dots, e^{\sqrt{-1} \theta_n}\bigr) \mid \theta_1, \dots, \theta_n \in \R \right\} \simeq (\mathrm{S}^1)^n
\end{equation}
be the diagonal maximal torus of $G$. For simplicity, we write
\begin{equation}\label{equ_defDboldtheta}
	D_{\boldsymbol{\theta}} \coloneqq \mathrm{diag} \left( e^{\sqrt{-1} \theta_1}, \dots, e^{\sqrt{-1} \theta_n} \right) \,\, \mbox{where $\boldsymbol{\theta} = (\theta_1, \dots, \theta_n)$}.
\end{equation}
The induced $\mathrm{T}$-action on $\mathcal{O}_\lambda$ is given by
\begin{equation}\label{equ_Taction}
	\mathrm{T} \times \mathcal O_\lambda \longrightarrow \mathcal O_\lambda,\qquad (D_{\boldsymbol{\theta}}, A) \longmapsto D_{\boldsymbol{\theta}} \, A \, D_{\boldsymbol{\theta}}^{-1}.
\end{equation}
This $\mathrm{T}$-action is a Hamiltonian action whose moment map is obtained by the composition
$$
\mu_\mathrm{T} \colon \mathcal{O}_\lambda \overset{\iota}{\longrightarrow} \mathfrak{g}^* \longrightarrow \mathfrak{t}^* \simeq \R^n
$$
where $\mathfrak{g}^* \to \mathfrak{t}^*$ is the natural projection. 
We identify $\mathfrak{t}^* \simeq \R^n$ in such a way that the projection $\mathcal{H}_n \simeq \mathfrak{g}^* \to \mathfrak{t}^* \simeq \R^n$ is given by taking the diagonal entries of an input Hermitian matrix.
Hence the moment map for the induced $\mathrm{T}$-action is explicitly written as
\begin{equation}\label{equ_muT1st}
\mu_\mathrm{T} \colon \mathcal{O}_\lambda \longrightarrow \R^n, \quad  \mu_\mathrm{T}(A) = (a_{1,1}, \cdots, a_{n,n}) \in \R^n \,\, \text{ for } A = (a_{r,s})_{1 \leq r, s \leq n} \in \mathcal O_\lambda.
\end{equation}
	
\subsection{The Gelfand--Zeitlin systems and polytopes}
	The coadjoint orbit $\mathcal{O}_\lambda$ carries the Gelfand--Zeitlin completely integrable system
$$
	\Phi_\lambda \colon \mathcal{O}_\lambda \longrightarrow \R^{\dim_{\C} \mathcal{O}_\lambda}
$$
constructed via Thimm's method in \cite{Thi81, GS83b}, which we now recall. For each $A \in \mathcal{O}_\lambda$ and $1 \le j \le n$, we denote by $A^{(j)}$ the $(j \times j)$ leading principal submatrix of $A$. For $1 \leq i \leq j$, define
$$
	\Phi_i^{(j)} \colon \mathcal{O}_\lambda \longrightarrow \mathbb{R}
$$
to be the $i$-th largest eigenvalue of the submatrix $A^{(j)}$ of $A \in \mathcal{O}_\lambda$ counted with multiplicity. Note that $A^{(n)} = A$ and hence $\Phi^{(n)}_i$ is the constant function with value $\lambda_i$ for $1 \leq i \leq n$.	
	
\begin{definition}
The \emph{Gelfand--Zeitlin system} is the map
$$
\Phi_\lambda \colon \mathcal{O}_\lambda \longrightarrow \R^{\dim_{\C} \mathcal{O}_\lambda}, 
$$
whose components are all the nonconstant functions $\Phi_i^{(j)}$ where $1\leq j \leq n$ and $1 \leq i \leq j$.
\end{definition}
There is an open dense subset of $\mathcal{O}_\lambda$ on which all components of $\Phi_\lambda$ are smooth, pairwise Poisson-commuting, and have linearly independent differentials. In this sense, $\Phi_\lambda$ is a completely integrable system. By the min--max principle, the eigenvalues of the successive leading principal submatrices satisfy the interlacing inequalities
\begin{equation}\label{equ_interlacingine}
	\Phi^{(j+1)}_{i} \geq \Phi^{(j)}_{i} \geq \Phi^{(j+1)}_{i+1} \quad \text{for all } 1 \le j \le n-1 \text{ and } 1 \le i \le j.
\end{equation}
Indeed, the image of $\mathcal{O}_\lambda$ under $\Phi_{\lambda}$ is the polytope determined by the inequalities~\eqref{equ_interlacingine}. This polytope is called the \emph{Gelfand--Zeitlin polytope} and is denoted by $\Delta_{\lambda}$.
	
Since the moment map $\mu_\mathrm{T}$ for the $\mathrm{T}$-action in~\eqref{equ_muT1st} is given by the diagonal entries of $A \in \mathcal{O}_\lambda$, it can be expressed in terms of the Gelfand--Zeitlin coordinates as follows.
	
\begin{proposition}\label{proposition-momentmapGZ}
	The moment map $\mu_\mathrm{T} \colon \mathcal{O}_\lambda \to \mathbb{R}^n$ for the \(\mathrm{T}\)-action on \(\mathcal{O}_\lambda\) is given by
$$
\mu_\mathrm{T} = \left( \Phi_1^{(1)}, \; \sum_{i=1}^{2}\Phi_i^{(2)}- \Phi_1^{(1)}, \; \dots, \; \sum_{i=1}^{n}\Phi_i^{(n)}-\sum_{i=1}^{n-1}\Phi_i^{(n-1)} \right).
$$
\end{proposition}

All eigenvalue functions are $\mathrm{T}$-invariant and each fiber $\Phi_\lambda^{-1}(\mathbf u)$ is preserved by the $\mathrm{T}$-action. In Section~\ref{sec_maximtaltorusGZsystem}, we describe the induced $\mathrm{T}$-actions in the various models for $\Phi^{-1}_\lambda(\mathbf{u})$. 
		
We now recall the description of the face structure of $\Delta_\lambda$ given in \cite{ACK18}. Write $\lambda$ in the form~\eqref{equ_nonincresingseq}. Let $\Gamma_{\Z^2}$ be the grid graph $(\Z \times \R) \cup (\R \times \Z)$ in $\R^2$ whose vertex set is $\Z \times \Z$. Setting $n_0 \coloneqq 0$, define
$$
V_\lambda \coloneqq \bigcup_{j=0}^{\upsilon-1} \left\{ (a,b) \in \Z^2 \, \mid \, n_j \leq a \leq n_{j+1},\, 0 \leq b \leq n - n_{j+1} \right\}.
$$
The \emph{ladder diagram} $\Gamma_\lambda$ associated with $\lambda$ is the subgraph of $\Gamma_{\Z^2}$ induced by $V_\lambda$. The ladder diagram $\Gamma_\lambda$ consists of unit squares whose total number is equal to $\dim_{\C} \mathcal{O}_\lambda$.

For $(a,b) \in \Z^2$, let $\square^{(a,b)}$ denote the unit square in $\Gamma_{\Z^2}$ whose upper-right vertex is $(a,b)$. To each $\square^{(a,b)}$ with $\square^{(a,b)} \subseteq \Gamma_\lambda$, we assign a coordinate $u_{a,b}$ on $\R^{\dim_{\C} \mathcal{O}_\lambda}$ corresponding to a component of $\Phi_\lambda$. More precisely, 
$$
u_{a,b} = \Phi^{(a+b-1)}_a.
$$
We call $(0,0) \in V_\lambda$ the \emph{origin} and a vertex farthest  from the origin (with respect to the taxicab metric) a \emph{top vertex} of $\Gamma_\lambda$.
A \emph{positive path} is defined as a shortest path in $\Gamma_\lambda$ from the origin to a top vertex.

\begin{definition}\label{definition_admissible}
An \emph{admissible diagram} of $\Gamma_\lambda$ is defined as a subgraph of $\Gamma_\lambda$ that can be expressed as a union of positive paths and contains all top vertices of $\Gamma_\lambda$.
\end{definition}

We denote by $\mcal{D}_\lambda$ and $\mcal{F}_\lambda$ the set of admissible diagrams of $\Gamma_\lambda$ and the set of faces of the polytope $\Delta_\lambda$, respectively. Both sets are partially ordered by inclusion. We have the following diagram-face correspondence.

\begin{proposition}[\cite{ACK18}]\label{proposition_ACK}
There is a one-to-one correspondence
\begin{equation}\label{equation_psi_A}
\Psi \colon \mcal{D}_\lambda \longrightarrow \mcal{F}_\lambda  
\end{equation}
such that
\begin{enumerate}
\item $\Psi$ is order preserving, that is, $\Gamma \subseteq \Gamma^\prime$ if and only if $\Psi(\Gamma) \subseteq \Psi(\Gamma^\prime)$ and
\item the number of bounded regions in $\Gamma$ is equal to the dimension of the corresponding face $\Psi(\Gamma)$.
\end{enumerate}
\end{proposition}

The map $\Psi$ is defined as follows. For an admissible diagram $\Gamma \in \mathcal{D}_\lambda$, the face $\Psi(\Gamma)$ is the intersection of $\Delta_\lambda$ with all hyperplanes corresponding to edges omitted from $\Gamma$. We denote by $\Gamma_f$ the admissible diagram corresponding to a face $f$, namely, $\Gamma_f \coloneqq \Psi^{-1}(f)$.

\begin{example}\label{example_facediag}
Let $\lambda = (9,5,5,2,0)$ and $\lambda^\prime = (6,6,3,0,0)$. The corresponding ladder diagrams $\Gamma_\lambda$ and $\Gamma_{\lambda^\prime}$ are depicted in Figure~\ref{fig_0}. Note that $\mathcal{O}_\lambda \simeq \mathcal{F}\ell(1,3,4,5)$ and $\mathcal{O}_{\lambda^\prime} \simeq \mathcal{F}\ell(2,3,5)$. Consider admissible diagrams $\Gamma_f, \Gamma_g$, and $\Gamma_h$ as examples. Note that $f$, $g$, and $h$ have dimension $1,2$, and $6$, respectively. For instance, $h$ is contained in the intersection of two hyperplanes given by $u_{2,3} = 3$ and $u_{1,1} = u_{1,2}$. Since $\Gamma_f \subseteq \Gamma_h$, the face $f$ is contained in the face $h$. 

\begin{figure}[h]
\begin{center}
\vspace{0.1cm}
\begin{tikzpicture}[scale=0.45]
\draw[thin] (0,0) grid (1,4);
\draw[thin] (1,0) grid (3,2);
\draw[thin] (3,0) grid (4,1);

\node at (2, -1) {$\Gamma_\lambda$};

\foreach \x/\y in {
  0/4
}{
  \node at (\x+0.5,\y+0.5) {9};
}

\foreach \x/\y in {
  1/3, 1/2, 2/2
}{
  \node at (\x+0.5,\y+0.5) {5};
}

\foreach \x/\y in {
  3/1
}{
  \node at (\x+0.5,\y+0.5) {2};
}

\foreach \x/\y in {
  4/0
}{
  \node at (\x+0.5,\y+0.5) {0};
}

\def\temp{7}
\draw[thin] (0+\temp,0) grid (2+\temp,3);
\draw[thin] (2+\temp,0) grid (3+\temp,2);

\node at (2+\temp, -1) {$\Gamma_{\lambda^\prime}$};

\foreach \x/\y in {
  0+\temp/4,  0+\temp/3,  1+\temp/3
}{
  \node at (\x+0.5,\y+0.5) {6};
}

\foreach \x/\y in {
  2+\temp/2
}{
  \node at (\x+0.5,\y+0.5) {3};
}

\foreach \x/\y in {
  4+\temp/0, 3+\temp/0, 3+\temp/1
}{
  \node at (\x+0.5,\y+0.5) {0};
}

\def\temp{21}
\draw[thin, dotted] (0+\temp,0) grid (2+\temp,3);
\draw[thin, dotted] (2+\temp,0) grid (3+\temp,2);

\node at (2+\temp, -1) {$\Gamma_{g}$};

\foreach \x/\y in {
  0+\temp/4,  0+\temp/3,  1+\temp/3
}{
  \node at (\x+0.5,\y+0.5) {6};
}

\foreach \x/\y in {
  2+\temp/2
}{
  \node at (\x+0.5,\y+0.5) {3};
}

\foreach \x/\y in {
  4+\temp/0, 3+\temp/0, 3+\temp/1
}{
  \node at (\x+0.5,\y+0.5) {0};
}

\draw[blue, ultra thick] (0+\temp,0) -- (0+\temp,3);
\draw[blue, ultra thick] (0+\temp,3) -- (2+\temp,3);
\draw[blue, ultra thick] (1+\temp,2) -- (3+\temp,2);
\draw[blue, ultra thick] (1+\temp,1) -- (1+\temp,2);
\draw[blue, ultra thick] (2+\temp,2) -- (2+\temp,3);
\draw[blue, ultra thick] (0+\temp,1) -- (1+\temp,1);
\draw[blue, ultra thick] (0+\temp,1) -- (1+\temp,1);
\draw[blue, ultra thick] (3+\temp,0) -- (3+\temp,2);
\draw[blue, ultra thick] (0+\temp,0) -- (3+\temp,0);

\def\temp{14}
\draw[thin, dotted] (0+\temp,0) grid (2+\temp,3);
\draw[thin, dotted] (2+\temp,0) grid (3+\temp,2);

\node at (2+\temp, -1) {$\Gamma_{f}$};

\foreach \x/\y in {
  0+\temp/4,  0+\temp/3,  1+\temp/3
}{
  \node at (\x+0.5,\y+0.5) {6};
}

\foreach \x/\y in {
  2+\temp/2
}{
  \node at (\x+0.5,\y+0.5) {3};
}

\foreach \x/\y in {
  4+\temp/0, 3+\temp/0, 3+\temp/1
}{
  \node at (\x+0.5,\y+0.5) {0};
}

\draw[blue, ultra thick] (0+\temp,0) -- (0+\temp,2);
\draw[blue, ultra thick] (1+\temp,3) -- (2+\temp,3);
\draw[blue, ultra thick] (1+\temp,2) -- (1+\temp,3);
\draw[blue, ultra thick] (2+\temp,0) -- (2+\temp,1);
\draw[blue, ultra thick] (0+\temp,2) -- (1+\temp,2);
\draw[blue, ultra thick] (2+\temp,1) -- (3+\temp,1);
\draw[blue, ultra thick] (3+\temp,0) -- (3+\temp,2);
\draw[blue, ultra thick] (0+\temp,0) -- (3+\temp,0);

\def\temp{28}
\draw[thin, dotted] (0+\temp,0) grid (2+\temp,3);
\draw[thin, dotted] (2+\temp,0) grid (3+\temp,2);

\node at (2+\temp, -1) {$\Gamma_{h}$};

\foreach \x/\y in {
  0+\temp/4,  0+\temp/3,  1+\temp/3
}{
  \node at (\x+0.5,\y+0.5) {6};
}

\foreach \x/\y in {
  2+\temp/2
}{
  \node at (\x+0.5,\y+0.5) {3};
}

\foreach \x/\y in {
  4+\temp/0, 3+\temp/0, 3+\temp/1
}{
  \node at (\x+0.5,\y+0.5) {0};
}

\draw[blue, ultra thick] (0+\temp,0) -- (0+\temp,3);
\draw[blue, ultra thick] (0+\temp,3) -- (2+\temp,3);
\draw[blue, ultra thick] (0+\temp,2) -- (3+\temp,2);
\draw[blue, ultra thick] (1+\temp,0) -- (1+\temp,3);
\draw[blue, ultra thick] (2+\temp,0) -- (2+\temp,2);
\draw[blue, ultra thick] (1+\temp,1) -- (3+\temp,1);
\draw[blue, ultra thick] (3+\temp,0) -- (3+\temp,2);
\draw[blue, ultra thick] (0+\temp,0) -- (3+\temp,0);
\end{tikzpicture}
\end{center}
\caption{The ladder diagrams $\Gamma_\lambda$ and $\Gamma_{\lambda^\prime}$ and admissible diagrams of $\Gamma_{\lambda^\prime}$.}\label{fig_0}
\end{figure}
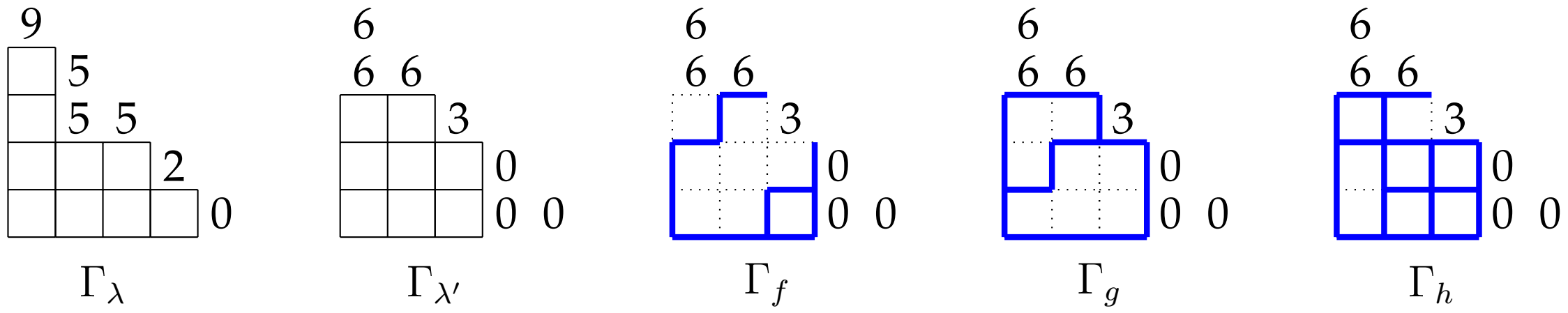
\end{example}

\subsection{The topology of Gelfand–Zeitlin fibers}	
A distinctive feature of Gelfand--Zeitlin (GZ for short) systems is that each fiber is a smooth isotropic submanifold admitting an iterated bundle structure whose fibers at each stage are products of odd-dimensional spheres. This structure has been studied in~\cite{CKO20, BMZ18, CL21}.

In this subsection, we review the description of the topology of GZ fibers. Consider the coadjoint orbit $\mathcal{O}_\lambda$ associated with $\lambda$ in~\eqref{equ_nonincresingseq} and let $\mathbf{u} = (u_{a,b})$ be a point in the corresponding GZ polytope $\Delta_\lambda$. Set
	\begin{itemize}
	\item $\lambda^{(a+b-1)}_a \coloneqq u_{a,b}$ for each $(a,b)$ with $\square^{(a,b)} \subseteq \Gamma_\lambda$,
	\item $\lambda^{(n)}_k \coloneqq \lambda_k$ for $1 \leq k \leq n$, and
	\item $\lambda^{(j)} \coloneqq (\lambda^{(j)}_1, \dots, \lambda^{(j)}_j)$ for $1 \leq j \leq n$.
	\end{itemize}
Then the fiber $\Phi_\lambda^{-1}(\mathbf{u})$ is the set of $(n \times n)$ Hermitian matrices $A$ such that for all $j$ with $1 \leq j \leq n$, $A^{(j)}$ has the eigenvalues $\lambda^{(j)}$.

Our first goal is to describe an iterated bundle structure on the fiber $\Phi_\lambda^{-1}(\mathbf{u})$. For that purpose, we introduce the following "intermediate" spaces. For $1 \leq k \leq j \leq n$, define
\begin{equation}\label{equ_Ojdotsk}
	\mathcal{O}_{j, \dots, k} \coloneqq \left\{ A \in \mathcal{H}_j \;\middle|\; \operatorname{sp}(A) = \lambda^{(j)}, \operatorname{sp}(A^{(j-1)}) = \lambda^{(j-1)}, \dots, \operatorname{sp}(A^{(k)}) = \lambda^{(k)} \right\}
\end{equation}
where $\operatorname{sp}(A)$ is the ordered tuple of eigenvalues of $A$ arranged in nonincreasing order. Note that
$$
\Phi^{-1}_\lambda(\mathbf{u}) = \mathcal{O}_{n, \dots, 1} \,\, \mbox{ and } \,\, \mathcal{O}_{\lambda^{(j)}} = \mathcal{O}_{j} \,\, \mbox{ for each $j$}.
$$
These spaces are related by the following maps. For $1 \leq k < j \leq n$, we have
\begin{itemize}
\item the projection map $\mathcal{P}_{j,k} \colon \mathcal{O}_{j, \dots, k} \longrightarrow \mathcal{O}_{j-1, \dots, k}$ given by $A \longmapsto A^{(j-1)}$ and
\item the inclusion map $\mathcal{I}_{j,k} \colon \mathcal{O}_{j, \dots, k} \longrightarrow \mathcal{O}_{j, \dots, k+1}$ given by $A \longmapsto A$.
\end{itemize}
For simplicity, we suppress the indices for the projection and inclusion maps when there is no ambiguity. Using these projection and inclusion maps, we obtain the following commutative diagram.
\begin{equation}\label{equ_diagramO}
\scalebox{0.9}{
\xymatrix{
\,\, \mathcal{O}_{n, \dots, 1} \,\, \ar^{\mathcal{I}}[r] \ar_{\mathcal{P}}[d] & \,\, \mathcal{O}_{n, \dots, 2} \,\, \ar_{\mathcal{P}}[d] \ar^{\mathcal{I}}[r] &  \,\,\,\,\,\, \cdots  \,\,\,\,\,\, \ar_{\mathcal{P}}[d] \ar^{\mathcal{I}}[r] & \, \mathcal{O}_{n, n-1} \, \ar_{\mathcal{P}}[d] \ar^{\mathcal{I}}[r] & \, \mathcal{O}_{n} \\
\mathcal{O}_{n-1, \dots, 1} \ar_{\mathcal{P}}[d] \ar^{\mathcal{I}}[r]& \mathcal{O}_{n-1, \dots, 2} \ar_{\mathcal{P}}[d] \ar^{\mathcal{I}}[r] &  \,\,\,\,\,\, \cdots  \,\,\,\,\,\, \ar_{\mathcal{P}}[d] \ar^{\mathcal{I}}[r] & \,\, \mathcal{O}_{n-1} \,\, \\
\,\,\,\,\,\, \cdots \,\,\,\,\,\, \ar_{\mathcal{P}}[d] \ar^{\mathcal{I}}[r] & \,\,\,\,\,\, \cdots \,\,\,\,\,\, \ar_{\mathcal{P}}[d] \ar^{\mathcal{I}}[r] &  \,\,\,\,\,\, \cdots  \,\,\,\,\,\,\\
\,\,\,\, \mathcal{O}_{2,1} \,\,\,\, \ar_{\mathcal{P}}[d] \ar^{\mathcal{I}}[r] & \,\,\,\,\, \mathcal{O}_{2} \,\,\,\,\, &\\
\mathcal{O}_{1} & &
}}
\end{equation}

\begin{proposition} [Corollary 5.15 in \cite{CKO20}]\label{proposition_CKO20}
Each square in the diagram~\eqref{equ_diagramO} is Cartesian. In particular, the composition of the following projection maps
\begin{equation}\label{equ_iteratedbundle}
\Phi^{-1}_\lambda(\mathbf{u}) = \mathcal{O}_{n, \dots, 1} \overset{\mathcal{P}}{\longrightarrow}
 \mathcal{O}_{n-1, \dots, 1} \overset{\mathcal{P}}{\longrightarrow} \dots \overset{\mathcal{P}}{\longrightarrow} \mathcal{O}_{2, 1} \overset{\mathcal{P}}{\longrightarrow} \mathcal{O}_{1}
\end{equation}
is an iterated bundle and the Gelfand--Zeitlin fiber $\Phi^{-1}_\lambda(\mathbf{u})$ is diffeomorphic to the total space of the iterated bundle in~\eqref{equ_iteratedbundle}.
\end{proposition}

Also, for $1 \leq k < j \leq n$, there is a natural diffeomorphism 
\begin{equation}\label{equ_Ofiberprod}
\mathcal{O}_{j, \dots, k} \simeq \mathcal{O}_{k+1,k} \underset{\mathcal{O}_{k+1}}{\times}  \mathcal{O}_{k+2,k+1} \underset{\mathcal{O}_{k+2}}{\times} \dots \underset{\mathcal{O}_{j-1}}{\times} \mathcal{O}_{j,j-1}, \quad A \longmapsto \bigl[ (A^{(k+1)}, \dots, A^{(j)}) \bigr].
\end{equation}

We now describe another iterated bundle structure on the GZ fiber $\Phi^{-1}_\lambda(\mathbf{u})$. For simplicity, let $\mathrm{G}_j \coloneqq \mathrm{U}(j)$. For each $1 \le j \le n-1$, define the inclusion map 
$$
\iota_j \colon \mathrm{G}_j \longrightarrow \mathrm{G}_{j+1} \,\, \mbox{ given by $A \mapsto \mathrm{diag}(A, 1)$}.
$$	
We begin by realizing the spaces $\mathcal{O}_{j}$ and $\mathcal{O}_{j+1,j}$ as homogeneous spaces. Since $\mathcal{O}_{j}$ is a single orbit under the conjugation $\mathrm{G}_j$-action, this action on $\mathcal{O}_{j}$ is transitive. Choose an element $\xi \in \mathcal{O}_{j}$ and let $\mathrm{H}_j$ be the stabilizer subgroup of $\mathrm{G}_j$ with respect to $\xi$. The choice of $\xi$ determines a diffeomorphism 
\begin{equation}\label{equ_diffeo1}
\psi_j \colon \mathrm{G}_j / \mathrm{H}_j \longrightarrow \mathcal{O}_{j}, \qquad g_j \mathrm{H}_j \longmapsto g_j \xi g_j^{-1}.
\end{equation}
	
Similarly, the $\mathrm{G}_j$-action on $\mathcal{O}_{j+1,j}$ induced by the $\mathrm{G}_{j+1}$-action via the inclusion $\iota_j$ is transitive by \cite[Lemma 5.1]{CKO20}. Choose an element $\xi \in \mathcal{O}_{j+1, j}$ and let $\mathrm{L}_j$ be its stabilizer subgroup in $\mathrm{G}_j$. Then the choice of $\xi$ determines a diffeomorphism 
\begin{equation}\label{equ_diffeo2}
\psi_{j+1,j} \colon \mathrm{G}_j / \mathrm{L}_j \longrightarrow \mathcal{O}_{j+1,j}, \qquad g_j \mathrm{L}_j \longmapsto \iota_j(g_j)\, \xi \, \iota_j(g_j)^{-1}.
\end{equation}
	
	Using the diffeomorphisms in~\eqref{equ_diffeo1} and~\eqref{equ_diffeo2}, we now convert the tower of bundles in~\eqref{equ_diagramO} into a pullback diagram involving the homogeneous spaces $\mathrm{G}_j / \mathrm{L}_j$ and $\mathrm{G}_j / \mathrm{H}_j$. To make these diffeomorphisms compatible with the projection and inclusion maps, we choose the base points $\xi_j$ and $\xi_{j+1,j}$ as follows. 
\begin{enumerate}
\item Choose an element $\xi \in \Phi^{-1}_\lambda(\mathbf{u}) = \mathcal{O}_{n, \dots, 1}$. 
\item Take the images of $\xi$ under suitable compositions of the projection and inclusion maps in~\eqref{equ_diagramO}. This gives elements $\xi_{j} \in \mathcal{O}_{j}$ and $\xi_{j+1, j} \in \mathcal{O}_{j+1, j}$.
\end{enumerate}
By construction, these elements satisfy
\begin{equation}\label{equ_compatibility}
\mathcal{P}(\xi_{j+1, j} ) = \xi_{j} \, \mbox{ and } \,  \mathcal{I}(\xi_{j+1, j} ) = \xi_{j+1}.
\end{equation}
Note that $\mathrm{L}_j \leq \mathrm{H}_j \leq \mathrm{G}_j$ and $\mathrm{G}_1 = \mathrm{H}_1$. We define
\begin{itemize}
	\item the projection map $\mathrm{P}_j \colon \mathrm{G}_j/\mathrm{L}_j \longrightarrow \mathrm{G}_j/\mathrm{H}_j$ given by
		$g_j \mathrm{L}_j \longmapsto g_j \mathrm{H}_j$ and 
	\item the inclusion map $\mathrm{I}_j \colon \mathrm{G}_j/\mathrm{L}_j \longrightarrow \mathrm{G}_{j+1}/\mathrm{H}_{j+1}$ given by $g_j \mathrm{L}_j \longmapsto \iota_j(g_j) \mathrm{H}_{j+1}$.
\end{itemize}
For simplicity, we set $\mathsf{Q}_j \coloneqq \mathrm{G}_j/\mathrm{H}_j$ and $\mathsf{Q}_{j+1,j} \coloneqq \mathrm{G}_j/\mathrm{L}_j$ and suppress the indices on the projection and inclusion maps when there is no ambiguity. 

We then obtain the following staircase diagram.
\begin{equation}\label{equ_diagramQini}
\xymatrix{
&\mathsf{Q}_{2, 1} \ar^{\mathrm{I}}[rd] \ar_{\mathrm{P}}[ld] &  & \mathsf{Q}_{3,2} \ar_{\mathrm{P}}[ld] \ar^{\mathrm{I}}[rd] & & \mathsf{Q}_{4,3}  \ar_{\mathrm{P}}[ld] \ar^{\mathrm{I}}[rd] &\\
\mathsf{Q}_{1}&   & \mathsf{Q}_{2} & & \mathsf{Q}_3 & & \dots
}
\end{equation}
We pull back the staircase diagram~\eqref{equ_diagramQini} along the projection maps $\mathrm{P}$ and the inclusion maps $\mathrm{I}$ and then obtain the following diagram in which every square is Cartesian:
\begin{equation}\label{equ_diagramQ2}
\scalebox{0.9}{
\xymatrix{
\,\, \mathsf{Q}_{n, \dots, 1} \,\, \ar[r]\ar[d] & \,\, \mathsf{Q}_{n, \dots, 2} \,\, \ar[d] \ar[r] &  \,\,\,\,\,\, \cdots  \,\,\,\,\,\, \ar[d] \ar[r] & \, \mathsf{Q}_{n, n-1} \, \ar_{\mathrm{P}}[d] \ar^{\mathrm{I}}[r] & \, \mathsf{Q}_{n} \\
\mathsf{Q}_{n-1, \dots, 1} \ar[d] \ar[r]& \mathsf{Q}_{n-1, \dots, 2} \ar[d] \ar[r] &  \,\,\,\,\,\, \cdots  \,\,\,\,\,\, \ar_{\mathrm{P}}[d] \ar^{\mathrm{I}}[r] & \,\, \mathsf{Q}_{n-1} \,\, \\
\,\,\,\,\,\, \cdots \,\,\,\,\,\, \ar[d] \ar[r] & \,\,\,\,\,\, \cdots \,\,\,\,\,\, \ar_{\mathrm{P}}[d] \ar^{\mathrm{I}}[r] &  \,\,\,\,\,\, \cdots  \,\,\,\,\,\,\\
\,\,\,\, \mathsf{Q}_{2,1} \,\,\,\, \ar_{\mathrm{P}}[d] \ar^{\mathrm{I}}[r] & \,\,\,\,\, \mathsf{Q}_{2} \,\,\,\,\, &\\
\mathsf{Q}_{1} & &
}}
\end{equation}
where 
\begin{equation}\label{equ_mathcalQj}
\mathsf{Q}_{j, \dots, k} \simeq \mathrm{G}_k/\mathrm{L}_k \underset{\mathrm{G}_{k+1}/\mathrm{H}_{k+1}}{\times} \mathrm{G}_{k+1} /\mathrm{L}_{k+1} \underset{\mathrm{G}_{k+2}/\mathrm{H}_{k+2}}{\times} \dots \underset{\mathrm{G}_{j-1}/\mathrm{H}_{j-1}}{\times} \mathrm{G}_{j-1}/\mathrm{L}_{j-1} \quad \mbox{for $j \geq k+2$}.
\end{equation}

The staircase diagrams~\eqref{equ_diagramO} and~\eqref{equ_diagramQ2} are related along their bottom edges by the diffeomorphisms $\psi$. Moreover, by~\eqref{equ_compatibility}, the following diagram commutes.
\begin{equation}\label{equ_diagramQ}
\xymatrix{
\mathsf{Q}_{j+1, j} \ar@[blue]^{\psi}[rd] \ar_{\mathrm{P}}[d] \ar^{\mathrm{I}}[r] & \,\, \mathsf{Q}_{j+1} \,\,\ar@[blue]^{\psi}[rd] & &\\
\,\,\, \mathsf{Q}_{j} \,\,\,    \ar@[blue]^{\psi}[rd] & \mathcal{O}_{j+1, j}  \ar_{\mathcal{I}}[r] \ar^{\mathcal{P}}[d] & \,\, \mathcal{O}_{j+1} \,\,\\
& \,\,\, \mathcal{O}_{j} \,\,\,&
}
\end{equation}
Since every square in~\eqref{equ_diagramO} and~\eqref{equ_diagramQ2} is a pullback, the compatible diffeomorphisms in~\eqref{equ_diagramQ} induce a diffeomorphism
\begin{equation}\label{equ_rhojdotsk}
\psi_{j, \dots, k} \colon \mathsf{Q}_{j, \dots, k} \longrightarrow \mathcal{O}_{j, \dots, k}.
\end{equation}
In particular, we obtain
\begin{equation}\label{equ_phi-1fiber}
\Phi^{-1}_\lambda(\mathbf{u}) = \mathcal{O}_{n, \dots, 1} \simeq
\mathsf{Q}_{n, \dots, 1}.
\end{equation}

To realize the GZ fibers as iterated balanced products in the sense of Carlson--Lane \cite{CL21}, we recall the balanced product and apply Lemma~\ref{kappa} to the right hand side of the following isomorphism obtained by~\eqref{equ_mathcalQj} and~\eqref{equ_phi-1fiber}.
$$
	\Phi^{-1}_\lambda(\mathbf{u}) \simeq \mathrm{G}_1/\mathrm{L}_1 \underset{\mathrm{G}_{2}/\mathrm{H}_{2}}{\times} \mathrm{G}_{2} /\mathrm{L}_{2} \underset{\mathrm{G}_{3}/\mathrm{H}_{3}}{\times} \dots \underset{\mathrm{G}_{n-1}/\mathrm{H}_{n-1}}{\times} \mathrm{G}_{n-1}/\mathrm{L}_{n-1}. 
$$

\begin{definition}
	Suppose that a group $G$ acts on the right on $X$ and on the left on $Y$. The \emph{balanced product} $X \underset{G}{\otimes} Y$ is defined as the quotient $(X \times Y)/G$ by the action $g * (x,y) = (xg^{-1}, gy)$. We denote the equivalence class of $(x,y)$ by $x \otimes y$. Thus, $xg \otimes y = x \otimes gy$.
\end{definition}	
	
\begin{lemma}[Lemma 3.4.2 in \cite{CL21}] \label{kappa}
	Suppose that $\mathrm{L}_{k+1}$ acts smoothly on a smooth manifold $X$. Then the map defined by
\begin{equation}\label{equ_kappamap}
	\begin{split}
		\kappa \colon \mathrm{G}_k/ \mathrm{L}_k \underset{\mathrm{G}_{k+1}/\mathrm{H}_{k+1}}{\times} \mathrm{G}_{k+1} \underset{\mathrm{L}_{k+1}}{\otimes} X &\longrightarrow \mathrm{G}_k \underset{\mathrm{L}_{k}}{\otimes} \mathrm{H}_{k+1} \underset{\mathrm{L}_{k+1}}{\otimes} X \\
		\left[ \bigl(g_k \mathrm{L}_k,\; g_{k+1} \otimes x\bigr) \right] &\longmapsto g_k \otimes \iota_k(g_k)^{-1} g_{k+1} \otimes x
	\end{split}
\end{equation}
is a diffeomorphism.
\end{lemma}
	
By iterating Lemma~\ref{kappa}, we obtain the following balanced product description of the GZ fibers.

\begin{theorem}[Theorem 3.4.3 in \cite{CL21}] \label{thm_balacendGS83} 
	Let $\mathbf{u}$ be a point in the relative interior of a face $f$ of $\Delta_\lambda$. Then there exists a diffeomorphism
	\begin{equation} \label{only balanced}
		\Phi^{-1}_{\lambda}(\mathbf{u}) \;\simeq\; \mathrm{G}_1 \underset{\mathrm{L}_1}{\otimes} \mathrm{H}_2 \underset{\mathrm{L}_2}{\otimes} \cdots \underset{\mathrm{L}_{n-2}}{\otimes} \mathrm{H}_{n-1} \big/ \mathrm{L}_{n-1}
	\end{equation}
where the balanced product is the quotient by the simultaneous action
$$
(\ell_1,\ldots,\ell_{n-1}) * (g_1,h_2,\ldots,h_{n-1}) = \bigl(g_1\ell_1^{-1}, \iota_1(\ell_1)h_2\ell_2^{-1}, \dots, \iota_{n-2}(\ell_{n-2})h_{n-1}\ell_{n-1}^{-1}\bigr).
$$
\end{theorem}

\subsection{Direct product decompositions of Gelfand--Zeitlin fibers}\label{sec_gzfibersproductspaces}

Using the balanced product description of the GZ fiber in Theorem~\ref{thm_balacendGS83}, one can express each fiber as a product space of smooth manifolds associated with the blocks of the ladder diagram. The goal of this subsection is to explain the combinatorial procedure based on the results of \cite[Section 3.5]{CL21}.

Let $\mathbf{u}$ lie in the relative interior of a face $f$ of $\Delta_\lambda$ and let $\Gamma_f$ be the admissible diagram corresponding to $f$. Regarding $\Gamma_\lambda$ as a planar board, we cut $\Gamma_\lambda$ along the positive paths in $\Gamma_f$. This procedure produces a finite collection of connected pieces, denoted by $\mathsf{B}_1, \dots, \mathsf{B}_\sigma$. We call such a cut piece a \emph{block}. By the min-max principle, each block $\mathsf{B}_j$ contains a unique vertex that is closest to the origin. We refer to this vertex as the \emph{bottom-left point} of $\mathsf{B}_j$.

To each block $\mathsf{B}_j$, we associate a topological space $\mathcal{F}(\mathsf{B}_j)$, which will later be described in terms of a balanced product. For this purpose, we introduce the diagonals $\delta_i$ for $i = 0, 1, \dots, n$ where $\delta_i$ is the line of slope $-1$ passing through the point $(1/2,1/2) + (0,i-1)$ in $\R^2$.

\begin{figure}[h]
\begin{center}
\vspace{-0.2cm}
\begin{tikzpicture}[scale=0.45]
\def\temp{0}
\fill[lightskyblue] (0+\temp,2) rectangle (1+\temp,3);
\draw[thin, dotted] (0+\temp,0) grid (3+\temp,3);

\draw[red, thick] (-0.5+\temp,3.5) -- (3.5+\temp,-0.5);

\node at (4.2+\temp, -0.7) {${\color{red}\delta_3}$};
\node at (-0.8+\temp, 2.5) {${\color{blue}\mathsf{B}_1}$};

\draw[blue, ultra thick] (0+\temp,0) -- (0+\temp,2);
\draw[blue, ultra thick] (1+\temp,3) -- (2+\temp,3);
\draw[blue, ultra thick] (1+\temp,2) -- (1+\temp,3);
\draw[blue, ultra thick] (2+\temp,0) -- (2+\temp,1);
\draw[blue, ultra thick] (0+\temp,2) -- (1+\temp,2);
\draw[blue, ultra thick] (2+\temp,1) -- (3+\temp,1);
\draw[blue, ultra thick] (3+\temp,0) -- (3+\temp,2);
\draw[blue, ultra thick] (0+\temp,0) -- (3+\temp,0);

\def\temp{6}
\fill[lightskyblue] (2+\temp,0) rectangle (3+\temp,1);
\draw[thin, dotted] (0+\temp,0) grid (3+\temp,3);

\draw[red, thick] (-0.5+\temp,3.5) -- (3.5+\temp,-0.5);

\node at (4.2+\temp, -0.7) {${\color{red}\delta_3}$};
\node at (2.6+\temp, -0.8) {${\color{blue}\mathsf{B}_2}$};

\draw[blue, ultra thick] (0+\temp,0) -- (0+\temp,2);
\draw[blue, ultra thick] (1+\temp,3) -- (2+\temp,3);
\draw[blue, ultra thick] (1+\temp,2) -- (1+\temp,3);
\draw[blue, ultra thick] (2+\temp,0) -- (2+\temp,1);
\draw[blue, ultra thick] (0+\temp,2) -- (1+\temp,2);
\draw[blue, ultra thick] (2+\temp,1) -- (3+\temp,1);
\draw[blue, ultra thick] (3+\temp,0) -- (3+\temp,2);
\draw[blue, ultra thick] (0+\temp,0) -- (3+\temp,0);

\def\temp{12}
\fill[lightskyblue] (0+\temp,0) rectangle (2+\temp,2);
\fill[lightskyblue] (1+\temp,2) rectangle (2+\temp,3);
\fill[lightskyblue] (2+\temp,1) rectangle (3+\temp,2);
\draw[thin, dotted] (0+\temp,0) grid (3+\temp,3);

\draw[red, thick] (-0.5+\temp,2.5) -- (2.5+\temp,-0.5);
\draw[red, thick] (1.5+\temp,3.5) -- (3.5+\temp,1.5);

\node at (3.2+\temp, -0.7) {${\color{red}\delta_2}$};
\node at (4+\temp, 1.2) {${\color{red}\delta_5}$};
\node at (1.5+\temp, -0.8) {${\color{blue}\mathsf{B}_3}$};

\draw[blue, ultra thick] (0+\temp,0) -- (0+\temp,2);
\draw[blue, ultra thick] (1+\temp,3) -- (2+\temp,3);
\draw[blue, ultra thick] (1+\temp,2) -- (1+\temp,3);
\draw[blue, ultra thick] (2+\temp,0) -- (2+\temp,1);
\draw[blue, ultra thick] (0+\temp,2) -- (1+\temp,2);
\draw[blue, ultra thick] (2+\temp,1) -- (3+\temp,1);
\draw[blue, ultra thick] (3+\temp,0) -- (3+\temp,2);
\draw[blue, ultra thick] (0+\temp,0) -- (3+\temp,0);
\end{tikzpicture}
\vspace{-0.3cm}
\end{center}
\caption{$\tau_1(3) = 1, \tau_2(3) = 2,$ $\tau_3(2) = 3$, and $\tau_3(5) = 2$}\label{fig_000}
\end{figure}
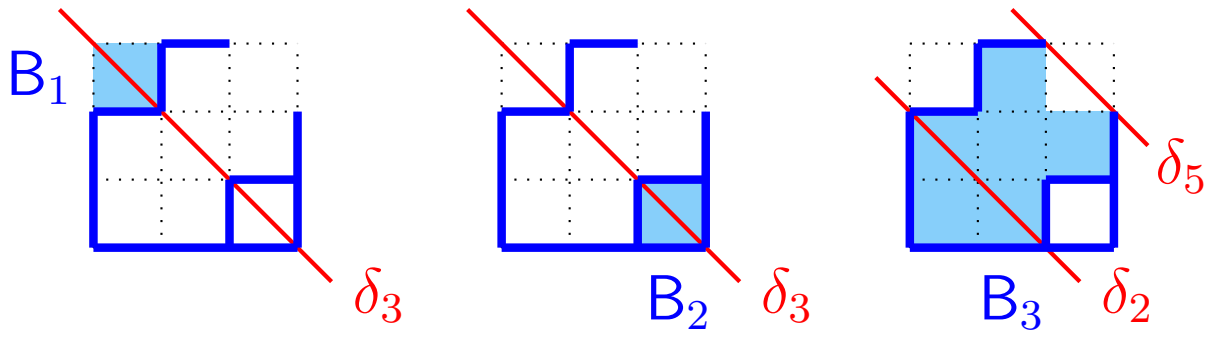

We define a function $\tau_j \colon \{0, 1, \dots, n\} \to \Z_{\geq 0}$ associated with $\mathsf{B}_j$ by counting lattice points as follows. By the min-max principle, $\#(\delta_i \cap \Gamma_f \cap \mathsf{B}_j)$ can be either $0$, $1$, or $2$. When $\#(\delta_i \cap \Gamma_f \cap \mathsf{B}_j) = 2$, let $b_j(i)$ denote the number of lattice points in $\delta_i \cap \Z^2$ lying between and including the two intersection points. Then we define
\begin{equation}\label{equ_ellji}
\tau_j(i) \coloneqq
\begin{cases}
\#(\delta_i \cap \Gamma_f \cap \mathsf{B}_j)  & \mbox{if $\delta_i \cap \Gamma_f \cap \mathsf{B}_j$ contains at most one point},\\
b_j(i) & \mbox{if $\delta_i \cap \Gamma_f \cap \mathsf{B}_j$ contains two points}.
\end{cases}
\end{equation}
See Figure~\ref{fig_000} for examples. 

\begin{definition} 
Let $\tau_j$ be as above.
\begin{itemize}
\item The \emph{profile} $\mathsf{P}(\mathsf{B}_j)$ of $\mathsf{B}_j$ is defined by 
$$
\mathsf{P}(\mathsf{B}_j) \coloneqq (\tau_j(0), \tau_j(1), \dots, \tau_j(n)).
$$
\item An integer $i$ with $1\leq i \leq n-1$ is called a \emph{linear point} of $\tau_j$ if
$$
\tau_j(i-1) + 1 = \tau_j(i) = \tau_j(i+1) - 1 \, \mbox{ or } \, \tau_j(i-1) - 1 = \tau_j(i) = \tau_j(i+1) + 1.
$$
\item The value $\tau_j(i)$ is called a \emph{linear value} of $\tau_j$ if $i$ is a linear point of $\tau_j$. 
\end{itemize}
\end{definition}

Starting with the profile $\mathsf{P}(\mathsf{B}_j)$, we obtain its reduced form by the following procedure$\colon$
\begin{enumerate}
\item replace each maximal constant run by a single entry, 
\item remove all zero entries in the resulting sequence, and 
\item remove all linear values in the resulting sequence.
\end{enumerate}
The resulting tuple is uniquely determined and is called the \emph{reduced form} of $\mathsf{P}(\mathsf{B}_j)$, which is denoted by $\mathsf{RP}(\mathsf{B}_j)$. 

We use the reduced form to extract the ranks of the unitary groups appearing in the balanced product. More precisely, we define the \emph{rank data} of $\mathsf{B}_j$ by
$$
\mathsf{R}(\mathsf{B}_j) \coloneqq \mathsf{RP}(\mathsf{B}_j) - (1,1, \dots, 1).
$$
If $\mathsf{R} (\mathsf{B}_j) = (0)$, set $\mathcal{F}(\mathsf{B}_j) = \{\mathrm{pt}\}$ and $\dim \mathsf{B}_j=0$. Otherwise, write 
\begin{equation}\label{equ_rankdataell}
\mathsf{R}(\mathsf{B}_j) = (r_0, r_1, r_2, \dots, r_p).
\end{equation}
where $p \geq 2$ is even and
$$
0 = r_0 < r_1 >  r_2 < r_3 > \cdots < r_{p-1} > r_p \geq 0.
$$ 
Moreover, for these nontrivial rank data,
\begin{itemize}
\item if $r_p = 0$, then $\Gamma_f \cap \mathsf{B}_j$ is a closed loop.
\item if $r_p \geq 1$, then $\Gamma_f \cap \mathsf{B}_j$ is not a closed loop.
\end{itemize}
Set $\dim \mathsf{B}_j \coloneqq 1$ if $r_p = 0$, and $\dim \mathsf{B}_j \coloneqq 0$ otherwise. Then $\dim f = \sum_{j=1}^\sigma \dim \mathsf{B}_j$.

We now consider the following group actions. Suppose that $r_{i-1} > r_i < r_{i+1}$. 
Let $\mathrm{U}(r_i)$ act on $\mathrm{U}(r_{i-1})$ and $\mathrm{U}(r_{i+1})$ as follows. 
\begin{equation}\label{equ_groupleftact}
\begin{cases}
\mathrm{U}(r_{i}) \times \mathrm{U}(r_{i-1}) 
\longrightarrow \mathrm{U}(r_{i-1}), &(U , X) \longmapsto 
X \mathrm{diag} (U^{-1}, I) \\
\mathrm{U}(r_{i}) \times \mathrm{U}(r_{i+1}) \longrightarrow \mathrm{U}(r_{i+1}), &(U , X) \longmapsto
\mathrm{diag} (U, I) X.
\end{cases}
\end{equation}
Using these actions, we define a topological space $\mathcal{F}(\mathsf{B}_j)$ as the following iterated balanced product
\begin{equation}\label{equ_topFj}
\mathcal{F}(\mathsf{B}_j) \coloneqq
\mathrm{U}(r_{1}) \underset{\mathrm{U}(r_{2})}{\otimes} \mathrm{U}(r_3) \otimes \cdots \otimes  \mathrm{U}(r_{p-3}) \underset{\mathrm{U}(r_{p-2})}{\otimes} \mathrm{U}(r_{p-1}) / \mathrm{U}(r_{p}).
\end{equation}
Equivalently, this is the quotient of $\mathrm{U}(r_1) \times \mathrm{U}(r_3) \times \dots \times \mathrm{U}(r_{p-1})$ by the actions~\eqref{equ_groupleftact} with the right action of the embedded group $\mathrm U(r_p)$ on the last factor. In particular, if $\mathsf{R}(\mathsf{B}_j) = (0, r, 0)$ $(r \geq 1)$, then $\mathcal{F}(\mathsf{B}_j) \simeq \mathrm{U}(r)$.

\begin{theorem}[cf. Section 3.5 in \cite{CL21}]\label{theorem_topologyoffibers}
Let $\mathbf{u}$ be a point in the relative interior of a face $f$ of $\Delta_\lambda$. Suppose that $\Gamma_\lambda$ is decomposed into blocks $\mathsf{B}_1, \dots, \mathsf{B}_\sigma$ by cutting along the positive paths in $\Gamma_f$. Then  
\begin{equation}\label{equ_GZfiberfactor}
\Phi^{-1}_\lambda(\mathbf{u}) \simeq \mathcal{F}(\mathsf{B}_1) \times \dots \times \mathcal{F}(\mathsf{B}_\sigma)
\end{equation}
where $\mathcal{F}(\mathsf{B}_j)$ carries the smooth quotient structure associated with the free action of the compact groups in~\eqref{equ_topFj}.
\end{theorem}

We briefly explain the construction of the diffeomorphism~\eqref{equ_GZfiberfactor}. The first step is to rewrite the balanced product~\eqref{only balanced} as a product of balanced products using the following isomorphism
\begin{equation}\label{equ_balacedproduct}
\prod X_j \underset{\prod {Z}_j}{\otimes} \prod Y_j \simeq \prod \left( X_j \underset{{Z}_j}{\otimes} Y_j \right)
\end{equation}
where each Lie group ${Z}_j$ acts on $X_j$ from the right and on $Y_j$ from the left. In our setting, the subgroups $\mathrm{H}_j$ and $\mathrm{L}_j$ of $\mathrm{G}_j$ can be read off from the ladder diagram and expressed as products of unitary groups. By applying the isomorphisms~\eqref{equ_balacedproduct}, we obtain a product of (not necessarily reduced) balanced products.

The second step is to simplify each balanced product factor by successively cancelling intermediate balanced products by using the following proposition. This yields the description~\eqref{equ_topFj}.

\begin{proposition}[Section 3.5 of \cite{CL21}] \label{prop:simplification}
The following cancellation laws hold.
\begin{enumerate}
	\item \text{(Adjacent cancellation)}
	$$
	 \mathrm{U}(r)\underset{\mathrm{U}(r)}{\otimes}\mathrm{U}(r) \simeq \mathrm{U}\mathrm(r) \quad \mbox{given by $A \otimes B \longmapsto AB$.}
	$$
	\item \text{(Left cancellation)}
	$$
	\mathrm{U}(r)\underset{\mathrm{U}(r)}{\otimes}\mathrm{U}(r+1) \simeq \mathrm{U}(r+1) \quad \mbox{given by $A \otimes B \longmapsto (\mathrm{diag}(A , 1))B$.}
	$$		
	\item \text{(Right cancellation)}
	$$
	\mathrm{U}(r)\underset{\mathrm{U}(r-1)}{\otimes}\mathrm{U}(r-1) \simeq \mathrm{U}(r) \quad \mbox{given by $A \otimes B \longmapsto A(\mathrm{diag}( B ,1))$}.
	$$
\end{enumerate}
\end{proposition}

\begin{example}
Consider the admissible diagram $\Gamma_g$ in Example~\ref{example_facediag}. Then $\Gamma_{\lambda^\prime}$ is decomposed into two blocks $\mathsf{B}^\prime_1$ and $\mathsf{B}^\prime_2$, consisting of three and five unit squares respectively. Their profiles are  
$$
\mathsf{P}(\mathsf{B}^\prime_1) = (0, 1, 2, 2, 2, 1) \mbox{ and } \mathsf{P}(\mathsf{B}^\prime_2) = (1, 2, 2, 3, 2, 1).
$$
Hence the corresponding rank data are 
$$
\mathsf{R}(\mathsf{B}^\prime_1) = (0,1,0) \mbox{ and } \mathsf{R}(\mathsf{B}^\prime_2) = (0,2,0).
$$
For example, contracting the consecutive repeated entries in $\mathsf{P}(\mathsf{B}^\prime_2) = (1,2,2,3,2,1)$ gives rise to $(1,2,3,2,1)$. The two interior entries equal to $2$ are linear in this sequence, so deleting them gives the reduced profile $\mathsf{RP}(\mathsf{B}^\prime_2) = (1,3,1)$ and the rank data $\mathsf{R}(\mathsf{B}^\prime_2) = (0,2,0)$. Thus, the GZ fiber over any point in the relative interior of $g$ is diffeomorphic to $\mathrm{U}(1) \times \mathrm{U}(2)$. 

Next, consider the admissible diagram $\Gamma_f$ in Example~\ref{example_facediag}. Let $\mathsf{B}_1$ be the block in the top-left corner, $\mathsf{B}_2$ the block in the bottom-right corner, and $\mathsf{B}_3$ the block consisting of six unit squares. Their profiles are  
$$
\mathsf{P}(\mathsf{B}_1) = (0, 0, 1, 1, 1, 0), \, \mathsf{P}(\mathsf{B}_2) = (0, 0, 1, 2, 1, 0) \mbox{ and } \mathsf{P}(\mathsf{B}_3) = (1, 2, 3, 2, 3, 2).
$$
The corresponding rank data are
$$
\mathsf{R}(\mathsf{B}_1) = (0), \, \mathsf{R}(\mathsf{B}_2) = (0,1,0), \mbox{ and } \mathsf{R}(\mathsf{B}_3) = (0,2,1,2,1).
$$
Thus, the GZ fiber over any point in the relative interior of $f$ is diffeomorphic to 
\begin{equation}\label{ex_balancedprod}
\{\mathrm{pt}\} \times \mathrm{U}(1) \times \left( \mathrm{U}(2) \underset{\mathrm{U}({1})}{\otimes} \mathrm{U}(2)/\mathrm{U}(1) \right).
\end{equation}
\end{example}

In summary, the diffeomorphism~\eqref{equ_GZfiberfactor} is obtained as the composition of the following diffeomorphisms$\colon$
\begin{align}
\Phi^{-1}_\lambda(\mathbf{u}) = \mathcal{O}_{n, \dots, 1} &\simeq \mathcal{O}_{2,1} \underset{\mathcal{O}_{2}}{\times}  \mathcal{O}_{3,2} \underset{\mathcal{O}_{3}}{\times} \cdots \underset{\mathcal{O}_{n-1}}{\times} \mathcal{O}_{n,n-1} \label{equ_iso11}\\
&\simeq  \mathrm{G}_1/\mathrm{L}_1 \underset{\mathrm{G}_{2}/\mathrm{H}_{2}}{\times} \mathrm{G}_{2} /\mathrm{L}_{2} \underset{\mathrm{G}_{3}/\mathrm{H}_{3}}{\times} \cdots \underset{\mathrm{G}_{n-1}/\mathrm{H}_{n-1}}{\times} \mathrm{G}_{n-1}/\mathrm{L}_{n-1} \label{equ_iso22}\\
&\simeq \mathrm{G}_1 \underset{\mathrm{L}_1}{\otimes} \mathrm{H}_2 \underset{\mathrm{L}_2}{\otimes} \, \cdots \underset{\mathrm{L}_{n-2}}{\otimes} \mathrm{H}_{n-1} \big/ \mathrm{L}_{n-1} \label{equ_iso33} \\
&\simeq \mathcal{F}(\mathsf{B}_1) \times \dots \times \mathcal{F}(\mathsf{B}_\sigma). \label{equ_iso44}
\end{align}
In Section~\ref{sec_maximtaltorusGZsystem}, we define the maximal torus $\mathrm{T}$-actions on the domains and codomains of the diffeomorphisms~\eqref{equ_iso11}--~\eqref{equ_iso44} and show that all diffeomorphisms are $\mathrm{T}$-equivariant.

\section{The maximal torus actions on Gelfand--Zeitlin systems}\label{sec_maximtaltorusGZsystem}
	
The goal of this section is to define maximal torus actions on the various descriptions of the Gelfand--Zeitlin fibers in Section~\ref{sec_preliminaries} in such a way that the diffeomorphisms~\eqref{equ_iso11},~\eqref{equ_iso22},~\eqref{equ_iso33}, and~\eqref{equ_iso44} are $\mathrm{T}$-equivariant.

\subsection{The maximal torus action on Gelfand--Zeitlin fibers}\label{sec_maxtorusactGZfibers}

Let $\Phi_\lambda^{-1}(\mathbf{u})$ be the GZ fiber over $\mathbf{u} \in \Delta_\lambda$. Let $f$ be the unique face of $\Delta_\lambda$ which contains $\mathbf{u}$ in its relative interior. The ladder diagram $\Gamma_\lambda$ is decomposed into blocks $\mathsf{B}_1, \dots, \mathsf{B}_\sigma$ by cutting along the positive paths in the admissible diagram $\Gamma_f$ corresponding to $f$. We associate the topological space $\mathcal{F}_j \coloneqq \mathcal{F}(\mathsf{B}_j)$ to $\mathsf{B}_j$ in~\eqref{equ_topFj}. Then, we obtain a diffeomorphism~\eqref{equ_GZfiberfactor}. In this subsection, we define a maximal torus $\mathrm{T}$-action on the right hand side of~\eqref{equ_GZfiberfactor} making the diffeomorphism $\mathrm{T}$-equivariant. 
		
To define the maximal torus action on $\mathcal{F}_j$, consider the profile $\mathsf{P}(\mathsf{B}_j) = (\tau(0), \tau(1), \dots, \tau(n))$ and the rank data $\mathsf{R}(\mathsf{B}_j) = (r_0, r_1, \dots, r_p)$. If $\mathsf{R}(\mathsf{B}_j)=(0)$, we equip $\mathcal{F}_j=\{\mathrm{pt}\}$ with the trivial $\mathrm{T}$-action. In the remainder of this construction, assume that $\mathsf{R}(\mathsf{B}_j) \neq (0)$. Recall that the factor $\mathcal{F}_j$ can be described as the following balanced product$\colon$
$$
\mathcal{F}_j = \mathrm{U}(r_{1}) \underset{\mathrm{U}(r_{2})}{\otimes} \mathrm{U}(r_3) \otimes \cdots \otimes  \mathrm{U}(r_{p-3}) \underset{\mathrm{U}(r_{p-2})}{\otimes} \mathrm{U}(r_{p-1}) / \mathrm{U}(r_{p}).
$$

We construct the \emph{expanded rank data} $\mathsf{ER}(\mathsf{B}_j)$ by inserting intermediate integers into $\mathsf{R}(\mathsf{B}_j)$ in such a way that
\begin{enumerate}
	\item consecutive entries differ by $\pm 1$,
	\item the first (resp. last) entry is $r_0$ (resp. $r_p$), and
	\item the local maxima (resp. minima) are precisely the entries $r_{\mathrm{odd}}$ (resp. $r_\mathrm{even}$).
\end{enumerate}	
Write the expanded rank data $\mathsf{ER}(\mathsf{B}_j)$ as
$$
\mathsf{ER}(\mathsf{B}_j) = (r_0 = 0, 1, \dots, r_1 - 1, r_1, r_1 - 1, \dots, r_2 +1, r_2, r_2 + 1, \dots, r_p) \eqqcolon (\rho_0, \rho_1, \dots, \rho_q).
$$
To keep track of the positions of the original rank data $\mathsf{R}(\mathsf{B}_j)$ within $\mathsf{ER}(\mathsf{B}_j)$, we define indices $\sigma_i$ by 
$$
0 = \sigma_0 < \sigma_1 < \sigma_2 < \cdots < \sigma_p \, \mbox{ and } \, \rho_{\sigma_i} = r_i \mbox{ for all $i = 0, 1, \dots, p = |\mathsf{R}(\mathsf{B}_j)| -1$}.
$$
We next associate an index $\mathsf{i}(\ell) \in \{1, \dots, n\}$ to each $\ell \in \{ 1, \dots, q \}$ inductively as follows. The sequence $(\rho_0+1, \dots, \rho_q+1)$ is a subsequence of the profile after its zero entries are removed. Thus the set in the following definition is nonempty at every step. Set $\mathsf{i}(0) \coloneqq 0$ and define
$$
	\mathsf{i}(\ell) \coloneqq \min \bigl\{ j \in \{\mathsf{i}(\ell - 1) + 1, \dots, n\} \mid \tau(j) = \rho_\ell + 1\bigr\} \mbox{ for $\ell = 1, 2, \dots, q = |\mathsf{ER}(\mathsf{B}_j)| - 1$},\\
$$
Now let $i$ be an index such that $r_{i-1} < r_i$ and $r_{i+1} < r_i$. For an element 
$$
[(A_1, A_3, \dots, A_i, \dots, A_{p-1})] \in \mathcal{F}_j,
$$ 
let $\boldsymbol{\theta} = (\theta_1, \dots, \theta_n)$ and define diagonal matrices $D_{i-1,i}{(\boldsymbol{\theta})}, D_{i,i+1}{(\boldsymbol{\theta})} \in \mathrm{U}(r_i)$ by
\begin{equation}\label{def_di-1ii+1}
	\begin{cases}
		D_{i-1,i}(\boldsymbol{\theta})  \coloneqq \mathrm{diag} \left(d_{1,1}, \dots,  d_{k,k}, \dots, d_{r_i, r_i} \right) &\mbox{where $d_{k,k} = \exp \left(\sqrt{-1} \theta_{\mathsf{i}(\max(\sigma_{i-1}, \sigma_{i} + k - r_i))}\right)$} \\
		D_{i,i+1}(\boldsymbol{\theta}) \coloneqq \mathrm{diag} \left( d_{1,1}, \dots,  d_{k,k}, \dots, d_{r_i, r_i}\right) &\mbox{where $d_{k,k} = \exp \left(\sqrt{-1} \theta_{\mathsf{i}(\min(\sigma_{i+1} , \sigma_{i}  - k + r_i + 1))}\right).$}
	\end{cases}
\end{equation}
For simplicity, we often omit $\boldsymbol{\theta}$ and write $D_{i-1,i}$ in place of $D_{i-1,i}(\boldsymbol{\theta})$. Define a $\mathrm{T}$-action on $\mathcal{F}_j$ by
\begin{equation} \label{torus-action-F}
\begin{split}
	\mathrm{T} \times \mathcal{F}_j &\longrightarrow \mathcal{F}_j \\
	\bigl( D_{\boldsymbol{\theta}}, [(A_1, A_3, \dots, A_{p-1})] \bigr) &\longmapsto \bigl[(D_{0,1} A_1 D_{1,2}^{-1}, D_{2,3} A_3 D_{3,4}^{-1}, \dots, D_{p-2,p-1} A_{p-1} D_{p-1,p}^{-1}) \bigr].
\end{split}
\end{equation}

The following lemma guarantees that the above action is well-defined.
\begin{lemma}
Consider the diagonal matrices $D_{i-1,i}(\boldsymbol{\theta}), D_{i,i+1}(\boldsymbol{\theta})$ in~\eqref{def_di-1ii+1} and the block diagonal matrices $\mathrm{diag} (U^{-1}, I),\mathrm{diag} (V, I)$ in~\eqref{equ_groupleftact}. Then, for every $\boldsymbol{\theta}$, $U \in \mathrm{U}(r_{i-1})$, and $V \in \mathrm{U}(r_{i+1})$, we have 
$$
\begin{cases}
D_{i-1,i}(\boldsymbol{\theta}) \, \mathrm{diag} (U^{-1}, I) =  \mathrm{diag} (U^{-1}, I) \, D_{i-1,i}(\boldsymbol{\theta})\\
D_{i,i+1}(\boldsymbol{\theta}) \, \mathrm{diag} (V, I) =  \mathrm{diag} (V, I) \, D_{i,i+1}(\boldsymbol{\theta}) 
\end{cases}
$$
In particular, the $\mathrm{T}$-action in~\eqref{torus-action-F} is well-defined.
\end{lemma}

\begin{proof}
It follows from the fact that $D_{i-1,i}(\boldsymbol{\theta})$ is of the form $\mathrm{diag}(aI_{r_{i-1}}, a_{r_{i-1}+1}, \dots, a_{r_i})$ for some $a, a_{r_{i-1}+1}, \dots, a_{r_i} \in \mathrm{U}(1)$. The other case is analogous.
\end{proof}

Then the actions on the individual factors induce a diagonal $\mathrm{T}$-action on the product space.

We now explain a special case in which~\eqref{torus-action-F} has a particularly simple form. Assume that the rank data $\mathsf{R}(\mathsf{B}_j)$ associated with a block $\mathsf{B}_j$ are given by $(0, r, 0)$ for some $r \geq 1$. For $i=1,\ldots,r$, define
$$
\alpha_i \coloneqq \min\{s \mid \tau_j(s) = i + 1\}, \,\, \beta_i \coloneqq \max\{s \mid \tau_j(s) = r - i + 2\} + 1,
$$
where $\tau_j$ was defined in~\eqref{equ_ellji}. Then $\alpha_1 < \cdots < \alpha_r < \beta_1 < \cdots < \beta_r$. The corresponding factor $\mathcal{F}_j$ is diffeomorphic to $\mathrm{U}(r)$ and the induced maximal torus action on $\mathrm{U}(r)$ is given by
\begin{equation}\label{equ_Tactions}
\begin{split}
\mathrm{T} \times \mathrm{U}(r) &\longrightarrow \mathrm{U}(r) \\
\left(  D_{\boldsymbol{\theta}}, A
\right)
&\longmapsto \mathrm{diag} \bigl(e^{\sqrt{-1} \theta_{\alpha_1}}, \dots, e^{\sqrt{-1} \theta_{\alpha_r}} \bigr) \, A \, \mathrm{diag}\bigl(e^{-\sqrt{-1} \theta_{\beta_r}}, \dots, e^{-\sqrt{-1} \theta_{\beta_1}} \bigr). 
\end{split}
\end{equation}

\begin{example}
Consider the four blocks $\mathsf{B}_1, \dots, \mathsf{B}_4$ in Figure~\ref{figure_indicesaibi} as examples. Since
$$
\mathsf{R}(\mathsf{B}_1) = \mathsf{R}(\mathsf{B}_2) = (0,1,0), \quad \mathsf{R}(\mathsf{B}_3) = \mathsf{R}(\mathsf{B}_4) = (0,2,0),
$$ 
we have 
$$
\mathcal{F}_1 \simeq \mathcal{F}_2 \simeq \mathrm{U}(1) \,\, \mbox{ and } \,\, \mathcal{F}_3 \simeq \mathcal{F}_4 \simeq \mathrm{U}(2).
$$ 
The maximal torus actions on these factors are given as follows.
{\small
\begin{align*}
\bullet \,\,\, \mbox{(The $\mathrm{T}$-action on $\mathcal{F}_1 \simeq \mathrm{U}(1)$)} \quad 
&D_{\boldsymbol{\theta}} * \zeta = e^{\sqrt{-1} (\theta_{\alpha} - \theta_{\alpha + 1})} \zeta, \\
\bullet \,\,\, \mbox{(The $\mathrm{T}$-action on $\mathcal{F}_2 \simeq \mathrm{U}(1)$)} \quad 
&D_{\boldsymbol{\theta}} * \zeta = e^{\sqrt{-1} (\theta_{\alpha} - \theta_{\alpha + 4})} \zeta, \\
\bullet \,\,\, \mbox{(The $\mathrm{T}$-action on $\mathcal{F}_3 \simeq \mathrm{U}(2)$)} \quad 
&D_{\boldsymbol{\theta}} * 
\begin{bmatrix}
z_{1,1} & z_{1,2} \\
z_{2,1} & z_{2,2} 
\end{bmatrix} = 
\begin{bmatrix}
e^{\sqrt{-1} (\theta_{\alpha} - \theta_{\alpha+3})} z_{1,1} & e^{\sqrt{-1} (\theta_{\alpha} - \theta_{\alpha+2})}  z_{1,2} \\
e^{\sqrt{-1} (\theta_{\alpha+1} - \theta_{\alpha+3})}  z_{2,1} & e^{\sqrt{-1} (\theta_{\alpha+1} - \theta_{\alpha+2})}  z_{2,2}
\end{bmatrix}, \\
\bullet \,\,\, \mbox{(The $\mathrm{T}$-action on $\mathcal{F}_4 \simeq \mathrm{U}(2)$)} \quad 
&D_{\boldsymbol{\theta}} * 
\begin{bmatrix}
z_{1,1} & z_{1,2} \\
z_{2,1} & z_{2,2} 
\end{bmatrix} = 
\begin{bmatrix}
e^{\sqrt{-1} (\theta_{\alpha} - \theta_{\alpha+7})} z_{1,1} & e^{\sqrt{-1} (\theta_{\alpha} - \theta_{\alpha+5})}  z_{1,2} \\
e^{\sqrt{-1} (\theta_{\alpha+2} - \theta_{\alpha+7})}  z_{2,1} & e^{\sqrt{-1} (\theta_{\alpha+2} - \theta_{\alpha+5})}  z_{2,2}
\end{bmatrix}.
\end{align*}
}
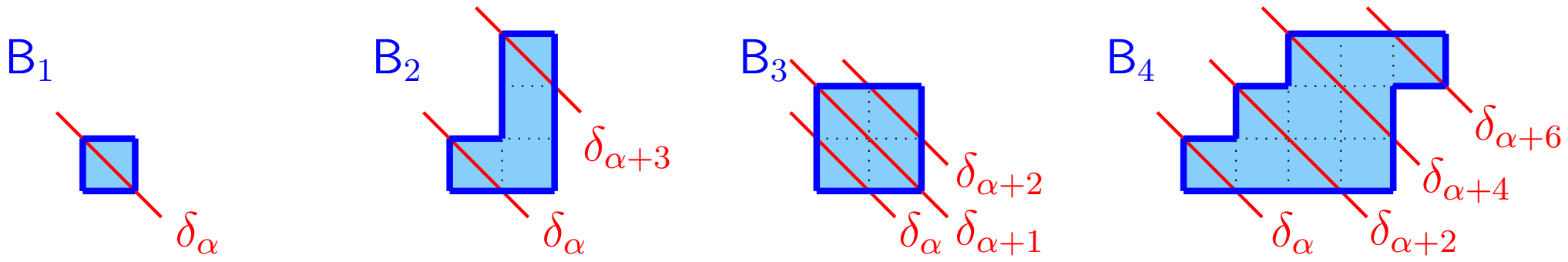
\begin{figure}[h]
\begin{center}
\vspace{-0.3cm}
\begin{tikzpicture}[scale=0.45]
\def\temp{0}
\fill[lightskyblue] (0+\temp,0) rectangle (1+\temp,1);
\draw[thin, dotted] (0+\temp,0) grid (1+\temp,1);

\draw[red, thick] (-0.5+\temp,1.5) -- (1.5+\temp,-0.5);

\node at (2.2+\temp, -0.8) {${\color{red}\delta_{\alpha}}$};

\node at (-1+\temp, 2.5) {${\color{blue}\mathsf{B}_1}$};

\draw[blue, ultra thick] (0+\temp,0) -- (1+\temp,0);
\draw[blue, ultra thick] (1+\temp,0) -- (1+\temp,1);
\draw[blue, ultra thick] (1+\temp,1) -- (0+\temp,1);
\draw[blue, ultra thick] (0+\temp,1) -- (0+\temp,0);

\def\temp{7}
\fill[lightskyblue] (0+\temp,0) rectangle (1+\temp,1);
\fill[lightskyblue] (1+\temp,0) rectangle (2+\temp,3);
\draw[thin, dotted] (0+\temp,0) grid (2+\temp,1);
\draw[thin, dotted] (1+\temp,2) grid (2+\temp,3);

\draw[red, thick] (-0.5+\temp,1.5) -- (1.5+\temp,-0.5);
\draw[red, thick] (0.5+\temp,3.5) -- (2.5+\temp,1.5);

\node at (2.2+\temp, -0.8) {${\color{red}\delta_{\alpha}}$};
\node at (3.4+\temp, 0.8) {${\color{red}\delta_{\alpha+3}}$};

\node at (-1+\temp, 2.5) {${\color{blue}\mathsf{B}_2}$};

\draw[blue, ultra thick] (0+\temp,0) -- (0+\temp,1);
\draw[blue, ultra thick] (0+\temp,0) -- (2+\temp,0);
\draw[blue, ultra thick] (2+\temp,0) -- (2+\temp,3);
\draw[blue, ultra thick] (2+\temp,3) -- (1+\temp,3);
\draw[blue, ultra thick] (1+\temp,3) -- (1+\temp,1);
\draw[blue, ultra thick] (1+\temp,1) -- (0+\temp,1);

\def\temp{14}
\fill[lightskyblue] (0+\temp,0) rectangle (2+\temp,2);
\draw[thin, dotted] (0+\temp,0) grid (2+\temp,2);

\draw[red, thick] (-0.5+\temp,1.5) -- (1.5+\temp,-0.5);
\draw[red, thick] (-0.5+\temp,2.5) -- (2.5+\temp,-0.5);
\draw[red, thick] (0.5+\temp,2.5) -- (2.5+\temp,0.5);

\node at (2+\temp, -0.8) {${\color{red}\delta_{\alpha}}$};
\node at (3.5+\temp, -0.8) {${\color{red}\delta_{\alpha+1}}$};
\node at (3.5+\temp, 0.3) {${\color{red}\delta_{\alpha+2}}$};

\node at (-1+\temp, 2.5) {${\color{blue}\mathsf{B}_3}$};

\draw[blue, ultra thick] (0+\temp,0) -- (2+\temp,0);
\draw[blue, ultra thick] (2+\temp,0) -- (2+\temp,2);
\draw[blue, ultra thick] (2+\temp,2) -- (0+\temp,2);
\draw[blue, ultra thick] (0+\temp,2) -- (0+\temp,0);

\def\temp{21}
\fill[lightskyblue] (0+\temp,0) rectangle (1+\temp,1);
\fill[lightskyblue] (1+\temp,0) rectangle (4+\temp,2);
\fill[lightskyblue] (2+\temp,2) rectangle (5+\temp,3);

\draw[thin, dotted] (1+\temp,0) grid (4+\temp,2);
\draw[thin, dotted] (3+\temp,2) grid (3+\temp,3);
\draw[thin, dotted] (4+\temp,2) grid (4+\temp,3);

\draw[red, thick] (-0.5+\temp,1.5) -- (1.5+\temp,-0.5);
\draw[red, thick] (0.5+\temp,2.5) -- (3.5+\temp,-0.5);
\draw[red, thick] (1.5+\temp,3.5) -- (4.5+\temp,0.5);
\draw[red, thick] (3.5+\temp,3.5) -- (5.5+\temp,1.5);

\node at (2.1+\temp, -0.8) {${\color{red}\delta_{\alpha}}$};
\node at (4.4+\temp, -0.8) {${\color{red}\delta_{\alpha+2}}$};
\node at (5.4+\temp, 0.2) {${\color{red}\delta_{\alpha+4}}$};

\node at (6.4+\temp, 1.2) {${\color{red}\delta_{\alpha+6}}$};

\node at (-1+\temp, 2.5) {${\color{blue}\mathsf{B}_4}$};

\draw[blue, ultra thick] (0+\temp,0) -- (0+\temp,1);
\draw[blue, ultra thick] (0+\temp,0) -- (4+\temp,0);
\draw[blue, ultra thick] (4+\temp,0) -- (4+\temp,2);
\draw[blue, ultra thick] (4+\temp,2) -- (5+\temp,2);
\draw[blue, ultra thick] (5+\temp,2) -- (5+\temp,3);
\draw[blue, ultra thick] (5+\temp,3) -- (3+\temp,3);
\draw[blue, ultra thick] (3+\temp,3) -- (3+\temp,3);
\draw[blue, ultra thick] (3+\temp,3) -- (2+\temp,3);
\draw[blue, ultra thick] (2+\temp,3) -- (2+\temp,2);
\draw[blue, ultra thick] (2+\temp,2) -- (1+\temp,2);
\draw[blue, ultra thick] (1+\temp,2) -- (1+\temp,1);
\draw[blue, ultra thick] (1+\temp,1) -- (0+\temp,1);
\end{tikzpicture}
\end{center}
\caption{The maximal torus action on $\mathcal{F}_1, \dots, \mathcal{F}_4$.}\label{figure_indicesaibi}
\end{figure}
\end{example}

We state the main theorem of this section.

\begin{theorem}\label{torus-action-on-the-factor}
	Consider the diffeomorphism~\eqref{equ_GZfiberfactor}
$$
	\Phi^{-1}_\lambda(\mathbf{u}) \simeq \mathcal{F}_1 \times \dots \times \mathcal{F}_\sigma,
$$
where the two sides are equipped with the following $\mathrm{T}$-actions$\colon$
	\begin{enumerate}
		\item	 the maximal torus action on $\Phi^{-1}_\lambda (\mathbf{u})$ induced by the conjugation action~\eqref{equ_Taction} and 
		\item the diagonal maximal torus action on $\mathcal{F}_1 \times \dots \times \mathcal{F}_\sigma$ induced by the actions defined in~\eqref{torus-action-F}. 
	\end{enumerate}
	Then this diffeomorphism is $\mathrm{T}$-equivariant.
\end{theorem}

We then obtain a homeomorphism between the quotient spaces.

\begin{corollary}\label{cor_mainthm1}
Let $\mathrm{T}_\mathrm{eff} \coloneqq (\mathrm{S}^1)^n / \mathrm{diag}(\mathrm{S}^1)$. Then the diffeomorphism~\eqref{equ_GZfiberfactor} induces a homeomorphism 
$$
\Phi^{-1}_\lambda(\mathbf{u}) / \mathrm{T}_\mathrm{eff} \simeq (\mathcal{F}_1 \times \dots \times \mathcal{F}_\sigma) / \mathrm{T}_\mathrm{eff}.
$$
Moreover, if the induced $\mathrm{T}_{\mathrm{eff}}$-action is free, this homeomorphism is a diffeomorphism.
\end{corollary}

Since both the factors $\mathcal{F}_j$ and their $\mathrm{T}$-actions depend only on the face $f$, the quotient is independent of the choice of $\mathbf{u}$ in the relative interior of $f$. Thus we obtain the following.

\begin{corollary}\label{cor_mainthm2}
Let $\mathrm{T}_\mathrm{eff} \coloneqq (\mathrm{S}^1)^n / \mathrm{diag}(\mathrm{S}^1)$. If $\mathbf{u}$ and $\mathbf{u}^\prime$ are in the relative interior of the same face, then the corresponding quotients are homeomorphic, that is,
$$
\Phi^{-1}_\lambda(\mathbf{u}) / \mathrm{T}_\mathrm{eff} \simeq \Phi^{-1}_\lambda(\mathbf{u}^\prime) / \mathrm{T}_\mathrm{eff}. 
$$
\end{corollary}

\begin{remark}
Even if $\Phi^{-1}_\lambda(\mathbf{u})$ and $\Phi^{-1}_\lambda(\mathbf{u}^\prime)$ are diffeomorphic, their quotient spaces need not be homeomorphic when $\mathbf{u}$ and $\mathbf{u}'$ lie in different faces; see Example~\ref{exam_974400}.
\end{remark}
	
The proof of Theorem~\ref{torus-action-on-the-factor} will be given at the end of this section.

\subsection{The maximal torus action on the towers of bundles}	

We begin by describing the $\mathrm{T}$-action on the tower~\eqref{equ_diagramO}. The space $\mathcal{O}_{j, \dots, k}$ in~\eqref{equ_Ojdotsk} inherits a $\mathrm{T}$-action from the $\mathrm{T}$-action on $\mathcal{O}_\lambda$ defined in~\eqref{equ_Taction}. Explicitly, the induced $\mathrm{T}$-action on $\mathcal{O}_{j, \dots, k}$ is given by
\begin{equation}\label{T-action-orbit}
	\mathrm{T} \times \mathcal{O}_{j, \dots, k} \longrightarrow \mathcal{O}_{j, \dots, k}, \quad (D_{\boldsymbol{\theta}}, A) \longmapsto D_{\boldsymbol{\theta}}^{(j)} \, A \, \bigl(D_{\boldsymbol{\theta}}^{(j)}\bigr)^{-1}
\end{equation}
where $D_{\boldsymbol{\theta}}$ is defined in~\eqref{equ_defDboldtheta} and $D_{\boldsymbol{\theta}}^{(j)} = \mathrm{diag} \bigl( e^{\sqrt{-1} \theta_1}, \dots, e^{\sqrt{-1} \theta_j}\bigr)$ is the $(j \times j)$ leading principal submatrix of $D_{\boldsymbol{\theta}}$. For $1 \leq \alpha \leq \beta \leq n$, let 
\begin{equation}\label{equ_Tab}
\mathrm{T}_\alpha^\beta \coloneqq \left\{ \mathrm{diag}(1, \dots, 1, e^{\sqrt{-1} \theta_\alpha}, \dots, e^{\sqrt{-1} \theta_\beta}, 1, \dots, 1) \right\},
\end{equation}
a subgroup of $\mathrm{T}$. Note that the subgroup $\mathrm{T}^n_{j+1} \simeq (\mathrm{S}^1)^{n-j}$ acts trivially on $\mathcal{O}_{j, \dots, k}$.
With respect to the $\mathrm{T}$-action~\eqref{T-action-orbit}, the projection and inclusion maps in~\eqref{equ_diagramO} are $\mathrm{T}$-equivariant. We omit the proof.

\begin{lemma}\label{lemma_projectionamdinclustionTequi}
	The projection maps $\mathcal{P}$ and the inclusion maps $\mathcal{I}$ in~\eqref{equ_diagramO} are $\mathrm{T}$-equivariant.
\end{lemma}


We now define $\mathrm{T}$-actions on $\mathrm{G}_j/\mathrm{H}_j$ and $\mathrm{G}_j/\mathrm{L}_j$ so that the diffeomorphisms in~\eqref{equ_rhojdotsk} are $\mathrm{T}$-equivariant. 

\begin{definition}
The $\mathrm{T}$-action on $\mathrm{G}_j/\mathrm{H}_j$ is defined by
\begin{equation}
	\begin{split}
		\mathrm{T} \times \mathrm{G}_j/\mathrm{H}_j &\longrightarrow \mathrm{G}_j/\mathrm{H}_j, \\
		(D_{\boldsymbol{\theta}}, g_j \mathrm{H}_j)  &\longmapsto D_{\boldsymbol{\theta}}^{(j)}\, g_j \mathrm{H}_j = \mathrm{diag}(e^{\sqrt{-1} \theta_1}, \dots, e^{\sqrt{-1} \theta_j}) \, g_j \mathrm{H}_j.
	\end{split}
\end{equation} 
\end{definition}

We next define the $\mathrm{T}$-action on $\mathrm{G}_j/\mathrm{L}_j$. Since matrices in $\mathrm{G}_j$ and $\mathcal{O}_{j+1,j}$ have different sizes, to make $\psi_{j+1,j}$ in~\eqref{equ_diffeo2} equivariant, we incorporate the $(j+1)$-th circle factor into the action on $\mathrm{G}_j / \mathrm{L}_j$ as follows.

\begin{definition}
The $\mathrm{T}$-action on $\mathrm{G}_j/\mathrm{L}_j$ is defined by
\begin{equation}\label{equ_actionGjLj}
	\begin{split}
		\mathrm{T} \times \mathrm{G}_j/\mathrm{L}_j &\longrightarrow \mathrm{G}_j/\mathrm{L}_j, \\
		(D_{\boldsymbol{\theta}}, g_j \mathrm{L}_j)  &\longmapsto {\color{blue} e^{-\sqrt{-1} \theta_{j+1}}}D_{\boldsymbol{\theta}}^{(j)}\, g_j \mathrm{L}_j = \mathrm{diag}(e^{\sqrt{-1} (\theta_1 - \theta_{j+1})}, \dots, e^{\sqrt{-1} (\theta_j - \theta_{j+1})}) \, g_j \mathrm{L}_j.
	\end{split}
\end{equation}
\end{definition}

Note that $\mathrm{T}^n_{j+1}$ (resp. $\mathrm{T}^n_{j+2}$) acts trivially on $\mathrm{G}_j/\mathrm{H}_j$ (resp. $\mathrm{G}_j/\mathrm{L}_j$).
Recall that for each $\xi \in \mathcal{O}_{j}$ (resp. $\xi \in \mathcal{O}_{j+1, j}$), we have the diffeomorphism $\psi_j$ in~\eqref{equ_diffeo1} (resp. $\psi_{j+1,j}$ in~\eqref{equ_diffeo2}).
	
\begin{lemma}\label{lemma_Tequirho}
The following statements hold.
\begin{enumerate}
\item For every choice of $\xi \in \mathcal{O}_{j}$, the corresponding diffeomorphism $\psi_j$ is $\mathrm{T}$-equivariant.
\item For every choice of $\xi \in \mathcal{O}_{j+1, j}$, the corresponding diffeomorphism $\psi_{j+1,j}$ is $\mathrm{T}$-equivariant.
\end{enumerate}
\end{lemma}

\begin{proof}
It is straightforward to check that $\psi_j$ is $\mathrm{T}$-equivariant. We prove only the $\mathrm{T}$-equivariance of $\psi_{j+1,j}$. By definition, we have
\begin{equation}\label{equ_rhocal1}
\begin{split}
\psi_{j+1,j}(D_{\boldsymbol{\theta}} * g_j \mathrm{L}_j) &= \psi_{j+1,j} \bigl(e^{-\sqrt{-1} \theta_{j+1}} D_{\boldsymbol{\theta}}^{(j)} g_j \mathrm{L}_j \bigr) \\ 
&= \iota_j \bigl( e^{-\sqrt{-1} \theta_{j+1}} D_{\boldsymbol{\theta}}^{(j)} \bigr) \iota_j(g_j) \, \xi \, \iota_j(g_j)^{-1} \,
\iota_j \bigl(e^{-\sqrt{-1} \theta_{j+1}} D_{\boldsymbol{\theta}}^{(j)} \bigr)^{-1}.
\end{split}
\end{equation}
Observe that
\begin{align}
&\iota_j(g_j) \, \xi \, \iota_j(g_j)^{-1}  = (e^{\sqrt{-1} \theta_{j+1}} I_{j+1}) \iota_j(g_j) \, \xi \, \iota_j(g_j)^{-1} (e^{-\sqrt{-1} \theta_{j+1}} I_{j+1}) \label{equ_rhocal2}\\
&\iota_j \bigl( e^{-\sqrt{-1} \theta_{j+1}} D_{\boldsymbol{\theta}}^{(j)} \bigr) (e^{\sqrt{-1} \theta_{j+1}} I_{j+1}) = D_{\boldsymbol{\theta}}^{(j+1)} \label{equ_rhocal3}.
\end{align}
Here, $I_{j+1}$ is the $(j+1) \times (j+1)$ identity matrix. Combining~\eqref{equ_rhocal1},~\eqref{equ_rhocal2},~\eqref{equ_rhocal3},~\eqref{T-action-orbit}, we obtain
$$
\psi_{j+1,j} \bigl(D_{\boldsymbol{\theta}} * g_j \mathrm{L}_j \bigr) = D_{\boldsymbol{\theta}}^{(j+1)} \iota_j(g_j) \, \xi \, \iota_j(g_j)^{-1} \bigl( D_{\boldsymbol{\theta}}^{(j+1)} \bigr)^{-1} = D_{\boldsymbol{\theta}} * \psi_{j+1,j}( g_j \mathrm{L}_j).
$$  
Hence $\psi_{j+1,j}$ is $\mathrm{T}$-equivariant.
\end{proof}

We next show that the projection and  inclusion maps in~\eqref{equ_diagramQini} are $\mathrm{T}$-equivariant.

\begin{lemma}
	The projection maps $\mathrm{P}$ and the inclusion maps $\mathrm{I}$ in~\eqref{equ_diagramQini} are $\mathrm{T}$-equivariant.
\end{lemma}

\begin{proof}
	Since $(a \, I_j) \xi (a \, I_j)^{-1} = \xi$ for every $a \in \mathrm{U}(1)$, we have $a \, I_j \in \mathrm{H}_j$ (the stabilizer of $\xi$) and thus
		\begin{align*}
		\mathrm{P} ( D_{\boldsymbol{\theta}} * g_j \mathrm{L}_j) &= \mathrm{P} \bigl(e^{-\sqrt{-1} \theta_{j+1}} D_{\boldsymbol{\theta}}^{(j)} \, g_j \mathrm{L}_j \bigr) = e^{-\sqrt{-1} \theta_{j+1}} D_{\boldsymbol{\theta}}^{(j)} \, g_j \mathrm{H}_j \\
		&= D_{\boldsymbol{\theta}}^{(j)} \, g_j \, (e^{-\sqrt{-1} \theta_{j+1}} I_j)  \, \mathrm{H}_j = D_{\boldsymbol{\theta}}^{(j)} \, g_j \, \mathrm{H}_j =  D_{\boldsymbol{\theta}} * \mathrm{P}( g_j \mathrm{L}_j ).
		\end{align*}
		Since $a I_{j+1} \in \mathrm{H}_{j+1}$ for every $a \in \mathrm{U}(1)$, using~\eqref{equ_rhocal3}, we have 
		\begin{align*}
			\mathrm{I} ( D_{\boldsymbol{\theta}} * g_j \mathrm{L}_j) &=
			\mathrm{I} \bigl(e^{-\sqrt{-1} \theta_{j+1}} D_{\boldsymbol{\theta}}^{(j)} \, g_j \mathrm{L}_j \bigr) 
			=
			\iota_j \bigl(e^{-\sqrt{-1} \theta_{j+1}} D_{\boldsymbol{\theta}}^{(j)} g_j \bigr) \mathrm{H}_{j+1} \\
			&= 
			\iota_j \bigl(e^{-\sqrt{-1} \theta_{j+1}} D_{\boldsymbol{\theta}}^{(j)} g_j \bigr) \bigl(e^{\sqrt{-1} \theta_{j+1}} I_{j+1} \bigr) \mathrm{H}_{j+1} = D_{\boldsymbol{\theta}}^{(j+1)} \iota_j(g_j) \mathrm{H}_{j+1} = D_{\boldsymbol{\theta}} * \mathrm{I}(g_j \mathrm{L}_j).
		\end{align*}
\end{proof}

We now construct $\mathrm{T}$-equivariant diffeomorphisms between the two towers~\eqref{equ_diagramO} and~\eqref{equ_diagramQ2}. For this purpose, we state some general lemmas.
	
\begin{lemma}\label{inside}
	Let $\mathrm{G}$ be a Lie group and let $X, Y$, and $Z$ be smooth manifolds equipped with smooth $\mathrm{G}$-actions. Suppose that $f \colon X \rightarrow Z$ and $g \colon Y \rightarrow Z$ are $\mathrm{G}$-equivariant smooth maps and $g$ is a submersion. Then the pullback $f^*Y$ is a smooth manifold equipped with the natural $\mathrm{G}$-action $h * (x,y) \coloneqq (h * x, h * y)$
and both canonical projections are $\mathrm{G}$-equivariant.
\end{lemma}

\begin{lemma} \label{universal}
Let $\mathrm{G}$ be a Lie group and consider the following two
Cartesian squares in the category of smooth $\mathrm{G}$-manifolds as in Lemma~\ref{inside}. 
{\small
\vspace{-0.1cm}
\begin{equation*}
\xymatrix{
f^*Y \ar^\delta[r] \ar_\gamma[d] & Y \ar^g[d] && f^{\prime *}Y^\prime \ar^{\delta^\prime}[r] \ar_{\gamma^\prime}[d] & Y^\prime \ar^{g^\prime}[d]\\
X \ar^{f}[r] & Z && X^\prime \ar^{f^\prime}[r] & Z^\prime
}
\end{equation*}
}
Suppose that there are $\mathrm{G}$-equivariant diffeomorphisms 
$$
	\psi_X \colon X \longrightarrow X^\prime, \,\, \psi_Y \colon Y \longrightarrow Y^\prime,  \mbox{ and } \psi_Z \colon Z \longrightarrow Z^\prime
$$ 
satisfying $\psi_Z \circ f = f^\prime \circ \psi_X$ and $\psi_Z \circ g = g^\prime \circ \psi_Y$. Then the induced map given by $\psi(x,y)=(\psi_X(x),\psi_Y(y))$ is a $\mathrm{G}$-equivariant diffeomorphism making the following diagram commute.
{\tiny
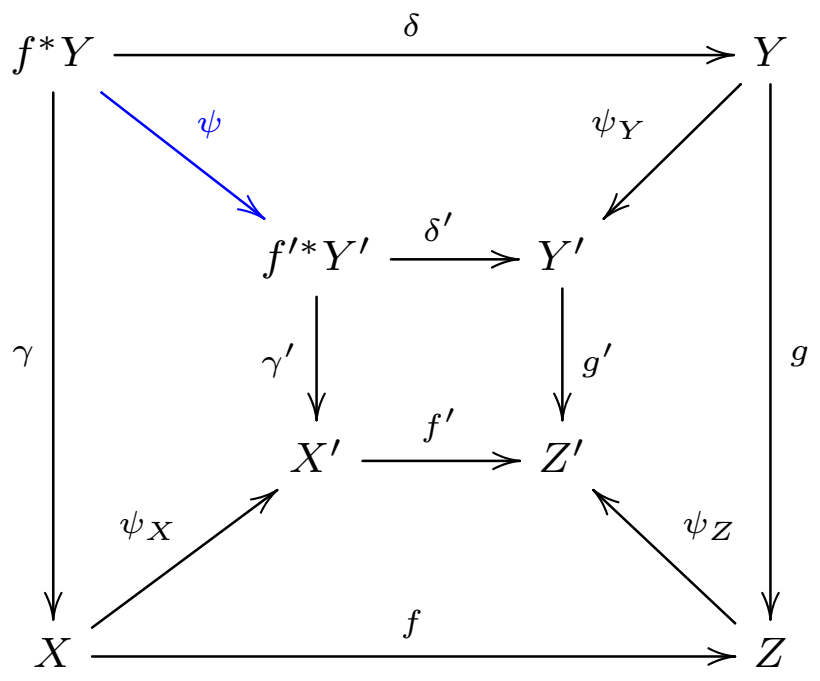
\begin{equation*}
\xymatrix{
f^{*}Y \ar^{\delta}[rrr] \ar_{\gamma}[ddd] \ar@[blue][rd]^{{\color{blue}\psi}} &&& Y \ar_{\psi_Y}[ld] \ar^{g}[ddd]\\
&f^{\prime *}Y^\prime \ar^{\delta^\prime}[r] \ar_{\gamma^\prime}[d] & Y^\prime \ar^{g^\prime}[d]&\\
&X^\prime \ar^{f^\prime}[r] & Z^\prime&\\
X \ar^{\psi_X}[ru] \ar^{f}[rrr]  &&& Z \ar_{\psi_Z}[lu]
}
\end{equation*}
}
\end{lemma}

We begin with the staircase diagram in~\eqref{equ_diagramQini}. By applying Lemma~\ref{inside} to each Cartesian square in the tower~\eqref{equ_diagramQ2}, we have a natural $\mathrm{T}$-action on the space $\mathsf{Q}_{j, \dots, k}$ in~\eqref{equ_mathcalQj}. Explicitly, this $\mathrm{T}$-action is given by
\begin{equation}
\begin{split}
\mathrm{T} \times \mathsf{Q}_{j, \dots, k} &\longrightarrow \mathsf{Q}_{j, \dots, k} \\
\big(D_{\boldsymbol{\theta}}, [(g_k \mathrm{L}_k, \dots, g_{j-1} \mathrm{L}_{j-1})] \bigr) &\longmapsto \bigl[ \bigl(e^{-\sqrt{-1} \theta_{k+1}} D_{\boldsymbol{\theta}}^{(k)} \, g_k \mathrm{L}_k, \dots, e^{-\sqrt{-1} \theta_{j}} D_{\boldsymbol{\theta}}^{(j-1)} \, g_{j-1} \mathrm{L}_{j-1} \bigr) \bigr].
\end{split}
\end{equation}

By Lemma~\ref{lemma_Tequirho}, the diffeomorphisms relating the spaces in the staircase diagram are $\mathrm{T}$-equivariant. Hence, we obtain the $\mathrm{T}$-equivariant commutative diagram~\eqref{equ_diagramQ}. By applying Lemma~\ref{universal} inductively, we obtain a $\mathrm{T}$-equivariant diffeomorphism between
$$
\mathrm{G}_k/\mathrm{L}_k \underset{\mathrm{G}_{k+1}/\mathrm{H}_{k+1}}{\times} \mathrm{G}_{k+1} /\mathrm{L}_{k+1} \underset{\mathrm{G}_{k+2}/\mathrm{H}_{k+2}}{\times} \dots \underset{\mathrm{G}_{j-1}/\mathrm{H}_{j-1}}{\times} \mathrm{G}_{j-1}/\mathrm{L}_{j-1} \simeq \mathcal{O}_{k+1,k} \underset{\mathcal{O}_{k+1}}{\times}  \mathcal{O}_{k+2,k+1} \underset{\mathcal{O}_{k+2}}{\times} \dots \underset{\mathcal{O}_{j-1}}{\times} \mathcal{O}_{j,j-1}.
$$
Moreover, the diffeomorphism~\eqref{equ_Ofiberprod} is induced by taking leading principal submatrices and hence $\mathrm{T}$-equivariant. Consequently, since $\psi_{j, \dots, k}$ is the composition of these two $\mathrm{T}$-equivariant diffeomorphisms, it is $\mathrm{T}$-equivariant.

We have thus proved the following proposition.

\begin{proposition}
	The diffeomorphism $\psi_{j, \dots, k} \colon \mathsf{Q}_{j, \dots, k} \longrightarrow \mathcal{O}_{j, \dots, k}$ in~\eqref{equ_rhojdotsk} is $\mathrm{T}$-equivariant.
\end{proposition}

\begin{corollary}\label{cor_iso22equ}
The diffeomorphisms~\eqref{equ_iso11} and~\eqref{equ_iso22} are $\mathrm{T}$-equivariant.
\end{corollary}

\subsection{The maximal torus action on the balanced products}		

In this subsection, we show that the diffeomorphism~\eqref{equ_iso33} is $\mathrm{T}$-equivariant.

We define the maximal torus action on the balanced product description~\eqref{only balanced} that is compatible with the conjugation action on the Gelfand--Zeitlin fiber.
	
Note that the domain of $\kappa$ is obtained from the fiber product~\eqref{equ_mathcalQj}. The action in~\eqref{equ_actionGjLj} lifts to $G_{k}$ by $g_{k}\mapsto e^{-\sqrt{-1}\theta_{k+1}}D_{\boldsymbol{\theta}}^{(k)}g_{k}$. We use this lift to define the action on the domain of $\kappa$.

\begin{definition} \label{torus-action-balanced-product_domain}
Suppose that $X$ is equipped with commuting smooth actions of $\mathrm{L}_{k+1}$ and $\mathrm{T}$. We define a $\mathrm{T}$-action on the domain of $\kappa$ by
\begin{equation}\label{equ_torusactionbal}
	\begin{split}
		\mathrm{T} \times \mathrm{G}_k/ \mathrm{L}_k \underset{\mathrm{G}_{k+1}/\mathrm{H}_{k+1}}{\times} \mathrm{G}_{k+1} \underset{\mathrm{L}_{k+1}}{\otimes} X &\longrightarrow \mathrm{G}_k/ \mathrm{L}_k \underset{\mathrm{G}_{k+1}/\mathrm{H}_{k+1}}{\times} \mathrm{G}_{k+1} \underset{\mathrm{L}_{k+1}}{\otimes} X \\
		\bigl( D_{\boldsymbol{\theta}}, [(g_k \mathrm{L}_k,\, g_{k+1} \otimes x)] \bigr) &\longmapsto \bigl( e^{-\sqrt{-1} \theta_{k+1}} D_{\boldsymbol{\theta}}^{(k)} g_k \mathrm{L}_k, e^{-\sqrt{-1} \theta_{k+2}} D_{\boldsymbol{\theta}}^{(k+1)} g_{k+1} \otimes D_{\boldsymbol{\theta}} * x \bigr).
	\end{split}
\end{equation}
\end{definition}

\begin{definition} \label{torus-action-balanced-product}
Suppose that $X$ is equipped with commuting smooth actions of $\mathrm{L}_{k+1}$ and $\mathrm{T}$. We define a $\mathrm{T}$-action on the codomain of $\kappa$ by
\begin{equation}\label{balancedproductactioneq}
	\begin{split}
		\mathrm{T} \times \mathrm{G}_k \underset{\mathrm{L}_{k}}{\otimes} \mathrm{H}_{k+1} \underset{\mathrm{L}_{k+1}}{\otimes} X &\longrightarrow \mathrm{G}_k \underset{\mathrm{L}_{k}}{\otimes} \mathrm{H}_{k+1} \underset{\mathrm{L}_{k+1}}{\otimes} X \\
		\bigl( D_{\boldsymbol{\theta}}, (g_k \otimes h_{k+1} \otimes x) \bigr) &\longmapsto \bigl( e^{-\sqrt{-1} \theta_{k+1}} D_{\boldsymbol{\theta}}^{(k)} g_k \otimes e^{\sqrt{-1}(\theta_{k+1} - \theta_{k+2})} h_{k+1} \otimes (D_{\boldsymbol{\theta}} * x) \bigr).
	\end{split}
\end{equation}
\end{definition}

The action in~\eqref{equ_torusactionbal} preserves the fiber product condition and both actions commute with the balancing actions. In~\eqref{balancedproductactioneq}, it follows from the centrality of the scalar factor on $H_{k+1}$ and the commutativity of the $L_{k+1}$-action and $\mathrm{T}$-action on $X$. Thus both actions are well-defined.
	
\begin{proposition} \label{kappa T}
The diffeomorphism $\kappa$ in~\eqref{equ_kappamap} is $\mathrm{T}$-equivariant.
\end{proposition}
	
\begin{proof}
To show that $\kappa$ is $\mathrm{T}$-equivariant, we compute
{\small
\begin{align*}
	\kappa \bigl( D_{\boldsymbol{\theta}} * [(g_k \mathrm{L}_k,\, g_{k+1} \otimes x)] \bigr) &= e^{-\sqrt{-1} \theta_{k+1}} D_{\boldsymbol{\theta}}^{(k)} g_k \otimes \iota_k \bigl(e^{-\sqrt{-1} \theta_{k+1}} D_{\boldsymbol{\theta}}^{(k)} g_{k} \bigr)^{-1} e^{-\sqrt{-1} \theta_{k+2}} D_{\boldsymbol{\theta}}^{(k+1)} g_{k+1} \otimes (D_{\boldsymbol{\theta}} * x) \\
	&= e^{-\sqrt{-1} \theta_{k+1}} D_{\boldsymbol{\theta}}^{(k)} g_k  \otimes e^{\sqrt{-1}(\theta_{k+1} - \theta_{k+2})} \iota_k(g_k)^{-1} g_{k+1} \otimes (D_{\boldsymbol{\theta}} * x) \\
	&= D_{\boldsymbol{\theta}} * (g_k \otimes \iota_k(g_k)^{-1} g_{k+1} \otimes x) \\
	&= D_{\boldsymbol{\theta}} * \kappa \bigl( [(g_k \mathrm{L}_k,\,  g_{k+1} \otimes x)] \bigr). 
\end{align*}
}
Therefore, $\kappa$ is $\mathrm{T}$-equivariant.
\end{proof}
	
Since the diffeomorphism~\eqref{equ_iso33} is 	given by a composition of maps of the form $\kappa$, we obtain the following corollary.
	
\begin{corollary}\label{cor_iso33equ}
The diffeomorphism~\eqref{equ_iso33} is $\mathrm{T}$-equivariant.	
\end{corollary}

\subsection{The maximal torus action on the direct product decompositions}	

The goal of this subsection is to show that the diffeomorphism~\eqref{equ_iso44} is $\mathrm{T}$-equivariant. Recall that the subgroups $\mathrm{H}_j$ and $\mathrm{L}_j$ of $\mathrm{G}_j$ are products of unitary groups. The $\mathrm{T}$-action on each unitary factor is given by multiplication by a scalar. Consequently, the $\mathrm{T}$-action on the balanced product is obtained by applying these scalar actions to the individual factors. Since the diffeomorphism from the balanced product~\eqref{only balanced} to the product of balanced products is given by the isomorphism~\eqref{equ_balacedproduct}, it is $\mathrm{T}$-equivariant with respect to these factorwise actions.

Next, we examine how the $\mathrm{T}$-actions are transformed under the reduction of each balanced product factor by successively cancelling the intermediate balanced products. The following proposition describes how the $\mathrm{T}$-actions simplify under these cancellations.
	
\begin{proposition} \label{prop:induced-torus-action}
Suppose that the balanced products on the left hand sides in Proposition~\ref{prop:simplification} are equipped with the maximal torus action given by
\begin{equation} \label{action-on-AB}
	(D_{\boldsymbol{\theta}} , (A \otimes B)) \longmapsto \bigl( e^{\sqrt{-1}(\theta_{j-1}-\theta_j)}A \otimes e^{\sqrt{-1}(\theta_j-\theta_{j+1})}B \bigr).
\end{equation}
Define the maximal torus action on the right hand side as follows.
\begin{enumerate}
\item \text{(Adjacent cancellation)}
$$
\mathrm{U}(r) \underset{\mathrm{U}(r)}{\otimes} \mathrm{U}(r) \simeq \mathrm{U}(r), \quad \mbox{$A \otimes B \longmapsto AB \eqqcolon C$}
$$
equipped with the maximal torus action on the codomain $\mathrm{U}(r)$ defined by
$$
(D_{\boldsymbol{\theta}} , C) \longmapsto e^{\sqrt{-1}\theta_{j-1}}Ce^{-\sqrt{-1}\theta_{j+1}} = e^{\sqrt{-1}(\theta_{j-1}-\theta_{j+1})}C.
$$			
\item \text{(Left cancellation)}
$$	
\mathrm{U}(r) \underset{\mathrm{U}(r)}{\otimes}\mathrm{U}(r+1) \simeq \mathrm{U}(r+1), \quad \mbox{$A \otimes B \longmapsto (\mathrm{diag}(A ,1))B \eqqcolon C$},
$$
equipped with the maximal torus action on the codomain $\mathrm{U}(r+1)$ defined by			
\begin{align*}
(D_{\boldsymbol{\theta}} , C) &\longmapsto \operatorname{diag} \bigl( e^{\sqrt{-1}\theta_{j-1}}, \dots, e^{\sqrt{-1}\theta_{j-1}}, e^{\sqrt{-1}\theta_j} \bigr) \,C\, e^{-\sqrt{-1}\theta_{j+1}} \\
&= \operatorname{diag} \bigl( e^{\sqrt{-1}(\theta_{j-1}-\theta_{j+1})}, \dots, e^{\sqrt{-1}(\theta_{j-1}-\theta_{j+1})}, e^{\sqrt{-1}(\theta_{j}-\theta_{j+1})} \bigr) \,C.
\end{align*}
\item \text{(Right cancellation)}
$$
\mathrm{U}(r) \underset{\mathrm{U}(r-1)}{\otimes}\mathrm{U}(r-1) \simeq \mathrm{U}(r), \quad A \otimes B \longmapsto \mbox{$A(\mathrm{diag}(B ,1)) \eqqcolon C$},
$$
equipped with the maximal torus action on the codomain $\mathrm{U}(r)$ defined by			
\begin{align*}
(D_{\boldsymbol{\theta}}, C) &\longmapsto e^{\sqrt{-1}\theta_{j-1}} \,C\, \operatorname{diag} \bigl( e^{-\sqrt{-1}\theta_{j+1}}, \dots, e^{-\sqrt{-1}\theta_{j+1}}, e^{-\sqrt{-1}\theta_j} \bigr) \\
&= C\, \operatorname{diag} \bigl( e^{\sqrt{-1}(\theta_{j-1}-\theta_{j+1})}, \dots, e^{\sqrt{-1}(\theta_{j-1}-\theta_{j+1})}, e^{\sqrt{-1}(\theta_{j-1}-\theta_{j})} \bigr).
\end{align*}
\end{enumerate}
Then the diffeomorphisms (1), (2), and (3) are $\mathrm{T}$-equivariant.
\end{proposition}	
	
\begin{proof}
We verify the $\mathrm{T}$-equivariance of the left cancellation since the other cases are proved similarly. We compute
\begin{align*}
	D_{\boldsymbol{\theta}} * (A \otimes B) &= \bigl( e^{\sqrt{-1}(\theta_{j-1}-\theta_j)}A \otimes e^{\sqrt{-1}(\theta_j-\theta_{j+1})}B \bigr) = \mathrm{diag} \bigl(e^{\sqrt{-1}(\theta_{j-1}-\theta_j)}A, 1\bigr) e^{\sqrt{-1}(\theta_j-\theta_{j+1})}B \\
	&= \operatorname{diag} \bigl( e^{\sqrt{-1}(\theta_{j-1}-\theta_{j+1})}, \dots, e^{\sqrt{-1}(\theta_{j-1}-\theta_{j+1})}, e^{\sqrt{-1}(\theta_{j}-\theta_{j+1})} \bigr) \mathrm{diag}(A, 1)B \\
	&= D_{\boldsymbol{\theta}} * (\mathrm{diag}(A, 1)B).
\end{align*}
\end{proof}

Applying the cancellation maps successively in Proposition~\ref{prop:induced-torus-action}, we track the left and right multipliers on each surviving $\mathrm{U}(r_i)$-factor. The scalar weights telescope and the indices recorded at each change of rank are precisely the indices $\mathsf{i}(\ell)$ in the expanded rank data. Thus the resulting left and right multipliers are $D_{i-1,i}(\boldsymbol{\theta})$ and $D_{i,i+1}(\boldsymbol{\theta})^{-1}$, respectively, as defined in~\eqref{def_di-1ii+1}. Hence the resulting action is exactly~\eqref{torus-action-F}, which proves the following corollary.

\begin{corollary}\label{cor_iso44equ}
The diffeomorphism~\eqref{equ_iso44} is $\mathrm{T}$-equivariant.	
\end{corollary}

We are ready to prove Theorem~\ref{torus-action-on-the-factor}.

\begin{proof} [Proof of Theorem~\ref{torus-action-on-the-factor}]
Since the diffeomorphism~\eqref{equ_GZfiberfactor} is the composition of \eqref{equ_iso11}, \eqref{equ_iso22}, \eqref{equ_iso33}, and~\eqref{equ_iso44}, the proof of Theorem~\ref{torus-action-on-the-factor} follows from Corollaries~\ref{cor_iso22equ},~\ref{cor_iso33equ}, and~\ref{cor_iso44equ}.
\end{proof}

\section{The topology of quotient spaces of Gelfand--Zeitlin fibers}\label{sec_topquoGZfibers}

In Section~\ref{sec_maximtaltorusGZsystem}, we defined a maximal torus $\mathrm{T}$-action on the topological space $\mathcal{F}_\bullet$ associated with each decomposed block, which makes the diffeomorphism~\eqref{equ_GZfiberfactor} $\mathrm{T}$-equivariant. By Corollary~\ref{cor_mainthm1}, this $\mathrm{T}$-equivariant diffeomorphism induces a homeomorphism between the quotients $\Phi^{-1}_\lambda(\mathbf{u}) / \mathrm{T}_\mathrm{eff}$ and $(\mathcal{F}_1 \times \dots \times \mathcal{F}_\sigma) / \mathrm{T}_\mathrm{eff}$. Thus, the homeomorphism type of the quotient $\Phi^{-1}_\lambda(\mathbf{u}) / \mathrm{T}_\mathrm{eff}$ by the $\mathrm{T}_\mathrm{eff}$-action is determined by the quotient of the corresponding product space under the $\mathrm{T}_\mathrm{eff}$-action defined by~\eqref{torus-action-F}. 

Although $(\mathcal{F}_1 \times \dots \times \mathcal{F}_\sigma) / \mathrm{T}_\mathrm{eff}$ is easier to study than $\Phi^{-1}_\lambda(\mathbf{u}) / \mathrm{T}_\mathrm{eff}$, each $\mathrm{S}^1$-factor $\mathrm{T}_\alpha^{\alpha}$ of $\mathrm{T}$ may act nontrivially on several factors simultaneously, which makes the quotient difficult to analyze. To obtain a simpler description of the quotient, we construct a $\mathrm{T}_\mathrm{eff}$-equivariant diffeomorphism from $\mathcal{F}_1 \times \dots \times \mathcal{F}_\sigma$ equipped with the original $\mathrm{T}_\mathrm{eff}$-action to the same product space equipped with a \emph{simpler} $\mathrm{T}$-action.

We begin by introducing the setup and proving some general propositions. Fix $\lambda = (\lambda_1, \dots, \lambda_n)$ as in~\eqref{equ_nonincresingseq} and consider the Gelfand--Zeitlin (GZ) system $\Phi_\lambda$ on $\mathcal{O}_\lambda$. Since the diagonal circle acts trivially on $\mathcal O_\lambda$, we use the effective torus
\begin{equation}\label{equ_Tdiagq}
	\mathrm{T}_\mathrm{eff} \coloneqq \left\{ \operatorname{diag} \bigl(e^{\sqrt{-1} \theta_1}, \dots, e^{\sqrt{-1} \theta_n} \bigr) \mid \theta_1,\dots, \theta_n \in \mathbb{R} \right\} / \operatorname{diag}(\mathrm{S}^1)
\end{equation}
throughout the remainder of the paper. When taking the quotient, we may choose representatives of its elements in various ways. For instance, by choosing the representative with $\theta_n= 0$, we obtain an isomorphism 
$$
\mathrm{T}_\mathrm{eff} \simeq (\mathrm{S}^1)^{n-1} \,\, \mbox{ given by } \,\, [D_{\boldsymbol{\theta}}]\longmapsto\bigl(e^{\sqrt{-1}(\theta_1-\theta_n)},\ldots,e^{\sqrt{-1}(\theta_{n-1}-\theta_n)}\bigr). 
$$
Equivalently, we choose the unique representative whose last diagonal entry is $1$.

Let $\mathbf{u}$ be a point in the GZ polytope $\Delta_\lambda$ and consider the GZ fiber $\Phi_\lambda^{-1}(\mathbf{u})$ over $\mathbf{u}$. In this section, we establish general propositions for describing the topology of the quotient space and develop a strategy for simplifying its diffeomorphism type. In the next section, we apply this strategy to provide a combinatorial algorithm for determining the diffeomorphism type of the quotient when $\mathcal{O}_\lambda \simeq \mathrm{Gr}(2, n)$ or $\mathcal{F}\ell(1,2,n)$.

We begin by fixing some conventions.

\begin{convention}\label{conventionactions}
Suppose that $\mathsf{R}(\mathsf{B}_j)=(0,r,0)$ so that $\mathcal{F}_j \simeq \mathrm{U}(r)$ and its action is given by~\eqref{equ_Tactions}. Consider the diffeomorphism 
$$
\mathrm{U}(r) \longrightarrow \mathrm{U}(r), \quad (a_{i,j}) \longmapsto (a_{i, r+1-j}).
$$
We equip the domain with the $\mathrm{T}$-action defined in~\eqref{equ_Tactions} and the codomain with the following $\mathrm{T}$-action$\colon$
\begin{equation}\label{equ_Tactions2}
\begin{split}
\mathrm{T} \times \mathrm{U}(r) &\longrightarrow \mathrm{U}(r) \\
\left(  D_{\boldsymbol{\theta}}, A
\right)
&\longmapsto \mathrm{diag} \bigl(e^{\sqrt{-1} \theta_{\alpha_1}}, \dots, e^{\sqrt{-1} \theta_{\alpha_r}} \bigr) \, A \, \mathrm{diag}\bigl(e^{-\sqrt{-1} \theta_{\color{blue}{\beta_1}}}, \dots, e^{-\sqrt{-1} \theta_{\color{blue}{\beta_r}}} \bigr). 
\end{split}
\end{equation}
where $\alpha_1 <  \dots < \alpha_r < \beta_1 < \dots < \beta_r$. With these $\mathrm{T}$-actions on the domain and codomain, this diffeomorphism is $\mathrm{T}$-equivariant. Whenever $\mathcal{F}_j \simeq \mathrm{U}(r)$, we use this diffeomorphism to transform the $\mathrm{T}$-action~\eqref{equ_Tactions} into the $\mathrm{T}$-action~\eqref{equ_Tactions2}.
\end{convention}

We now determine the topology of the quotients of torus fibers.

\begin{proposition} \label{only-U(1)}
Suppose that $\Phi^{-1}_\lambda(\mathbf{u}) \simeq \mathrm{U}(1)^{k}$. If the induced $\mathrm{T}_\mathrm{eff}$-action on $\Phi^{-1}_\lambda(\mathbf{u})$ is free, then
\begin{equation}\label{equ_quotienttoptorus}
	\Phi^{-1}_\lambda(\mathbf{u}) / \mathrm{T}_\mathrm{eff} \simeq \mathrm{U}(1)^{k - \dim \mathrm{T}_\mathrm{eff}}.
\end{equation}
\end{proposition}
	
\begin{proof}
By~\eqref{equ_Tactions2} and the freeness of the $\mathrm{T}_\mathrm{eff}$-action, the action on $\mathrm{U}(1)^k$ is given by a group monomorphism and hence we may regard $\mathrm{T}_\mathrm{eff}$ as a subgroup of $\mathrm{U}(1)^k$. Since $\mathrm{U}(1)^k$ is abelian, the quotient $\mathrm{U}(1)^k / \mathrm{T}_\mathrm{eff}$ inherits a group structure. Moreover, it is a compact connected abelian Lie group of dimension $k - \dim \mathrm{T}_\mathrm{eff}$ and hence is isomorphic to a torus. This proves~\eqref{equ_quotienttoptorus}.
\end{proof}
		
Let $f$ be the unique face whose relative interior contains the given point $\mathbf{u}$. We obtain the blocks $\mathsf{B}_1, \dots, \mathsf{B}_\sigma$ by cutting $\Gamma_\lambda$ along the admissible diagram $\Gamma_f$ corresponding to $f$. We now discuss the case where each diagonal intersects the interior of at least one unit block. By Theorem~\ref{theorem_topologyoffibers}, we have
\begin{equation}\label{equ_residualfactortimes}
\Phi^{-1}_\lambda(\mathbf{u}) \simeq \mathrm{U}(1)^{n-1} \times \mathcal{F}
\end{equation}
for some smooth manifold $\mathcal{F}$.

\begin{proposition}\label{proposition_diagonalintersection}
Suppose that for each $j = 1, \dots, n-1$,
there exists a $\mathrm{U}(1)$-block among $\{ \mathsf{B}_1, \dots, \mathsf{B}_\sigma \}$ that is a unit square whose interior intersects the diagonal $\delta_j$. Then the induced $\mathrm{T}_\mathrm{eff}$-action on $\Phi_\lambda^{-1}(\mathbf{u})$ is free and the quotient of the GZ fiber by the $\mathrm{T}_\mathrm{eff}$-action is diffeomorphic to the residual factor in~\eqref{equ_residualfactortimes}, that is,
$$
\Phi^{-1}_\lambda(\mathbf{u}) / \mathrm{T}_\mathrm{eff} \simeq \mathcal{F}.
$$
\end{proposition}

We postpone the proof of Proposition~\ref{proposition_diagonalintersection} until the end of this section.
	
When $\lambda = (\lambda_1 > \lambda_2 = \dots = \lambda_{n-1} > \lambda_n)$, the coadjoint orbit $\mathcal{O}_\lambda$ is isomorphic to the two-step partial flag variety $\mathcal{F}\ell(1, n-1, n)$. The following proposition discusses this case.

\begin{proposition}\label{prosposition_fl1n-1n}
Let $\lambda = (\lambda_1 > \lambda_2 = \dots = \lambda_{n-1} > \lambda_n)$. If the induced $\mathrm{T}_\mathrm{eff}$-action on the GZ fiber $\Phi^{-1}_\lambda(\mathbf{u})$ is free, then $\Phi^{-1}_\lambda(\mathbf{u})$ is diffeomorphic to a torus. 
\end{proposition}

\begin{proof}
For a contradiction, suppose that the GZ fiber $\Phi^{-1}_\lambda(\mathbf{u})$ is not diffeomorphic to a torus. By Theorem~\ref{theorem_topologyoffibers}, $\Phi^{-1}_\lambda(\mathbf{u})$ is diffeomorphic to $\mathrm{U}(1)^{\ell} \times (\mathrm{U}(k) / \mathrm{U}(k-1))$ for some $\ell \geq 0$ and $k \geq 2$. The factor $\mathrm{S}^{2k-1} \simeq \mathrm{U}(k) / \mathrm{U}(k-1)$ corresponds to the block $\mathsf{B}_0$ given by 
$$
\mathsf{B}_0 = \left( \bigcup_{j=1}^k \square^{(1,j)} \right) \cup \left( \bigcup_{j=1}^k \square^{(j,1)} \right).
$$
Observe that the torus $\mathrm{T}_1^{k-1}$ in~\eqref{equ_Tab} acts nontrivially on $\mathrm{U}(k) / \mathrm{U}(k-1)$ and \emph{trivially} on $\mathrm{U}(1)^{\ell}$. 
Recall from~\eqref{equ_groupleftact} and~\eqref{torus-action-F} that the $\mathrm{U}(k-1)$-action is given by right multiplication on the first $(k-1)$ columns, whereas the $\mathrm{T}_1^{k-1}$-action is given by left multiplication on the first $(k-1)$ rows. The stabilizer of the coset $I_k \mathrm{U}(k-1)$ contains $\mathrm{T}_1^{k-1}$ where $I_k$ is the identity matrix. Since $k \geq 2$, this stabilizer is nontrivial, contradicting the assumption that the $\mathrm{T}_\mathrm{eff}$-action on $\Phi_\lambda^{-1}(\mathbf{u})$ is free.
\end{proof}

Combining Propositions~\ref{only-U(1)} and~\ref{prosposition_fl1n-1n}, we obtain the following corollary.

\begin{corollary}
Under the assumptions of Proposition~\ref{prosposition_fl1n-1n}, the quotient $\Phi^{-1}_\lambda (\mathbf{u}) / \mathrm{T}_\mathrm{eff}$ is diffeomorphic to a torus.
\end{corollary}

We introduce two methods for simplifying the $\mathrm{T}_\mathrm{eff}$-action:
\begin{enumerate}
\item The first one is to choose a different identification of $\mathrm{T}_\mathrm{eff}$ with $(\mathrm{S}^1)^{n-1}$ by selecting a $\Z$-basis for the lattice of one-parameter subgroups of $\mathrm{T}_\mathrm{eff}$.
\item The second one is to modify the action by diffeomorphisms defined through suitable matrix multiplications and express the same action in simpler coordinates.
\end{enumerate}

We illustrate these strategies with the following example.

\begin{example}\label{exam_974400}
Let $\lambda = (9,7,4,4,0,0)$ and $\mathcal{O}_\lambda \simeq \mathcal{F}\ell(1,2,4,6)$. Consider the two admissible diagrams $\Gamma_1$ and $\Gamma_2$ shown in Figure~\ref{fig_twoexamplesactionsimple}. For $i = 1, 2$, let $f_i$ be the face corresponding to $\Gamma_i$ and let $\mathbf{u}_i$ be a point in the relative interior of $f_i$. By Theorem~\ref{theorem_topologyoffibers}, we have
$$
\Phi^{-1}_\lambda (\mathbf{u}_1) \simeq \Phi^{-1}_\lambda (\mathbf{u}_2) \simeq  \mathrm{U}(1)^4 \times \mathrm{U}(2)^2.
$$
Thus, the two GZ fibers are diffeomorphic before taking the quotients. 

\begin{figure}[h]
\begin{center}
\vspace{-0.2cm}
\begin{tikzpicture}[scale=0.43]
\def\temp{0}
\draw[thin, dotted] (0+\temp,0) grid (4+\temp,2);
\draw[thin, dotted] (0+\temp,3) grid (2+\temp,4);
\draw[thin, dotted] (1+\temp,2) grid (1+\temp,3);

\node at (2+\temp, -1) {${\color{blue}\Gamma_1}$};

\draw[blue, ultra thick] (0+\temp,0) -- (4+\temp,0);
\draw[blue, ultra thick] (0+\temp,1) -- (2+\temp,1);
\draw[blue, ultra thick] (0+\temp,2) -- (4+\temp,2);
\draw[blue, ultra thick] (0+\temp,4) -- (2+\temp,4);
\draw[blue, ultra thick] (0+\temp,5) -- (1+\temp,5);

\draw[blue, ultra thick] (0+\temp,0) -- (0+\temp,5);
\draw[blue, ultra thick] (1+\temp,0) -- (1+\temp,2);
\draw[blue, ultra thick] (1+\temp,4) -- (1+\temp,5);
\draw[blue, ultra thick] (2+\temp,1) -- (2+\temp,4);
\draw[blue, ultra thick] (4+\temp,0) -- (4+\temp,2);

\def\temp{7}
\draw[thin, dotted] (0+\temp,0) grid (4+\temp,2);
\draw[thin, dotted] (0+\temp,3) grid (2+\temp,4);
\draw[thin, dotted] (1+\temp,2) grid (1+\temp,3);

\node at (2+\temp, -1) {${\color{blue}\Gamma_2}$};

\draw[blue, ultra thick] (0+\temp,0) -- (4+\temp,0);
\draw[blue, ultra thick] (2+\temp,1) -- (3+\temp,1);
\draw[blue, ultra thick] (0+\temp,2) -- (4+\temp,2);
\draw[blue, ultra thick] (0+\temp,4) -- (2+\temp,4);
\draw[blue, ultra thick] (0+\temp,5) -- (1+\temp,5);

\draw[blue, ultra thick] (0+\temp,0) -- (0+\temp,5);
\draw[blue, ultra thick] (1+\temp,4) -- (1+\temp,5);
\draw[blue, ultra thick] (2+\temp,0) -- (2+\temp,4);
\draw[blue, ultra thick] (3+\temp,0) -- (3+\temp,2);
\draw[blue, ultra thick] (4+\temp,0) -- (4+\temp,2);

\end{tikzpicture}
\vspace{-0.2cm}
\caption{Two examples of admissible diagrams of $\mathcal{O}_\lambda \simeq \mathcal{F}\ell(1,2,4,6)$.}\label{fig_twoexamplesactionsimple}
\end{center}
\vspace{-0.1cm}
\end{figure}
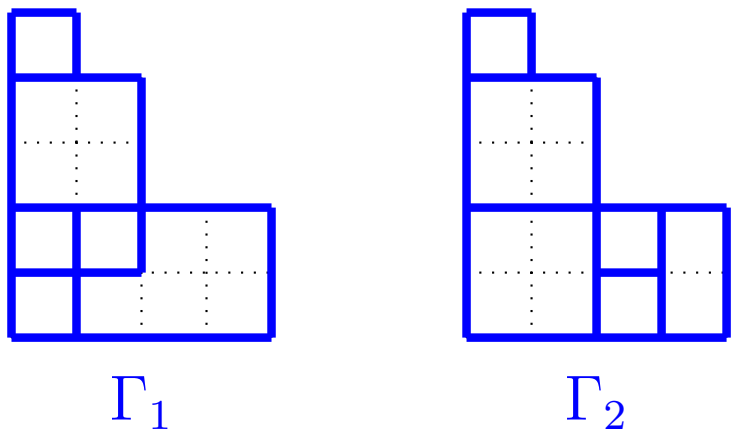

Let $((\zeta_1, \dots, \zeta_4), (A, B))$ denote the coordinates on $\mathrm{U}(1)^4 \times \mathrm{U}(2)^2$ where $\zeta_j \in \mathrm{U}(1)$ and $A, B \in \mathrm{U}(2)$.
By setting $\theta_6 = 0$, we identify $\mathrm{T}_\mathrm{eff}$ with $(\mathrm{S}^1)^5$. Under this identification and Convention~\ref{conventionactions}, the $\mathrm{T}_\mathrm{eff}$-actions on the two fibers are as follows$\colon$
\begin{enumerate}
\item the $\mathrm{T}_\mathrm{eff}$-action on $\Phi^{-1}_\lambda (\mathbf{u}_1)$ is given by 
$$
{\small
\begin{cases}
D_{\boldsymbol{\theta}} * \zeta_1 = e^{\sqrt{-1} (\theta_1 - \theta_2) } \zeta_1,\, D_{\boldsymbol{\theta}} * \zeta_2 = e^{\sqrt{-1} (\theta_2 - \theta_3) } \zeta_2,\, \\
D_{\boldsymbol{\theta}} * \zeta_3 = e^{\sqrt{-1} (\theta_3 - \theta_4) } \zeta_3,\,
D_{\boldsymbol{\theta}} * \zeta_4 = e^{\sqrt{-1} \theta_5 } \zeta_4, \\
D_{\boldsymbol{\theta}} * A = \mathrm{diag}(e^{\sqrt{-1} \theta_2}, e^{\sqrt{-1} \theta_4}) \, A \, \mathrm{diag}(e^{-\sqrt{-1} \theta_5}, 1),\, \\
D_{\boldsymbol{\theta}} * B = \mathrm{diag}(e^{\sqrt{-1} \theta_3}, e^{\sqrt{-1} \theta_4}) \, B \, \mathrm{diag}(e^{-\sqrt{-1} \theta_5}, 1) 
\end{cases} 
}
$$
\item the $\mathrm{T}_\mathrm{eff}$-action on $\Phi^{-1}_\lambda (\mathbf{u}_2)$ is given by 
$$
{\small
\begin{cases}
D_{\boldsymbol{\theta}} * \zeta_1 = e^{\sqrt{-1} (\theta_3 - \theta_4) } \zeta_1,\, D_{\boldsymbol{\theta}} * \zeta_2 = e^{\sqrt{-1} (\theta_4 - \theta_5) } \zeta_2,\, \\
D_{\boldsymbol{\theta}} * \zeta_3 = e^{\sqrt{-1} \theta_4 } \zeta_3,\,
D_{\boldsymbol{\theta}} * \zeta_4 = e^{\sqrt{-1} \theta_5 } \zeta_4, \\
D_{\boldsymbol{\theta}} * A = \mathrm{diag}(e^{\sqrt{-1} \theta_1}, e^{\sqrt{-1} \theta_2}) \, A \, \mathrm{diag}(e^{-\sqrt{-1} \theta_3}, e^{-\sqrt{-1} \theta_4}),\, \\
D_{\boldsymbol{\theta}} * B = \mathrm{diag}(e^{\sqrt{-1} \theta_3}, e^{\sqrt{-1} \theta_4}) \, B \, \mathrm{diag}(e^{-\sqrt{-1} \theta_5}, 1) 
\end{cases}
}
$$
\end{enumerate}

We next construct the diffeomorphisms 
$$
\psi_i \colon \Phi^{-1}_\lambda (\mathbf{u}_i) \longrightarrow \Phi^{-1}_\lambda (\mathbf{u}_i), \quad 
(\zeta_1, \dots, \zeta_4, A, B) \longmapsto (\zeta_1^\prime, \dots, \zeta_4^\prime, A^\prime, B^\prime)
$$
as follows$\colon$
\begin{enumerate}
\item for $i = 1$, 
{\small
$
\begin{cases}
\zeta_1^\prime = \zeta_1, \zeta_2^\prime = \zeta_2, \zeta_3^\prime = \zeta_3, \zeta_4^\prime = \zeta_4, \\
A^\prime =  \mathrm{diag}(\zeta^{-1}_2 \zeta^{-1}_3, 1) A \, \mathrm{diag}(\zeta_4, 1), 
B^\prime =  \mathrm{diag}(\zeta^{-1}_4, 1) A^{-1} \, \mathrm{diag}(\zeta_2, 1) B\, \mathrm{diag}(\zeta_4, 1).
\end{cases}
$
}
\item for $i = 2$, 
{\small
$
\begin{cases}
\zeta_1^\prime = \zeta_1, \zeta_2^\prime = \zeta_2 \zeta_3^{-1} \zeta_4, \zeta_3^\prime = \zeta_3, \zeta_4^\prime = \zeta_4, \\
A^\prime = AB \, \mathrm{diag}(\zeta_4, 1),\, B^\prime =  \mathrm{diag}(\zeta_1^{-1} \zeta_3^{-1}, \zeta_3^{-1}) B \, \mathrm{diag}(\zeta_4, 1).
\end{cases}
$
}
\end{enumerate}
Then each $\psi_i$ is $\mathrm{T}_\mathrm{eff}$-equivariant with respect to the following $\mathrm{T}_\mathrm{eff}$-action on the codomain$\colon$
\begin{enumerate}
\item for $i = 1$, 
{\small
$
\begin{cases}
D_{\boldsymbol{\theta}} * \zeta^\prime_1 = e^{\sqrt{-1} (\theta_1 - \theta_2) } \zeta^\prime_1,\, D_{\boldsymbol{\theta}} * \zeta^\prime_2 = e^{\sqrt{-1} (\theta_2 - \theta_3) } \zeta^\prime_2, \\
D_{\boldsymbol{\theta}} * \zeta^\prime_3 = e^{\sqrt{-1} (\theta_3 - \theta_4) } \zeta^\prime_3,\,
D_{\boldsymbol{\theta}} * \zeta^\prime_4 = e^{\sqrt{-1} \theta_5 } \zeta^\prime_4, \\
D_{\boldsymbol{\theta}} * A^{\prime} = \mathrm{diag}(e^{\sqrt{-1} \theta_4}, e^{\sqrt{-1} \theta_4}) \, A^{\prime},\, 
D_{\boldsymbol{\theta}} * B^{\prime} = B^{\prime}.
\end{cases} 
$
}
\item for $i = 2$, 
{\small
$
\begin{cases}
D_{\boldsymbol{\theta}} * \zeta^\prime_1 = e^{\sqrt{-1} (\theta_3 - \theta_4) } \zeta^\prime_1,\, D_{\boldsymbol{\theta}} * \zeta^\prime_2 = \zeta^\prime_2, \\
D_{\boldsymbol{\theta}} * \zeta^\prime_3 = e^{\sqrt{-1} \theta_4 } \zeta^\prime_3,\,
D_{\boldsymbol{\theta}} * \zeta^\prime_4 = e^{\sqrt{-1} \theta_5 } \zeta^\prime_4, \\
D_{\boldsymbol{\theta}} * A^{\prime} = \mathrm{diag}(e^{\sqrt{-1} \theta_1}, e^{\sqrt{-1} \theta_2}) \, A^{\prime},\, 
D_{\boldsymbol{\theta}} * B^{\prime} =  B^{\prime}.
\end{cases} 
$
}
\end{enumerate}
Using these simpler actions, Lemmas~\ref{quotient} and~\ref{lemma_u(1)fac}, and the  identification $X / \mathrm{T}_\mathrm{eff} \simeq (X / \mathrm{H}) / (\mathrm{T}_\mathrm{eff} / \mathrm{H})$ for a closed subgroup $\mathrm{H} \leq \mathrm{T}_\mathrm{eff}$, we obtain
$$
\Phi^{-1}_\lambda(\mathbf{u}_1) / \mathrm{T}_\mathrm{eff} \simeq \mathrm{SO}(3) \times \mathrm{U}(2) \, \mbox{ and } \, \Phi^{-1}_\lambda(\mathbf{u}_2) / \mathrm{T}_\mathrm{eff} \simeq \mathrm{S}^2 \times \mathrm{U}(1) \times \mathrm{U}(2).
$$
\end{example}

This example shows that two GZ fibers can be diffeomorphic while their quotients by the $\mathrm{T}_\mathrm{eff}$-action have different homotopy types.

\begin{lemma} \label{quotient}
The following statements hold.
\begin{enumerate}
\item Consider the $\mathrm{U}(1)^n$-action on $\mathrm{U}(n)$ defined by left matrix multiplication$\colon$
$$
	\mathrm{U}(1)^n \times \mathrm{U}(n) \longrightarrow \mathrm{U}(n), \quad (D_{\boldsymbol{\theta}}, A) \longmapsto D_{\boldsymbol{\theta}} A.
$$
Then the quotient space $\mathrm{U}(n) / \mathrm{U}(1)^n$ is diffeomorphic to $\mathcal{F}\ell(1,2,\dots,n)$. 
			
In particular, when $n=2$, the quotient space is diffeomorphic to $\mathrm{S}^2$.
\item Consider the $\mathrm{U}(1)$-action on $\mathrm{U}(n)$ defined by
$$
	\mathrm{U}(1) \times \mathrm{U}(n) \longrightarrow \mathrm{U}(n), \quad (e^{\sqrt{-1} \theta} , A) \longmapsto e^{\sqrt{-1} \theta} A.
$$
Then the quotient space $\mathrm{U}(n) / \mathrm{U}(1)$ is diffeomorphic to the projective unitary group $\mathrm{PU}(n)$.
			
In particular, when $n=2$, the quotient space is diffeomorphic to $\mathrm{SO}(3)$.
\end{enumerate}
\end{lemma}

\begin{lemma}\label{lemma_u(1)fac}
Suppose that $\mathrm{U}(1)$ acts smoothly on a smooth manifold $\mathcal{F}$. Consider the diagonal action
$$
\mathrm{U}(1) \times (\mathrm{U}(1) \times \mathcal{F}) \longrightarrow \mathrm{U}(1) \times \mathcal{F},
\quad (\zeta,(\eta,x)) \longmapsto (\zeta\eta,\zeta * x).
$$
Then the quotient space $(\mathrm{U}(1) \times \mathcal{F})/\mathrm{U}(1)$ is diffeomorphic to $\mathcal{F}$.
\end{lemma}

We omit the proofs of the above lemmas.

We now apply the strategy developed above to prove Proposition~\ref{proposition_diagonalintersection}.

\begin{proof}[Proof of Proposition~\ref{proposition_diagonalintersection}]
Let $\mathsf{B}_j$ be a square $\square^{(a,b)}$ with $a + b = j + 1$ after reindexing the blocks $\mathsf{B}_\bullet$. Note that the interior of $\mathsf{B}_j$ intersects the $j$-th diagonal $\delta_j$.  By~\eqref{equ_topFj} and~\eqref{equ_Tactions2}, $\mathcal{F}(\mathsf{B}_j) \simeq \mathrm{U}(1)$ and the induced $\mathrm{T}$-action on this factor is given by 
$$
D_{\boldsymbol{\theta}} *  \zeta_j = e^{\sqrt{-1} (\theta_j - \theta_{j+1})} \zeta_j \,\, \mbox{ for $j = 1, \dots, n-1$}.
$$
Define the identification
$$
\chi \colon \mathrm{T}_\mathrm{eff} \to \mathrm{U}(1)^{n-1}  \,\, \mbox{ by } \,\, \chi( D_{\boldsymbol \theta}) = (e^{\sqrt{-1}(\theta_1-\theta_2)}, \dots, e^{\sqrt{-1}(\theta_{n-1}-\theta_n)}).
$$ 
For $\zeta \in \mathrm{U}(1)^{n-1}$, set $g(\zeta) = \chi^{-1}(\zeta)$. Let $\mathcal{F} = \prod_{i=n}^{\sigma} \mathcal{F} (\mathsf{B}_i)$. For every $\eta \in \mathcal{F}$, the map  
$$
\mathrm{U}(1)^{n-1} \times \mathcal{F} \to \mathrm{U}(1)^{n-1} \times \mathcal{F}, \,\, \mbox{ given by } \,\, (\zeta, \eta) \longmapsto (\zeta, g(\zeta)^{-1} * \eta)
$$ is a diffeomorphism that transforms the diagonal $\mathrm{T_\mathrm{eff}}$-action into translation on the first factor and the trivial action on $\mathcal{F}$. Hence $\Phi_\lambda^{-1}(\mathbf{u})/\mathrm{T}_\mathrm{eff} \simeq \mathcal{F}$ as desired.
\end{proof}

\section{The topology of bending fibers via the Gelfand--MacPherson correspondence}\label{section_topologybendingGM}
		
Throughout this section, we assume that
\begin{equation}\label{equ_choiceoflambdaGr2n}
	\lambda = (\lambda_1,\lambda_2,\ldots,\lambda_n) \quad \mbox{with} \quad
	\lambda_1 = \lambda_2 > \lambda_3 = \cdots = \lambda_n
\end{equation}
and thus the coadjoint orbit $\mathcal{O}_\lambda$ is isomorphic to $\mathrm{Gr}(2,\C^n)$. Let $\Phi_\lambda \colon \mathcal{O}_\lambda \to \R^{2(n-2)}$ be the Gelfand--Zeitlin system and consider the induced $\mathrm{T}_\mathrm{eff}$-action on $\mathcal{O}_\lambda$ where $\mathrm{T}_\mathrm{eff}$ is defined in~\eqref{equ_Tdiagq}. The aim of this section is to describe the topology of the quotient space $\Phi_\lambda^{-1}(\mathbf{u}) / \mathrm{T}_\mathrm{eff}$ under the assumption that the $\mathrm{T}_\mathrm{eff}$-action on the fiber $\Phi_\lambda^{-1}(\mathbf{u})$ is free. Via the Gelfand--MacPherson correspondence, our results recover Bouloc's description \cite{Bou18} of the topology of fibers of caterpillar bending systems.

\subsection{Rectangular decompositions}
		
Let $\Gamma_\lambda$ be the corresponding ladder diagram, which is a $2 \times (n-2)$ rectangle. Fix a point $\mathbf{u} \in \Delta_\lambda$. Let $f$ be the unique face of $\Delta_\lambda$ whose relative interior contains $\mathbf{u}$ and let $\Gamma_f$ be the corresponding admissible diagram given by Proposition~\ref{proposition_ACK}. The goal of this subsection is to show that $\Gamma_f$ admits a rectangular decomposition under the assumptions that $\mathcal{O}_\lambda \simeq \mathrm{Gr}(2, n)$ and the $\mathrm{T}_\mathrm{eff}$-action on the fiber $\Phi_\lambda^{-1}(\mathbf{u})$ is free. 
		
In this setting, the topology of the Gelfand--Zeitlin fiber $\Phi_\lambda^{-1}(\mathbf{u})$ admits a particularly simple description. Cutting $\Gamma_\lambda$ along the positive paths in $\Gamma_f$, we obtain a decomposition into blocks $\mathsf{B}_1, \dots, \mathsf{B}_\sigma$. We classify these blocks into the following three types.

\begin{definition}\label{def_U2U1U0}
A block $\mathsf{B}_j$ is said to be of
\begin{itemize}
	\item \emph{$\mathrm{U}(2)$-type} if $\Gamma_f \cap \mathsf{B}_j$ is a closed loop and $\mathsf{B}_j$ contains a $2 \times 2$ rectangular block,	
	\item \emph{$\mathrm{U}(1)$-type} if	 $\Gamma_f \cap \mathsf{B}_j$ is a closed loop and $\mathsf{B}_j$ contains no $2 \times 2$ rectangular block,	
	\item \emph{$\mathrm{U}(0)$-type} if $\Gamma_f \cap \mathsf{B}_j$ is not a closed loop.
	\end{itemize}
A block of $\mathrm{U}(r)$-type is also called a \emph{$\mathrm{U}(r)$-block} for $r = 0, 1, 2$.
\end{definition}

For $r = 0, 1, 2$, let $\#_r$ denote the number of $\mathrm{U}(r)$-blocks. To each block $\mathsf{B}_j$, we associate a factor $\mathcal{F}(\mathsf{B}_j)$ defined by
\begin{equation}\label{equ_associatedFj}
	\mathcal{F}(\mathsf{B}_j) \coloneqq \mathrm{U}(r) \quad \mbox{if $\mathsf{B}_j$ is a $\mathrm{U}(r)$-block}.
\end{equation}
By Theorem~\ref{theorem_topologyoffibers}, the GZ fiber is diffeomorphic to the product of these factors$\colon$	
\begin{equation}\label{topologyofGZfiber2n}
	\Phi^{-1}_\lambda(\mathbf{u}) \simeq \mathrm{U}(1)^{\#_1} \times \mathrm{U}(2)^{\#_2}.
\end{equation}
		
Moreover, the induced $\mathrm{T}$-action on each factor $\mathcal{F}(\mathsf{B}_j)$ admits a simple description. We consider separately the cases where $\mathsf{B}_j$ is a $\mathrm{U}(1)$-block or a $\mathrm{U}(2)$-block. Suppose that the interior of $\mathsf{B}_j$ intersects precisely the diagonals $\delta_{\alpha}, \dots, \delta_{\beta-1}$ where $\alpha, \beta \in \mathbb{N}$ and $\alpha < \beta$. By~\eqref{equ_Tactions2}, we have the following.

\begin{enumerate}
\item If $\mathsf{B}_j$ is a $\mathrm{U}(1)$-block, then the induced $\mathrm{T}$-action on $\mathcal{F}(\mathsf{B}_j) \simeq \mathrm{U}(1)$ is given by
\begin{equation}\label{equ_actionU1}
	\mathrm{T}\times\mathrm{U}(1)\longrightarrow\mathrm{U}(1), \qquad (D_{\boldsymbol{\theta}} , \zeta) \longmapsto e^{\sqrt{-1} \theta_\alpha}\,\zeta\, e^{- \sqrt{-1} \theta_\beta}.
\end{equation}	
\item	Suppose that $\mathsf{B}_j$ is a $\mathrm{U}(2)$-block. Let
$$
	\alpha^\prime \coloneqq\min\{i\mid \alpha\leq i\leq\beta-1,\ \tau_j(i)=3\}, \, \beta^\prime \coloneqq\max\{i\mid \alpha\leq i\leq\beta-1,\ \tau_j(i)=3\} {\color{blue} \, + \, 1},
$$
where $\tau_j(i)$ is defined in~\eqref{equ_ellji}.
Then the induced $\mathrm{T}$-action on $\mathcal{F}(\mathsf{B}_j) \simeq \mathrm{U}(2)$ is given by
\begin{equation}\label{equ_actionU12}
	\mathrm{T} \times \mathrm{U}(2) \longrightarrow \mathrm{U}(2), \quad (D_{\boldsymbol{\theta}} , A) \longmapsto \mathrm{diag}(e^{\sqrt{-1} \theta_\alpha}, e^{\sqrt{-1} \theta_{\alpha^\prime}}) A \, \mathrm{diag}(e^{-\sqrt{-1} \theta_{\beta^\prime}}, e^{-\sqrt{-1} \theta_\beta}). 
\end{equation}
\end{enumerate}

The following lemma gives a restriction on the possible shapes of the blocks $\mathsf{B}_j$ under the assumption that the induced $\mathrm{T}_\mathrm{eff}$-action is free.
	
\begin{lemma}\label{lemma_fobiddenu2}
Suppose that $\lambda$ is given in the form~\eqref{equ_choiceoflambdaGr2n} and the induced $\mathrm{T}_\mathrm{eff}$-action on $\Phi_\lambda^{-1}(\mathbf{u})$ is free. Then no block $\mathsf{B}_j$ in the decomposition of $\Gamma_\lambda$ along $\Gamma_f$ contains a $(2 \times 3)$ rectangle.
\end{lemma} 

\begin{proof}
Suppose that some block $\mathsf{B}_j$ contains a $(2 \times 3)$ rectangle $\mathsf{B}$ and the interior of $\mathsf{B}$ intersects $\delta_{\alpha^\prime}, \dots, \delta_{\alpha^\prime +3}$. By~\eqref{equ_actionU12}, the circle subgroup $\mathrm{T}^{\alpha^\prime + 2}_{\alpha^\prime + 2} \simeq \mathrm{S}^1$ acts trivially on $\mathcal{F}(\mathsf{B}_j) \simeq \mathrm{U}(2)$. Moreover, this subgroup acts trivially on the other factors $\mathcal{F}(\mathsf{B}_i)$ with $i \neq j$. Thus, this circle subgroup acts trivially on $\Phi_\lambda^{-1}(\mathbf u)$, contradicting the freeness of the $\mathrm{T}_\mathrm{eff}$-action.
\end{proof}
	
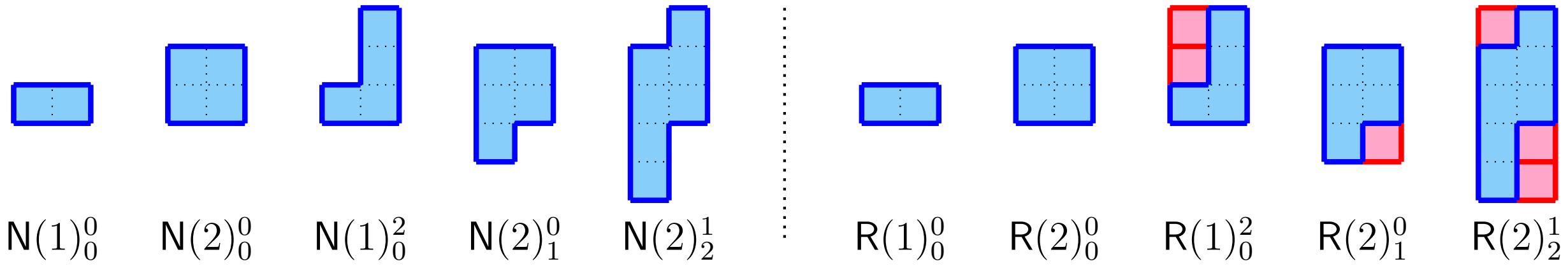
\begin{figure}[h]
\begin{center}
	\vspace{0.1cm}
	\begin{tikzpicture}[scale=0.40]
		\def\temp{0}
		\def\tempa{0}
				
		\fill[lightskyblue] (0+\temp,2+\tempa) rectangle (2+\temp,3+\tempa);
		\draw[thin, dotted] (0+\temp,2+\tempa) grid (2+\temp,3+\tempa);
				
		\node at (1+\temp, -1) {$\mathsf{N}(1)^0_0$};
				
		\draw[blue, ultra thick] (0+\temp,3+\tempa) -- (0+\temp,2+\tempa);
		\draw[blue, ultra thick] (0+\temp,2+\tempa) -- (2+\temp,2+\tempa);
		\draw[blue, ultra thick] (2+\temp,2+\tempa) -- (2+\temp,3+\tempa);
		\draw[blue, ultra thick] (2+\temp,3+\tempa) -- (0+\temp,3+\tempa);

		\def\temp{4}
		\def\tempa{0}

		\fill[lightskyblue] (0+\temp,2-\tempa) rectangle (2+\temp,4-\tempa);

		\draw[thin, dotted] (0+\temp,2-\tempa) grid (2+\temp,4-\tempa);

		\node at (1+\temp, -1) {$\mathsf{N}(2)^0_0$};
				
		\draw[blue, ultra thick] (0+\temp,4-\tempa) -- (0+\temp,2-\tempa);
		\draw[blue, ultra thick] (0+\temp,2-\tempa) -- (2+\temp,2-\tempa);
		\draw[blue, ultra thick] (2+\temp,2-\tempa) -- (2+\temp,4-\tempa);	
		\draw[blue, ultra thick] (2+\temp,4-\tempa) -- (0+\temp,4-\tempa);
				
		\def\temp{8}
			
		\fill[lightskyblue] (0+\temp,2-\tempa) rectangle (2+\temp,3-\tempa);
		\fill[lightskyblue] (1+\temp,2-\tempa) rectangle (2+\temp,5-\tempa);

		\draw[thin, dotted] (1+\temp,2) grid (2+\temp,4);
				
		\node at (1+\temp, -1) {$\mathsf{N}(1)^2_0$};
				
		\draw[blue, ultra thick] (0+\temp,3) -- (0+\temp,2);
		\draw[blue, ultra thick] (0+\temp,2) -- (2+\temp,2);
		\draw[blue, ultra thick] (2+\temp,2) -- (2+\temp,5);
		\draw[blue, ultra thick] (2+\temp,5) -- (1+\temp,5);
		\draw[blue, ultra thick] (1+\temp,5) -- (1+\temp,3);
		\draw[blue, ultra thick] (1+\temp,3) -- (0+\temp,3);
				
		\def\temp{12}
			
		\fill[lightskyblue] (0+\temp,2+\tempa) rectangle (2+\temp,4+\tempa);
		\fill[lightskyblue] (0+\temp,2+\tempa) rectangle (1+\temp,1+\tempa);
		
		\draw[thin, dotted] (0+\temp,2) grid (2+\temp,4);
				
		\node at (1+\temp, -1) {$\mathsf{N}(2)^0_1$};
				
		\draw[blue, ultra thick] (0+\temp,4) -- (0+\temp,1);
		\draw[blue, ultra thick] (0+\temp,1) -- (1+\temp,1);
		\draw[blue, ultra thick] (1+\temp,1) -- (1+\temp,2);
		\draw[blue, ultra thick] (1+\temp,2) -- (2+\temp,2);
		\draw[blue, ultra thick] (2+\temp,2) -- (2+\temp,4);
		\draw[blue, ultra thick] (2+\temp,4) -- (0+\temp,4);
			
		\def\temp{16}
		
		\fill[lightskyblue] (1+\temp,4+\tempa) rectangle (2+\temp,5+\tempa);
		\fill[lightskyblue] (0+\temp,2+\tempa) rectangle (2+\temp,4+\tempa);
		\fill[lightskyblue] (0+\temp,2+\tempa) rectangle (1+\temp,0+\tempa);
		
		\draw[thin, dotted] (0+\temp,2) grid (2+\temp,4);
		\draw[thin, dotted] (0+\temp,1) grid (1+\temp,1);
				
		\node at (1+\temp, -1) {$\mathsf{N}(2)^1_2$};
				
		\draw[blue, ultra thick] (0+\temp,4) -- (0+\temp,0);
		\draw[blue, ultra thick] (0+\temp,0) -- (1+\temp,0);
		\draw[blue, ultra thick] (1+\temp,0) -- (1+\temp,2);
		\draw[blue, ultra thick] (1+\temp,2) -- (2+\temp,2);
		\draw[blue, ultra thick] (2+\temp,2) -- (2+\temp,5);
		\draw[blue, ultra thick] (2+\temp,5) -- (1+\temp,5);
		\draw[blue, ultra thick] (1+\temp,5) -- (1+\temp,4);
		\draw[blue, ultra thick] (1+\temp,4) -- (0+\temp,4);
				
		\def\temp{20}
			
		\draw[black, thick, dotted] (0+\temp,5) -- (0+\temp,-1);
						
		\def\temp{22}
		\def\tempa{0}
			
		\fill[lightskyblue] (0+\temp,2+\tempa) rectangle (2+\temp,3+\tempa);

		\draw[thin, dotted] (0+\temp,2+\tempa) grid (2+\temp,3+\tempa);
			
		\node at (1+\temp, -1) {$\mathsf{R}(1)^0_0$};
				
		\draw[blue, ultra thick] (0+\temp,3+\tempa) -- (0+\temp,2+\tempa);
		\draw[blue, ultra thick] (0+\temp,2+\tempa) -- (2+\temp,2+\tempa);
		\draw[blue, ultra thick] (2+\temp,2+\tempa) -- (2+\temp,3+\tempa);
		\draw[blue, ultra thick] (2+\temp,3+\tempa) -- (0+\temp,3+\tempa);
						
		\def\temp{26}

		\fill[lightskyblue] (0+\temp,2-\tempa) rectangle (2+\temp,4-\tempa);

		\draw[thin, dotted] (0+\temp,2) grid (2+\temp,4);
				
		\node at (1+\temp, -1) {$\mathsf{R}(2)^0_0$};
				
		\draw[blue, ultra thick] (0+\temp,4) -- (0+\temp,2);
		\draw[blue, ultra thick] (0+\temp,2) -- (2+\temp,2);
		\draw[blue, ultra thick] (2+\temp,2) -- (2+\temp,4);
		\draw[blue, ultra thick] (2+\temp,4) -- (0+\temp,4);
						
		\def\temp{30}

		\fill[lightskyblue] (0+\temp,2-\tempa) rectangle (2+\temp,3-\tempa);
		\fill[lightskyblue] (1+\temp,2-\tempa) rectangle (2+\temp,5-\tempa);
		\fill[carnationpink] (0+\temp,3-\tempa) rectangle (1+\temp,5-\tempa);

		\draw[thin, dotted] (0+\temp,2) grid (2+\temp,4);
				
		\node at (1+\temp, -1) {$\mathsf{R}(1)^2_0$};
				
		\draw[red, ultra thick] (0+\temp,4) -- (0+\temp,5);
		\draw[red, ultra thick] (0+\temp,5) -- (1+\temp,5);
		\draw[red, ultra thick] (0+\temp,3) -- (0+\temp,4);
		\draw[red, ultra thick] (0+\temp,4) -- (1+\temp,4);
				
		\draw[blue, ultra thick] (0+\temp,3) -- (0+\temp,2);
		\draw[blue, ultra thick] (0+\temp,2) -- (2+\temp,2);
		\draw[blue, ultra thick] (2+\temp,2) -- (2+\temp,5);
		\draw[blue, ultra thick] (2+\temp,5) -- (1+\temp,5);
		\draw[blue, ultra thick] (1+\temp,5) -- (1+\temp,3);
		\draw[blue, ultra thick] (1+\temp,3) -- (0+\temp,3);
				
		\def\temp{34}
	
		\fill[lightskyblue] (0+\temp,2+\tempa) rectangle (2+\temp,4+\tempa);
		\fill[lightskyblue] (0+\temp,2+\tempa) rectangle (1+\temp,1+\tempa);
		\fill[carnationpink] (1+\temp,2-\tempa) rectangle (2+\temp,1-\tempa);

		\draw[thin, dotted] (0+\temp,2) grid (2+\temp,4);
				
		\node at (1+\temp, -1) {$\mathsf{R}(2)^0_1$};
				
		\draw[red, ultra thick] (1+\temp,1) -- (2+\temp,1);
		\draw[red, ultra thick] (2+\temp,1) -- (2+\temp,2);
				
		\draw[blue, ultra thick] (0+\temp,4) -- (0+\temp,1);
		\draw[blue, ultra thick] (0+\temp,1) -- (1+\temp,1);
		\draw[blue, ultra thick] (1+\temp,1) -- (1+\temp,2);
		\draw[blue, ultra thick] (1+\temp,2) -- (2+\temp,2);
		\draw[blue, ultra thick] (2+\temp,2) -- (2+\temp,4);
		\draw[blue, ultra thick] (2+\temp,4) -- (0+\temp,4);
						
		\def\temp{38}
		
		\fill[lightskyblue] (1+\temp,4+\tempa) rectangle (2+\temp,5+\tempa);
		\fill[lightskyblue] (0+\temp,2+\tempa) rectangle (2+\temp,4+\tempa);
		\fill[lightskyblue] (0+\temp,2+\tempa) rectangle (1+\temp,0+\tempa);
		\fill[carnationpink] (1+\temp,2-\tempa) rectangle (2+\temp,0-\tempa);
		\fill[carnationpink] (0+\temp,4-\tempa) rectangle (1+\temp,5-\tempa);

		\draw[thin, dotted] (0+\temp,2) grid (2+\temp,4);
		\draw[thin, dotted] (0+\temp,1) grid (1+\temp,1);
				
		\node at (1+\temp, -1) {$\mathsf{R}(2)^1_2$};
			
		\draw[red, ultra thick] (0+\temp,4) -- (0+\temp,5);
		\draw[red, ultra thick] (0+\temp,5) -- (1+\temp,5);
		\draw[red, ultra thick] (1+\temp,0) -- (2+\temp,0);
		\draw[red, ultra thick] (1+\temp,1) -- (2+\temp,1);
		\draw[red, ultra thick] (2+\temp,0) -- (2+\temp,2);
				
		\draw[blue, ultra thick] (0+\temp,4) -- (0+\temp,0);
		\draw[blue, ultra thick] (0+\temp,0) -- (1+\temp,0);
		\draw[blue, ultra thick] (1+\temp,0) -- (1+\temp,2);
		\draw[blue, ultra thick] (1+\temp,2) -- (2+\temp,2);
		\draw[blue, ultra thick] (2+\temp,2) -- (2+\temp,5);
		\draw[blue, ultra thick] (2+\temp,5) -- (1+\temp,5);
		\draw[blue, ultra thick] (1+\temp,5) -- (1+\temp,4);
		\draw[blue, ultra thick] (1+\temp,4) -- (0+\temp,4);
				
	\end{tikzpicture}
\end{center}
\caption{$N$-shaped blocks and their corresponding rectangles}\label{fig_Nshaped}
\end{figure}

By Definition~\ref{def_U2U1U0}, every $\mathrm{U}(2)$-block $\mathsf{B}_j$ contains a $(2 \times 2)$ rectangular block in its interior. On the other hand, by Lemma~\ref{lemma_fobiddenu2}, it cannot contain a $(2 \times 3)$ rectangular block provided the induced $\mathrm{T}_\mathrm{eff}$-action on $\Phi_\lambda^{-1}(\mathbf{u})$ is free. Moreover, additional vertical unit squares in a $\mathrm{U}(2)$-block can occur above the upper-right unit square or below the lower-left unit square of the $(2 \times 2)$ rectangular block. By the min--max principle, no unit squares can be attached above the upper-left unit square or below the lower-right unit square. Consequently, every $\mathrm{U}(2)$-block must be $N$-shaped as shown in Figure~\ref{fig_Nshaped}.
		
We now give a precise definition of the block types described above.

\begin{definition}\label{def_nrstb}
Let $t,s$ be nonnegative integers. For $r = 1,2$,  we define an \emph{$\mathsf{N}(r)_s^t$-block} by
$$
\mathsf{N}(r)_s^t \coloneqq \bigcup_{i=1}^{r+t} \square^{(2,k+i)} \cup \bigcup_{i=-s+1}^{r} \square^{(1,k+i)}
$$
for some $k \in \mathbb{Z}$. A $\mathrm{U}(r)$-block of this form is said to be \emph{$\mathsf{N}(r)$-shaped}, see Figure~\ref{fig_Nshaped} for examples.
\end{definition}

Here, $t$ and $s$ denote the numbers of vertical unit squares attached above the upper-right unit square and below the lower-left unit square, respectively.
	
The following lemma shows that the freeness of the $\mathrm{T}_\mathrm{eff}$-action forces $\Gamma_f$ to contain additional $\mathrm{U}(1)$-blocks that complete each $N$-shaped block into a rectangle.
	
\begin{lemma}\label{lemma-rectangle}
Suppose that $\lambda$ is given by~\eqref{equ_choiceoflambdaGr2n} and the induced $\mathrm{T}_\mathrm{eff}$-action on $\Phi_\lambda^{-1}(\mathbf{u})$ is free. If the admissible diagram $\Gamma_f$ contains an $\mathsf{N}(r)^t_s$-shaped $\mathrm{U}(r)$-block for $r = 1$ or $2$, then $\Gamma_f$ must also contain $t$ unit blocks above the upper-left corner and $s$ unit blocks below the lower-right corner of this block. Thus, the $\mathsf{N}(r)^t_s$-shaped block together with these $(t+s)$ unit blocks forms a $(2 \times (r+s+t))$-sized rectangle in $\Gamma_f$.
\end{lemma}
	
\begin{proof}
The argument is similar to that of Lemma~\ref{lemma_fobiddenu2} and is omitted.
\end{proof}

For $r =1,2$, we denote the above rectangle in Lemma~\ref{lemma-rectangle} by
\begin{equation}\label{equ_mathsfRrst}
\mathsf{R}(r)_s^t \coloneqq \mathsf{N}(r)_s^t \sqcup \bigsqcup_{i=r+1}^{r+t} \square^{(1,k+i)} \sqcup \bigsqcup_{i = -s+1}^{0} \square^{(2,k+i)}.
\end{equation}

\begin{definition}\label{def_RU(r)rec}
For $r = 1,2$, the rectangle $\mathsf{R}(r)_s^t$ is said to be of \emph{$\mathrm{RU}(r)$-type} and is also called an \emph{$\mathrm{RU}(r)$-rectangle}. 
\end{definition}

Keep each $\mathrm{RU}(2)$-rectangle intact and merge each maximal contiguous collection of the remaining blocks into a single rectangle. By Lemma~\ref{lemma-rectangle}, this gives a unique decomposition into rectangles
$$
\mathsf{R}_1, \mathsf{R}_2, \dots, \mathsf{R}_\nu,
$$
indexed from bottom to top. Note that each rectangle $\mathsf{R}_j$ is of one of the following two types$\colon$ 
\begin{enumerate}
	\item a single $\mathrm{RU}(2)$-rectangle or 
	\item a rectangle consisting of $\mathrm{U}(1)$-blocks and $\mathrm{U}(0)$-blocks.
\end{enumerate} 
No two consecutive rectangles consist solely of $\mathrm U(1)$-blocks and $\mathrm U(0)$-blocks. In particular, if $\Gamma_f$ contains no $\mathrm{U}(2)$-blocks, then $\nu = 1$.

For each rectangle $\mathsf{R}_j$, let $\mathcal{E}_j \coloneqq \mathcal{F}(\mathsf{R}_j)$ denote the product of the factors $\mathcal{F}(\mathsf{B})$ associated with the blocks $\mathsf{B}$ contained in $\mathsf{R}_j$ as defined in~\eqref{equ_associatedFj}. Then
$$
\Phi_\lambda^{-1}(\mathbf{u}) \simeq \mathcal{E}_1 \times \mathcal{E}_2 \times \dots \times \mathcal{E}_\nu.
$$

Suppose that the interior of $\mathsf{R}_j$ intersects precisely the diagonals $\delta_\alpha, \dots, \delta_{\beta-1}$. Recall that $\mathrm{T}_\alpha^\beta$ denotes the subgroup of $\mathrm{T}$ defined in~\eqref{equ_Tab}. The induced $\mathrm{T}_\alpha^\beta$-action on $\mathcal{E}_j$ is determined by~\eqref{equ_actionU1} and~\eqref{equ_actionU12}, while the subgroup $\mathrm{T}_1^{\alpha-1} \times \mathrm{T}^n_{\beta+1}$ acts trivially on $\mathcal{E}_j$.
	
The following definition plays a key role in determining whether the corresponding quotient factor is diffeomorphic to $\mathrm{SO}(3)$ or $\mathrm{S}^2$.

\begin{definition}\label{free}
A rectangle $\mathsf{R}_j$ is called \emph{free} if the stabilizer of every point of $\mathcal{E}_j$ under the $\mathrm{T}_\alpha^\beta$-action is precisely the diagonal circle subgroup of $\mathrm{T}_\alpha^\beta$. Otherwise, $\mathsf{R}_j$ is called \emph{non-free}. In this case, we call the subtorus $\mathrm{T}_\alpha^\beta$ of $\mathrm{T}$ the \emph{local torus} of $\mathsf{R}_j$. 
By convention, we regard $\mathsf{R}_0$ and $\mathsf{R}_{\nu+1}$ as non-free. 
\end{definition}
	
\begin{lemma}\label{lemma_RU2notfree}
If $\mathsf{R}_j$ is an $\mathrm{RU}(2)$-rectangle, then it is non-free.
\end{lemma}

\begin{proof}
Suppose that $\mathsf{R}_j = \mathsf{R}(2)_s^t$. Recall that $\mathcal{E}_j \simeq \mathrm{U}(2) \times \mathrm{U}(1)^{t+s}$ where the $\mathrm{T}_\alpha^\beta$-action on $\mathrm{U}(2)$ is given by~\eqref{equ_actionU12}. Observe that $\mathrm{T}^{\alpha}_{\alpha} \times \mathrm{T}^{\beta}_{\beta}$ acts trivially on the $\mathrm{U}(1)^{t+s}$-factor. Let $\mathrm{D}_1 \simeq \mathrm{S}^1$ and $\mathrm{D}_2 \simeq \mathrm{S}^1$ be the diagonal circle subgroups of $\mathrm{T}_{\alpha}^{\alpha} \times \mathrm{T}_{\beta}^{\beta}$ and $\mathrm{T}^{\beta-1}_{\alpha+1}$, respectively. Then every element in $\mathrm{D}_1 \times \mathrm{D}_2$ stabilizes the point $(J, (1, \dots, 1)) \in \mathcal{E}_j$ under the $\mathrm{T}_\alpha^\beta$-action where 
\begin{equation}\label{equ_Jmatrix}
J = 
\begin{bmatrix}
  0 & 1 \\
  1 & 0
\end{bmatrix} \in \mathrm{U}(2).
\end{equation}
Thus, $\mathsf{R}_j$ is non-free.
\end{proof}	
	
We further classify the $\mathrm{RU}(2)$-rectangles according to the positions of free rectangles.
	
\begin{definition}\label{def_SO3S2}
An $\mathrm{RU}(2)$-rectangle $\mathsf{R}_j$ is said to be of
\begin{enumerate}
	\item \emph{$\mathrm{SO}(3)$-type} if $\mathsf{R}_{j-1}$ is free and there exists $k > j$ such that $\mathsf{R}_k$ is free;	
	\item \emph{$\mathrm{S}^2$-type} otherwise.
\end{enumerate}	
A rectangle of $\mathrm{SO}(3)$-type (resp. $\mathrm{S}^2$-type) is also called an \emph{$\mathrm{SO}(3)$-rectangle} (resp. an \emph{$\mathrm{S}^2$-rectangle}).
\end{definition}
	
We denote by $\#_{\mathrm{SO}(3)}$ and $\#_{\mathrm{S}^2}$ the numbers of $\mathrm{SO}(3)$-rectangles and $\mathrm{S}^2$-rectangles, respectively. Since every $\mathrm{RU}(2)$-rectangle is of exactly one of these two types, we have
$$
	\#_2 = \#_{\mathrm{SO}(3)} + \#_{\mathrm{S}^2}.
$$

We are now ready to state the main theorem of this section.

\begin{theorem}\label{theorem_main}
Suppose that $\lambda$ is given as in \eqref{equ_choiceoflambdaGr2n}.
Let $\mathbf{u}$ lie in the relative interior of a face $f$ of $\Delta_\lambda$.
If the induced $\mathrm{T}_\mathrm{eff}$-action on the Gelfand--Zeitlin fiber $\Phi_\lambda^{-1}(\mathbf{u})$ is free, then the quotient is diffeomorphic to
\begin{equation}\label{equ_diffeomorphismsmain}
	\Phi_\lambda^{-1}(\mathbf{u})/\mathrm{T}_\mathrm{eff} \simeq \mathrm{SO}(3)^{\#_{\mathrm{SO}(3)}} \times (\mathrm{S}^2)^{\#_{\mathrm{S}^2}} \times (\mathrm{S}^1)^{\#_1-n+1+\#_{\mathrm{SO}(3)}+2\#_{\mathrm{S}^2}}.
\end{equation}
\end{theorem}
	
\begin{remark}
Theorem~\ref{theorem_main} recovers Bouloc's description \cite{Bou18} via the correspondence established by Hausmann and Knutson \cite{HK97} between caterpillar bending systems and residual Gelfand--Zeitlin systems.
\end{remark}

As a corollary, we obtain a description of the quotients of Gelfand--Zeitlin fibers by the maximal torus for $\mathcal{F}\ell(1,2,n-1)$. Suppose that 
$$
\mu = (\mu_1 > \mu_2 > \mu_3 = \cdots = \mu_{n-1})
$$ 
so that $\mathcal{O}_\mu \simeq \mathcal{F}\ell(1, 2, n-1)$. Define
$$
\lambda \coloneqq (\lambda_1 = \lambda_2 > \lambda_3 = \dots = \lambda_n) \,\, \mbox{ where $\lambda_1 = \lambda_2 = \mu_1$ and $\lambda_3 = \dots = \lambda_n = \mu_3$}
$$
so that $\mathcal{O}_\lambda \simeq \mathrm{Gr}(2, n)$. Let $\mathrm{T}_\mathrm{eff}$ and $\mathrm{T}_\mathrm{eff}^\prime$ denote the maximal tori of $\mathrm{U}(n-1)$ and $\mathrm{U}(n)$ modulo their diagonal $\mathrm{S}^1$ subgroups, respectively. 

Let $\mathbf{u} = (u_{a,b}) \in \Delta_{\mu}$. Suppose that the induced $\mathrm{T}_\mathrm{eff}$-action on $\Phi_\mu^{-1}(\mathbf{u}) (\subseteq \mathcal{O}_\mu)$ is free. Our goal is to determine the diffeomorphism type of the quotient $\Phi_\mu^{-1}(\mathbf{u})/\mathrm{T}_\mathrm{eff}$ by relating it to the quotient  $\Phi^{-1}_\lambda (\mathbf{u}^\prime) / \mathrm{T_\mathrm{eff}^\prime}$ where $\mathbf{u}^\prime = (u^\prime_{a,b}) \in \Delta_\lambda$ is defined by
\begin{equation}\label{equ_uabprime}
u^\prime_{a,b} \coloneqq 
\begin{cases}
u_{a,b} &\mbox{if $(a,b) \neq (2,n-2)$}\\
\mu_2 &\mbox{if $(a,b) = (2,n-2)$.}
\end{cases} 
\end{equation}

\begin{corollary}\label{corollary_main}
Suppose that $\mu = (\mu_1 > \mu_2 > \mu_3 = \cdots = \mu_{n-1})$ and
$$
\lambda = (\lambda_1 = \lambda_2 > \lambda_3 = \dots = \lambda_n) \,\, \mbox{ where $\lambda_1 = \lambda_2 = \mu_1$ and $\lambda_3 = \dots = \lambda_n = \mu_3$}.
$$
Let $\mathrm{T}_\mathrm{eff}$ and $\mathrm{T}_\mathrm{eff}^\prime$ denote the maximal tori of $\mathrm{U}(n-1)$ and $\mathrm{U}(n)$ modulo their diagonal $\mathrm{S}^1$ subgroups, respectively.
Let $\mathbf{u} \in \Delta_{\mu}$ and let $\mathbf{u}^\prime$ be defined as in~\eqref{equ_uabprime}. If the induced $\mathrm{T}_\mathrm{eff}$-action on $\Phi_\mu^{-1}(\mathbf{u})$ is free, then the induced $\mathrm{T}_\mathrm{eff}^\prime$-action on $\Phi_{\lambda}^{-1}(\mathbf{u^\prime})$ is also free. Moreover, the corresponding quotients are diffeomorphic
$$
\Phi_\mu^{-1}(\mathbf{u})/\mathrm{T}_\mathrm{eff} \simeq \Phi_{\lambda}^{-1}(\mathbf{u}^\prime)/\mathrm{T}_\mathrm{eff}^\prime.
$$
\end{corollary}

In Sections~\ref{sec_charfreenonfree} and~\ref{blockdecomnonfreerec}, we collect preliminary results needed for the proof of Theorem~\ref{theorem_main}. The proof is given in Section~\ref{proofofmainGr2n}. Before proceeding to the next subsection, we present examples illustrating Theorem~\ref{theorem_main}.
	
\begin{example} 
Let $\lambda = (9, 9, 0, 0, 0, 0, 0, 0 ,0)$ and $\mathcal{O}_\lambda \simeq \mathrm{Gr}(2, 9)$. Consider the four admissible diagrams $\Gamma_1, \dots, \Gamma_4$ depicted in Figure~\ref{fig_twoexamplesactionsimple2}. For each $i = 1, \dots, 4$, let $f_i$ be the face corresponding to $\Gamma_i$ and let $\mathbf{u}_i$ be a point in the relative interior of $f_i$. In the figure, red and yellow rectangles are non-free rectangles and blue rectangles are free rectangles. 

For $\Gamma_1$, the rectangles $\mathsf{R}_1$ and $\mathsf{R}_2$ are non-free and $\mathsf R_3$ is free, so both $\mathsf{R}_1$ and $\mathsf{R}_2$ are of $S^2$-type. For $\Gamma_2$, the rectangle $\mathsf{R}_2$ is non-free and its two neighbors are free, so $\mathsf{R}_2$ is of $\mathrm{SO}(3)$-type. By Theorem~\ref{theorem_main}, we have
$$
\begin{cases}
\Phi^{-1}_\lambda(\mathbf{u}_1) / \mathrm{T}_\mathrm{eff} \simeq \mathrm{S}^2 \times \mathrm{S}^2, \,\,\, \Phi^{-1}_\lambda(\mathbf{u}_2) / \mathrm{T}_\mathrm{eff} \simeq \mathrm{SO}(3) \\
\Phi^{-1}_\lambda(\mathbf{u}_3) / \mathrm{T}_\mathrm{eff} \simeq \mathrm{S}^2 \times \mathrm{S}^2, \,\,\, \Phi^{-1}_\lambda(\mathbf{u}_4) / \mathrm{T}_\mathrm{eff} \simeq \mathrm{SO}(3) \times \mathrm{S}^2 \times \mathrm{S}^1.
\end{cases}
$$
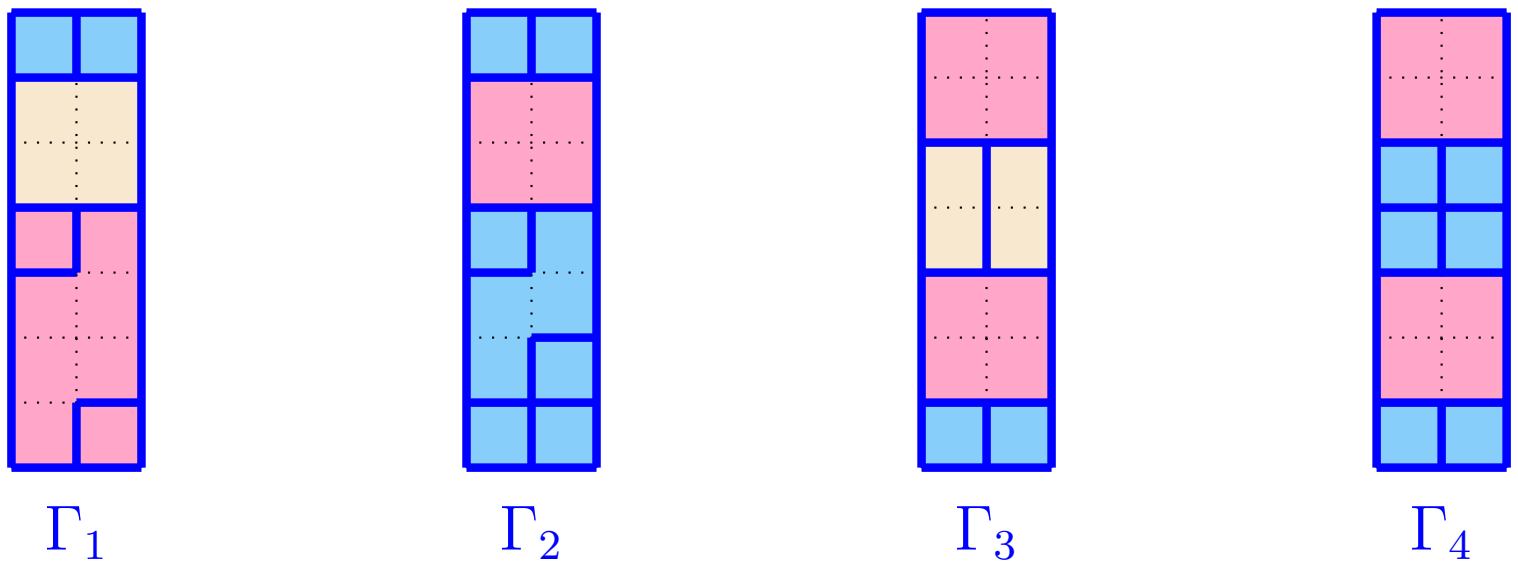
\begin{figure}[h]
\begin{center}
\vspace{-0.2cm}
\begin{tikzpicture}[scale=0.43]
\def\temp{0}

\fill[carnationpink] (0+\temp,0) rectangle (2+\temp,4);
\fill[champagne] (0+\temp,4) rectangle (2+\temp,6);
\fill[lightskyblue] (0+\temp,6) rectangle (2+\temp,7);

\draw[thin, dotted] (0+\temp,0) grid (2+\temp,7);

\node at (1+\temp, -1) {${\color{blue}\Gamma_1}$};

\draw[blue, ultra thick] (0+\temp,0) -- (0+\temp,7);
\draw[blue, ultra thick] (2+\temp,0) -- (2+\temp,7);
\draw[blue, ultra thick] (1+\temp,0) -- (1+\temp,1);
\draw[blue, ultra thick] (1+\temp,3) -- (1+\temp,4);
\draw[blue, ultra thick] (1+\temp,6) -- (1+\temp,7);

\draw[blue, ultra thick] (0+\temp,0) -- (2+\temp,0);
\draw[blue, ultra thick] (1+\temp,1) -- (2+\temp,1);
\draw[blue, ultra thick] (0+\temp,3) -- (1+\temp,3);
\draw[blue, ultra thick] (0+\temp,4) -- (2+\temp,4);
\draw[blue, ultra thick] (0+\temp,6) -- (2+\temp,6);
\draw[blue, ultra thick] (0+\temp,7) -- (2+\temp,7);

\def\temp{7}

\fill[lightskyblue] (0+\temp,0) rectangle (2+\temp,4);
\fill[carnationpink] (0+\temp,4) rectangle (2+\temp,6);
\fill[lightskyblue] (0+\temp,6) rectangle (2+\temp,7);

\draw[thin, dotted] (0+\temp,0) grid (2+\temp,7);

\node at (1+\temp, -1) {${\color{blue}\Gamma_2}$};

\draw[blue, ultra thick] (0+\temp,0) -- (0+\temp,7);
\draw[blue, ultra thick] (2+\temp,0) -- (2+\temp,7);
\draw[blue, ultra thick] (1+\temp,0) -- (1+\temp,2);
\draw[blue, ultra thick] (1+\temp,3) -- (1+\temp,4);
\draw[blue, ultra thick] (1+\temp,6) -- (1+\temp,7);

\draw[blue, ultra thick] (0+\temp,0) -- (2+\temp,0);
\draw[blue, ultra thick] (0+\temp,1) -- (2+\temp,1);
\draw[blue, ultra thick] (1+\temp,2) -- (2+\temp,2);
\draw[blue, ultra thick] (0+\temp,3) -- (1+\temp,3);
\draw[blue, ultra thick] (0+\temp,4) -- (2+\temp,4);
\draw[blue, ultra thick] (0+\temp,6) -- (2+\temp,6);
\draw[blue, ultra thick] (0+\temp,7) -- (2+\temp,7);

\def\temp{14}

\fill[lightskyblue] (0+\temp,0) rectangle (2+\temp,1);
\fill[carnationpink] (0+\temp,1) rectangle (2+\temp,3);
\fill[champagne] (0+\temp,3) rectangle (2+\temp,5);
\fill[carnationpink] (0+\temp,5) rectangle (2+\temp,7);

\draw[thin, dotted] (0+\temp,0) grid (2+\temp,7);

\node at (1+\temp, -1) {${\color{blue}\Gamma_3}$};

\draw[blue, ultra thick] (0+\temp,0) -- (0+\temp,7);
\draw[blue, ultra thick] (2+\temp,0) -- (2+\temp,7);
\draw[blue, ultra thick] (1+\temp,0) -- (1+\temp,1);
\draw[blue, ultra thick] (1+\temp,3) -- (1+\temp,5);

\draw[blue, ultra thick] (0+\temp,0) -- (2+\temp,0);
\draw[blue, ultra thick] (0+\temp,1) -- (2+\temp,1);
\draw[blue, ultra thick] (0+\temp,3) -- (2+\temp,3);
\draw[blue, ultra thick] (0+\temp,5) -- (2+\temp,5);
\draw[blue, ultra thick] (0+\temp,7) -- (2+\temp,7);

\def\temp{21}

\fill[lightskyblue] (0+\temp,0) rectangle (2+\temp,1);
\fill[carnationpink] (0+\temp,1) rectangle (2+\temp,3);
\fill[lightskyblue] (0+\temp,3) rectangle (2+\temp,5);
\fill[carnationpink] (0+\temp,5) rectangle (2+\temp,7);

\draw[thin, dotted] (0+\temp,0) grid (2+\temp,7);

\node at (1+\temp, -1) {${\color{blue}\Gamma_4}$};

\draw[blue, ultra thick] (0+\temp,0) -- (0+\temp,7);
\draw[blue, ultra thick] (2+\temp,0) -- (2+\temp,7);
\draw[blue, ultra thick] (1+\temp,0) -- (1+\temp,1);
\draw[blue, ultra thick] (1+\temp,3) -- (1+\temp,5);

\draw[blue, ultra thick] (0+\temp,0) -- (2+\temp,0);
\draw[blue, ultra thick] (0+\temp,1) -- (2+\temp,1);
\draw[blue, ultra thick] (0+\temp,3) -- (2+\temp,3);
\draw[blue, ultra thick] (0+\temp,4) -- (2+\temp,4);]
\draw[blue, ultra thick] (0+\temp,5) -- (2+\temp,5);
\draw[blue, ultra thick] (0+\temp,7) -- (2+\temp,7);

\end{tikzpicture}
\vspace{-0.2cm}
\caption{Four examples of admissible diagrams of $\mathrm{Gr}(2,9)$.}\label{fig_twoexamplesactionsimple2}
\end{center}
\vspace{-0.1cm}
\end{figure}
\end{example}

\subsection{Characterization of free and non-free rectangles}\label{sec_charfreenonfree}
	
In this subsection, we provide a combinatorial criterion for determining whether a rectangle is free or non-free. For each rectangle $\mathsf{R}_j$, let $\mathcal{E}_j$ denote the product of the factors $\mathcal{F}(\mathsf{B})$, defined in~\eqref{equ_associatedFj}, over all blocks $\mathsf{B}$ contained in $\mathsf{R}_j$. Then $\mathcal{E}_j$ is diffeomorphic to one of the following spaces$\colon$
$$
\mathcal{E}_j \simeq
\begin{cases}
	\mathrm{U}(2) \times \mathrm{U}(1)^{t+s}, & \text{if $\mathsf{R}_j = \mathsf{R}(2)_s^t$},\\
	\mathrm{U}(1)^{\ell}, & \text{otherwise},
\end{cases}
$$
where $\ell$ denotes the number of $\mathrm{U}(1)$-blocks contained in $\mathsf{R}_j$.

By Lemma~\ref{lemma_RU2notfree}, every $\mathrm{RU}(2)$-rectangle is non-free. From now on, we assume that $\mathsf{R}_j$ is not of $\mathrm{RU}(2)$-type. Suppose that the interior of $\mathsf{R}_j$ intersects precisely the diagonals $\delta_\alpha, \ldots, \delta_{\beta-1}$. 
Then 
$$
\mathcal{E}_j \simeq \mathrm{U}(1)^{\ell} = \{ (\zeta_1, \dots, \zeta_{\ell}) \mid \zeta_i \in \mathrm{U}(1) \mbox{ for $i = 1, \dots, \ell$} \}.
$$
It follows from~\eqref{equ_Tactions2} that for each $i = 1, \dots, \ell$, the induced $\mathrm{T}^\beta_\alpha$-action on the $i$-th component $\zeta_i$ is given by multiplication by  $e^{\sqrt{-1} (\theta_{\alpha_i} - \theta_{\beta_i})}$ for some $(\alpha_i, \beta_i)$ satisfying $\alpha \leq \alpha_i < \beta_i \leq \beta$.  	

To determine whether $\mathsf{R}_j$ is free or non-free, we associate a quiver $\mathsf{Q}(\mathsf{R}_j)$ with $\mathsf{R}_j$ by the following procedure.
\begin{enumerate}
\item Draw $(\beta - \alpha + 1)$ vertices labeled $(\alpha, \alpha+1, \dots, \beta)$.
\item For each ordered pair of distinct vertices $(\alpha_i, \beta_i)$, draw a single arrow $\alpha_i \to \beta_i$ if there exists a coordinate $\zeta_k$ with $D_{\boldsymbol \theta}* \zeta_k = e^{\sqrt{-1}(\theta_{\alpha_i} - \theta_{\beta_i})} \zeta_k$.
\end{enumerate}

\begin{figure}[h]
	\centering
	\begin{subfigure}{0.15\textwidth} 
\[
\begin{tikzpicture}[scale=0.42]
\def\tempa{0}
\def\temp{7}
\fill[lightskyblue] (0+\temp,0-\tempa) rectangle (1+\temp,1-\tempa);
\fill[lightskyblue] (0+\temp,1-\tempa) rectangle (1+\temp,3-\tempa);
\fill[lightskyblue] (0+\temp,3-\tempa) rectangle (1+\temp,5-\tempa);

\fill[carnationpink] (1+\temp,0-\tempa) rectangle (2+\temp,3-\tempa);
\fill[carnationpink] (1+\temp,3-\tempa) rectangle (2+\temp,5-\tempa);

\draw[thin, dotted] (0+\temp,0) grid (2+\temp,5);

\draw[red, thick] (-0.5+\temp,1.5) -- (1.5+\temp,-0.5);
\draw[red, thick] (0.5+\temp,5.5) -- (2.5+\temp,3.5);

\node at (2.2+\temp, -0.8) {${\color{red}\delta_{\alpha}}$};
\node at (3.3+\temp, 2.8) {${\color{red}\delta_{\alpha+5}}$};
\node at (3.4+\temp, 3) {$\vphantom{a}$};

\node at (-1+\temp, 2.5) {${\color{blue}\mathsf{R}}$};

\draw[blue, ultra thick] (0+\temp,0) -- (0+\temp,5);
\draw[blue, ultra thick] (1+\temp,0) -- (1+\temp,5);
\draw[blue, ultra thick] (2+\temp,0) -- (2+\temp,5);

\draw[blue, ultra thick] (0+\temp,0) -- (2+\temp,0);
\draw[blue, ultra thick] (0+\temp,5) -- (2+\temp,5);
\draw[blue, ultra thick] (0+\temp,2) -- (1+\temp,2);
\draw[blue, ultra thick] (0+\temp,3) -- (2+\temp,3);

\draw[blue, ultra thick] (0+\temp,0) -- (2+\temp,0);
\draw[blue, ultra thick] (2+\temp,0) -- (2+\temp,3);
\draw[blue, ultra thick] (2+\temp,3) -- (1+\temp,3);
\draw[blue, ultra thick] (1+\temp,3) -- (1+\temp,1);
\end{tikzpicture}
\]
	\end{subfigure}
	\vspace{1em} 
	\begin{subfigure}{0.8\textwidth} 
{\small
\[
\xymatrix{
\alpha \ar@[blue]@/^1.5pc/[rr] & \alpha+1   \ar@[red]@/_1.5pc/[rrr]& \alpha+2 \ar@[blue]@/^1.0pc/[r] & \alpha+3  \ar@[blue]@/^1.5pc/[rr] & \alpha+4 \ar@[red]@/_1.5pc/[rr]  & \alpha+5  & \alpha+6
}
\]
}
	\end{subfigure}
	\vspace{-0.5cm}
	\caption{The quiver $\mathsf{Q}(\mathsf{R})$ associated to the rectangle $\mathsf{R}$}\label{quiverrec} 
\end{figure}
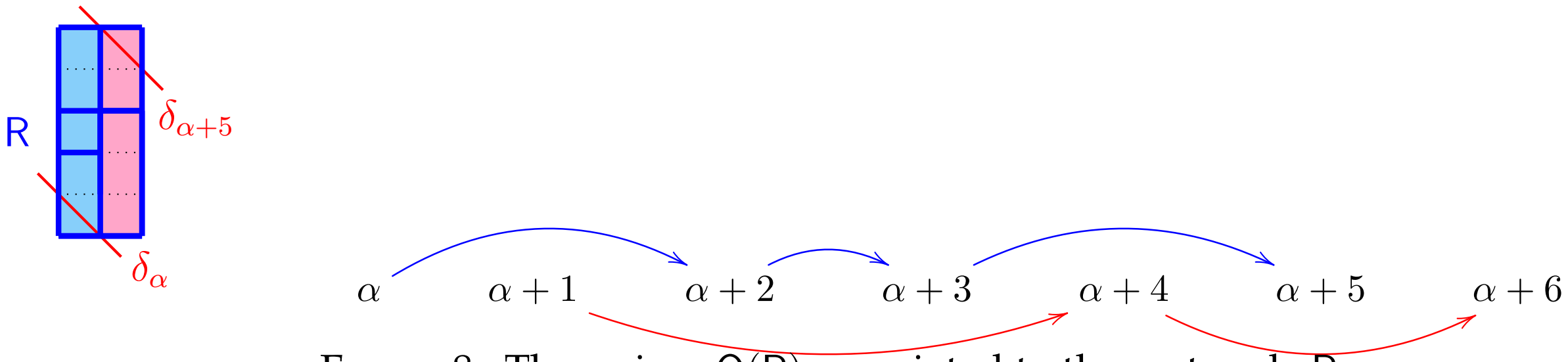

See Figure~\ref{quiverrec} for an example.

Let $\mathsf{G}(\mathsf{R}_j)$ denote the underlying undirected graph of $\mathsf{Q}(\mathsf{R}_j)$. 

\begin{lemma}
The underlying graph $\mathsf{G}(\mathsf{R}_j)$ of $\mathsf{Q}(\mathsf{R}_j)$ is connected if and only if $\mathsf{R}_j$ is free.
\end{lemma}

\begin{proof}
Assume that $\mathsf{G}(\mathsf{R}_j)$ is connected. For any two distinct vertices $a,b\in\{\alpha,\ldots,\beta\}$, choose a simple path $\gamma$ from $a$ to $b$. For each edge of $\gamma$, choose one coordinate whose weight corresponds to the associated arrow. Take the product of these coordinates, with exponent $1$ when the arrow agrees with the direction of traversal and $-1$ otherwise. The resulting product has weight $\theta_a-\theta_b$, that is, 
$$
D_{\boldsymbol{\theta}} * \zeta = e^{\sqrt{-1}(\theta_{a} - \theta_{b})} \zeta.
$$
Since the pair $(a,b)$ is arbitrary, any element of the stabilizer of the $\mathrm{T}_\alpha^\beta$-action must satisfy $e^{\sqrt{-1} \theta_\alpha} = e^{\sqrt{-1} \theta_{\alpha+1}} = \dots = e^{\sqrt{-1} \theta_\beta}$. Thus, $\mathsf{R}_j$ is free.

Conversely, suppose that $\mathsf{G}_1, \dots, \mathsf{G}_c$ are the connected components of $\mathsf{G}(\mathsf{R}_j)$. Then the stabilizer in the local torus of $\mathsf{R}_j$ consists of the phase assignments that are constant on each $\mathsf{G}_r$ and hence is isomorphic to $(\mathrm{S}^1)^c$. It equals the diagonal circle if and only if $c = 1$.
\end{proof}

\begin{corollary}\label{free-coor}
Suppose that $\mathsf{R}_j$ is free and $\mathcal{E}_j \simeq \mathrm{U}(1)^{\ell}$.
Then, for any pair of distinct indices $\alpha^\prime, \beta^\prime \in\{ \alpha, \dots, \beta \}$, there exist exponents $v_1, v_2, \dots, v_{\ell} \in \{-1, 0, 1\}$ such that the induced $\mathrm{T}^\beta_\alpha$-action on the product
$$
\eta \coloneqq \zeta_1^{v_1} \zeta_2^{v_2} \dots \zeta_{\ell}^{v_{\ell}} 		
$$ 
is given by
$$
D_{\boldsymbol{\theta}} *	\eta = e^{\sqrt{-1} \theta_{\alpha^\prime}} \, \eta \, e^{- \sqrt{-1} \theta_{\beta^\prime}}.
$$
\end{corollary}
	
\begin{corollary}\label{cor_unimodulartrans}
Suppose that $\mathsf{R}_j$ is free and $\mathcal{E}_j \simeq \mathrm{U}(1)^{\ell}$.
Set $\varsigma \coloneqq \beta - \alpha$.
Then there exists a $\mathrm{T}^{\beta}_\alpha$-equivariant diffeomorphism $\psi \colon \mathcal{E}_j \to \mathcal{E}_j$ equipped with the $\mathrm{T}^{\beta}_\alpha$-action on the codomain $\mathrm{U}(1)^{\ell}$ given by
$$
\mathrm{T}^{\beta}_\alpha \times \mathrm{U}(1)^{\ell} \longrightarrow \mathrm{U}(1)^{\ell}, \quad D_{\boldsymbol{\theta}} * (\eta_1, \dots, \eta_\ell) = (e^{\sqrt{-1} (\theta_\alpha - \theta_{\alpha+1})} \eta_1, \dots, e^{\sqrt{-1} (\theta_{\beta-1} - \theta_{\beta})} \eta_\varsigma, \eta_{\varsigma + 1}, \dots, \eta_{\ell}).
$$
In particular, the induced actions on the products $\zeta \coloneqq \eta_1 \eta_2 \dots \eta_{\varsigma-1} $ and $\eta \coloneqq  \eta_2 \eta_3 \dots \eta_{\varsigma}$ are given by
$$
D_{\boldsymbol{\theta}} * \zeta = e^{\sqrt{-1} (\theta_\alpha - \theta_{\beta-1})} \zeta \, \mbox{ and } \, D_{\boldsymbol{\theta}} * \eta = e^{\sqrt{-1} (\theta_{\alpha+1} - \theta_{\beta})} \eta.
$$
\end{corollary}

\subsection{Block decompositions of non-free rectangles}\label{blockdecomnonfreerec}

Suppose that $\mathsf{R}_j$ is non-free and is not of $\mathrm{RU}(2)$-type. To simplify the $\mathrm{T}$-action, we further decompose $\mathsf{R}_j$ into smaller rectangles.

We first introduce the notion of an $\mathrm{RU}(0)$-rectangle to deal with the case where $\mathsf{R}_j$ contains a  $\mathrm{U}(0)$-block. A $\mathrm{U}(0)$-block can occur only in an end rectangle, so $j \in \{1, \nu\}$. Since $\mathsf{R}_j$ is non-free whereas the action on the entire fiber is free, $\nu \ge 2$. If $j=1$ (respectively, $j=\nu$), then the $\mathrm{U}(0)$-block has the following form:
$$
\mathsf{I}_0^s = \bigcup_{i=1}^s \square^{(2,i)} \quad \left( \mbox{resp. } \, \mathsf{I}_{n-s-2}^{n-2} = \bigcup_{i=0}^{s-1} \square^{(1,n-i-2)} \right)
$$
for some $s \in \mathbb{N}$. By an argument analogous to that in Lemma~\ref{lemma-rectangle}, this block must be supplemented by s $\mathrm{U}(1)$-blocks to form a rectangle. We define
$$
\mathsf{R}(0)^s_{0} \coloneqq \mathsf{I}_0^s \sqcup \bigsqcup_{i=1}^s \square^{(1,i)} \, \mbox{ and } \, \mathsf{R}(0)_{n-s-2}^{n-2} \coloneqq \mathsf{I}_{n-s-2}^{n-2}  \sqcup \bigsqcup_{i=0}^{s-1} \square^{(2,n-i-2)} 
$$
We call either of these rectangles an $\mathrm{RU}(0)$-rectangle, or say that it is of \emph{$\mathrm{RU}(0)$-type}.

Subdivide $\mathsf{R}_j$ by keeping each $\mathrm{RU}(1)$-rectangle and each $\mathrm{RU}(0)$-rectangle intact and merging each maximal contiguous collection of the remaining blocks into a single rectangle. This gives a unique decomposition into rectangles
$$
\mathsf{R}_{j,1}, \dots, \mathsf{R}_{j,\sigma_j},
$$
indexed from bottom to top. Note that each rectangle $\mathsf{R}_{j,k}$ is one of the following$\colon$ 
\begin{enumerate}
	\item a single $\mathrm{RU}(1)$-rectangle (cf. Definition~\ref{def_RU(r)rec}). 
	\item a single $\mathrm{RU}(0)$-rectangle, or 
	\item a rectangle that is neither $\mathrm{RU}(0)$-type nor $\mathrm{RU}(1)$-type. 
\end{enumerate} 

Suppose that the interior of $\mathsf{R}_{j,k}$ intersects precisely the diagonals $\delta_\alpha, \dots, \delta_{\beta-1}$. Let $\mathcal{E}_{j,k} \coloneqq \mathcal{F}(\mathsf{R}_{j,k})$ be the product of the factors $\mathcal{F}(\mathsf{B})$, defined in~\eqref{equ_associatedFj}, over all blocks $\mathsf{B}$ contained in $\mathsf{R}_{j,k}$. Since $\mathsf{R}_{j}$ contains no $\mathrm{U}(2)$-block we have  
$$
\mathcal{E}_{j,k} \simeq \mathrm{U}(1)^{\ell} = \{ (\zeta_1, \dots, \zeta_{\ell}) \mid \zeta_i \in \mathrm{U}(1) \mbox{ for $i = 1, \dots, \ell$} \}
$$
where $\ell$ is the number of $\mathrm{U}(1)$-blocks contained in $\mathsf{R}_{j,k}$. 
	
We define the quiver $\mathsf{Q}(\mathsf{R}_{j,k})$ in the same way as $\mathsf{Q}(\mathsf{R}_{j})$. Let $\mathsf{G}(\mathsf{R}_{j,k})$ denote the underlying undirected graph of $\mathsf{Q}(\mathsf{R}_{j,k})$.

\bigskip

\noindent \textbf{Case 1.} The rectangle $\mathsf{R}_{j,k}$ is a single $\mathrm{RU}(1)$-rectangle.

Note that $\mathsf{R}_{j,k}$ contains exactly one $N$-shaped block. After relabeling the coordinates if necessary, we may assume that $\zeta_1$ corresponds to the $\mathrm{U}(1)$-factor associated with this $N$-shaped block. The remaining coordinates $\zeta_2, \dots, \zeta_\ell$ correspond to the $\mathrm{U}(1)$ factors associated with the unit blocks in $\mathsf{R}_{j,k}$. Then, by~\eqref{equ_actionU1}, the $\mathrm{T}_\alpha^\beta$-actions on $\zeta_1$ and on $\zeta \coloneqq \zeta_2 \dots \zeta_\ell$ are given by
$$
D_{\boldsymbol{\theta}} * \zeta_1 = e^{\sqrt{-1} \theta_\alpha} \zeta_1 e^{-\sqrt{-1} \theta_\beta},\, D_{\boldsymbol{\theta}} * \zeta = e^{\sqrt{-1} \theta_{\alpha+1}} \zeta e^{-\sqrt{-1}\theta_{\beta-1}}.
$$
Here and below, we take an empty product to be $1$. For $\mathsf{R}(1)^0_0$, we have $\ell = 1$, so $\zeta = 1$. The corresponding quiver $\mathsf{Q}(\mathsf{R}_{j,k})$ is illustrated in Figure~\ref{figure7}.
{\small
\begin{figure}[h]
\[
\xymatrix{
\alpha \ar@/^1.5pc/[rrrrr] & \alpha+1 \ar@/_1.0pc/[r]& \alpha+2 \ar@/_1.0pc/[r] & \dots \ar@/_1.0pc/[r] & \beta - 1 & \beta
}
\]
\caption{The quiver $\mathsf{Q}(\mathsf{R}_{j,k})$ for an $\mathrm{RU}(1)$-rectangle.}\label{figure7}
\end{figure}
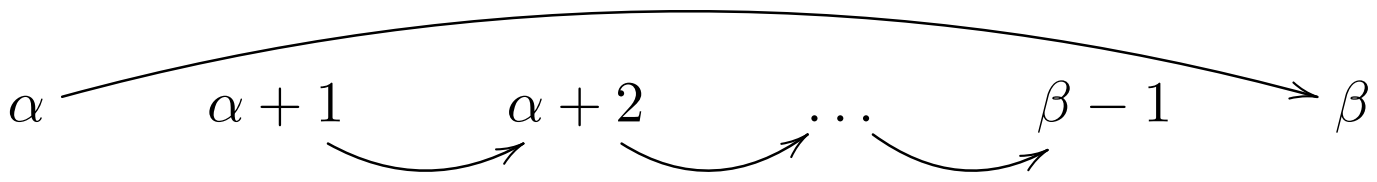
}

\bigskip

\noindent \textbf{Case 2.} The rectangle $\mathsf{R}_{j,k}$ is a single $\mathrm{RU}(0)$-rectangle. 

In this case, we have $s = \ell = \beta - \alpha - 1$. 

\begin{itemize}
\item
If $\mathsf{R}_{j,k} = \mathsf{R}(0)^s_{0}$, then $\alpha = 1$ and the $\mathrm{T}_1^\beta$-action on $\zeta \coloneqq \zeta_1 \dots \zeta_\ell$ is given by 
$$
D_{\boldsymbol{\theta}} * \zeta = e^{\sqrt{-1} \theta_1} \zeta e^{-\sqrt{-1} \theta_{\beta-1}}.
$$
\item
If $\mathsf{R}_{j,k} = \mathsf{R}(0)_{n-s-2}^{n-2}$, then $\beta = n$ and the $\mathrm{T}_\alpha^n$-action on $\zeta \coloneqq \zeta_1 \dots \zeta_\ell$ is given by 
$$
D_{\boldsymbol{\theta}} * \zeta = e^{\sqrt{-1} \theta_{\alpha +1}} \zeta e^{-\sqrt{-1} \theta_{\beta}}.
$$
\end{itemize}
The corresponding quivers $\mathsf{Q}(\mathsf{R}_{j,k})$ are illustrated in Figure~\ref{figure8}.
{\small
\begin{figure}[h]
\[
\xymatrix{
\mathsf{Q}(\mathsf{R}(0)^s_{0}) &&\alpha = 1 \ar@/^1.0pc/[r] & \alpha+1 \ar@/^1.0pc/[r]& \alpha+2 \ar@/^1.0pc/[r] & \dots \ar@/^1.0pc/[r] & \beta - 1 & \beta \\
\mathsf{Q}(\mathsf{R}(0)_{n-s-2}^{n-2}) &&\alpha & \alpha+1 \ar@/_1.0pc/[r]& \alpha+2 \ar@/_1.0pc/[r] & \dots \ar@/_1.0pc/[r] & \beta - 1 \ar@/_1.0pc/[r] & \beta = n
}
\]
\caption{The quivers associated with the two types of $\mathrm{RU}(0)$-rectangles.}\label{figure8}
\end{figure}
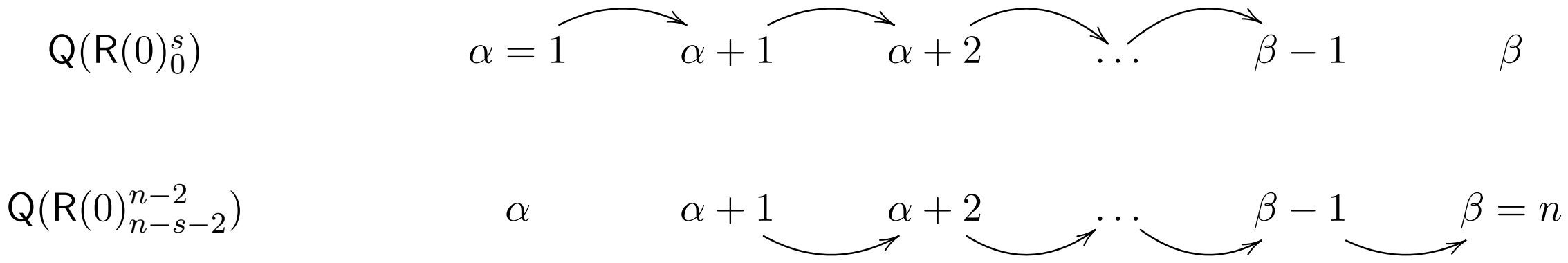
}

\bigskip

\noindent \textbf{Case 3.} The rectangle $\mathsf{R}_{j,k}$ is neither $\mathrm{RU}(0)$-type nor $\mathrm{RU}(1)$-type.

In this case, $\Gamma_f \cap \mathsf{R}_{j,k}$ contains the entire vertical segment separating the two columns of $\mathsf{R}_{j,k}$. Thus every block lies in either the left or the right column. Let $\zeta_1, \dots, \zeta_{\ell_1}$ denote the coordinates corresponding to the $\mathrm{U}(1)$-blocks in the left part and let $\eta_1, \dots, \eta_{\ell_2}$ denote the coordinates corresponding to the $\mathrm{U}(1)$-blocks in the right part. See Figure~\ref{quiverrec} as an example of the corresponding quiver in this case. Set
$$
\zeta \coloneqq \zeta_1 \cdots \zeta_{\ell_1}, \, \mbox{ and } \, \eta \coloneqq \eta_1 \cdots \eta_{\ell_2}.
$$
Then, by~\eqref{equ_actionU1}, the $\mathrm{T}_\alpha^\beta$-actions on $\zeta$ and $\eta$ are given by
$$
D_{\boldsymbol{\theta}} * \zeta = e^{\sqrt{-1} \theta_\alpha} \zeta e^{-\sqrt{-1} \theta_{\beta-1}},\quad D_{\boldsymbol{\theta}}* \eta = e^{\sqrt{-1} \theta_{\alpha+1}} \eta e^{-\sqrt{-1}\theta_{\beta}}.
$$

Suppose that $\mathsf{R}_j$ is non-free, is not of $\mathrm{RU}(2)$-type, and contains no $\mathrm{U}(0)$-blocks. Observe that the freeness of the $\mathrm{T}_{\mathrm{eff}}$-action on the fiber implies that every vertex of $\mathsf{G}(\mathsf{R}_{j,k})$ is connected to at least one of $\alpha$ and $\alpha+1$. Since $\mathsf{R}_{j}$ is non-free, every vertex is connected to exactly one of $\alpha$ or $\alpha+1$ (not both). Moreover, the presence of vertical line implies that each vertex $\alpha^\prime$ with $\alpha+1 < \alpha^\prime < \beta -1$ has exactly two incident arrows: one incoming and one outgoing. In addition, each of the vertices  $\alpha$ and $\alpha+1$ has exactly one outgoing arrow and each of the vertices $\beta-1$ and $\beta$ has exactly one incoming arrow. In Cases 1 and 3, every vertex other than the two terminal vertices has exactly one outgoing arrow. When consecutive pieces are glued along their two common vertices, each terminal vertex becomes an initial vertex of the next piece. Hence the same property holds for the entire rectangle $\mathsf{R}_j$.

\begin{proposition}\label{proposition_rjru2nonfree}
Suppose that $\mathsf{R}_j$ is non-free, is not of $\mathrm{RU}(2)$-type, and contains no $\mathrm{U}(0)$-blocks. Assume that the interior of $\mathsf{R}_{j}$ intersects precisely the diagonals $\delta_\alpha, \dots, \delta_{\beta-1}$. Then, for each $a \in \{\alpha,\ldots,\beta-2\}$, there is a unique coordinate $\zeta_{i(a)}$ among the $\mathrm{U}(1)$-factors of $\mathcal{E}_j$ whose weight has initial vertex $a$. More precisely, 
$$
D_{\boldsymbol \theta} * \zeta_{i(a)} = e^{\sqrt{-1}(\theta_a - \theta_{b(a)})} \zeta_{i(a)}
$$ 
for some $b(a)\in\{a+1,\ldots,\beta\}$.

\end{proposition}

\begin{corollary}\label{corollary_coordinatechange}
Suppose that $\mathsf{R}_j$ is non-free, is not of $\mathrm{RU}(2)$-type, and contains no $\mathrm{U}(0)$-blocks.
Assume that the interior of $\mathsf{R}_{j}$ intersects precisely the diagonals $\delta_\alpha, \dots, \delta_{\beta-1}$. 
Then there exist $\mathrm U(1)$-valued monomials $\zeta$ and $\eta$ in the coordinates of $\mathcal{E}_j$ such that the $\mathrm{T}^{\beta}_\alpha$-actions on them are given by one of the following two cases:
$$
\begin{cases}
D_{\boldsymbol{\theta}} * \zeta = e^{\sqrt{-1} \theta_\alpha} \zeta e^{-\sqrt{-1} \theta_\beta},\\
D_{\boldsymbol{\theta}} * \eta = e^{\sqrt{-1} \theta_{\alpha+1}} \eta e^{-\sqrt{-1} \theta_{\beta-1}},
\end{cases}
\quad \mbox{ or } \quad
\begin{cases}
D_{\boldsymbol{\theta}} * \zeta = e^{\sqrt{-1} \theta_\alpha} \zeta e^{-\sqrt{-1} \theta_{\beta-1}},\\
D_{\boldsymbol{\theta}} * \eta = e^{\sqrt{-1}\theta_{\alpha+1}} \eta e^{-\sqrt{-1}\theta_\beta}.
\end{cases}
$$
The first case occurs when the number of $\mathrm{RU}(1)$-rectangles in $\mathsf{R}_j$ is odd and the second when it is even.
\end{corollary}

\subsection{Proof of Theorem~\ref{theorem_main}}\label{proofofmainGr2n}

The goal of this subsection is to complete the proof of Theorem~\ref{theorem_main}.

We begin with two lemmas. Let $\mathsf{R}_j$ be an $\mathrm{RU}(2)$-rectangle. Then 
$$
\mathcal{E}_j \simeq \mathrm{U}(2) \times \mathrm{U}(1)^{t+s} 
$$
Write $\mathsf{R}_j = \mathsf{R}(2)^t_s$ as in~\eqref{equ_mathsfRrst} with the integer $k$ as in Definition~\ref{def_nrstb}. We denote the coordinates of the $\mathrm{U}(1)$-factors as follows. Let 
\begin{itemize}
	\item $\eta_1, \dots, \eta_s$ correspond to the blocks $\square^{(2,k-s+1)}, \dots, \square^{(2,k)}$,
	\item $\zeta_1,\dots,\zeta_t$ correspond to the blocks $\square^{(1,k+3)}, \dots, \square^{(1,k+t+2)}$.
\end{itemize}
Define a diffeomorphism
\begin{equation}\label{equ_diffeopsiU2}
\psi \colon \mathrm{U}(2) \times \mathrm{U}(1)^{t+s}
 \to \mathrm{U}(2) \times \mathrm{U}(1)^{t+s}, \quad
 (A, (\zeta_\bullet), (\eta_\bullet)) \longmapsto (A^\prime, (\zeta_\bullet), (\eta_\bullet)) 
\end{equation}
where
$$
A^\prime \coloneqq \mathrm{diag} \left(1, \prod_{j=1}^s \eta_j \right) A \, \mathrm{diag} \left(\prod_{j=1}^t \zeta_j, 1 \right)
$$
Consider the $\mathrm{T}$-action on the $\mathrm{U}(2)$-factor given by
\begin{equation}\label{equ_actionU12conv}
	\mathrm{T}\times\mathrm{U}(2)\longrightarrow\mathrm{U}(2), \quad
	D_{\boldsymbol{\theta}} * A = \mathrm{diag}(e^{\sqrt{-1} \theta_\alpha}, e^{\sqrt{-1} {\color{blue}\theta_{\alpha+1}}}) \, A \, \mathrm{diag}(e^{-\sqrt{-1} {\color{blue}\theta_{\beta-1}}}, e^{-\sqrt{-1} \theta_\beta}) 
\end{equation}
We then obtain the following lemma.

\begin{lemma}\label{lemma_U12domain}
Equip the domain of $\psi$ in~\eqref{equ_diffeopsiU2} with the action given by~\eqref{equ_actionU1} and~\eqref{equ_actionU12} and equip its codomain with the action given by~\eqref{equ_actionU1} and~\eqref{equ_actionU12conv}. Then $\psi$ is ${\mathrm T}_\alpha^\beta$-equivariant.
\end{lemma}

We now show that the freeness of the $\mathrm{T}_\mathrm{eff}$-action on the entire GZ fiber implies the existence of at least one free rectangle.

\begin{lemma}\label{at-least}
If the $\mathrm{T}_\mathrm{eff}$-action on $\Phi_\lambda^{-1}(\mathbf{u})$ is free, then at least one of the rectangles $\mathsf{R}_j$ is free.
\end{lemma}

\begin{proof}
Suppose on the contrary that every rectangle $\mathsf{R}_j$ is non-free. We will find a point in the fiber $\Phi^{-1}_\lambda(\mathbf{u}) \simeq \mathrm{U}(1)^{\#_1} \times \mathrm{U}(2)^{\#_2}$
at which the $\mathrm{T}_\mathrm{eff}$-action is not free. Consider the point $((1, \dots, 1), (J, \dots, J))$ where $J$ is defined in~\eqref{equ_Jmatrix}. We compute the stabilizer of this point for a contradiction.

At the chosen point, the stabilizer equations require the phases at the endpoints of each edge in the quivers associated with rectangles consisting of $\mathrm{U}(1)$-blocks and $\mathrm{U}(0)$-blocks to agree. For each $\mathrm{RU}(2)$-rectangle, the equations are
$$
e^{\sqrt{-1} \theta_\alpha} = e^{\sqrt{-1} \theta_\beta} \, \mbox{ and } \, e^{\sqrt{-1} \theta_{\alpha+1}} = e^{\sqrt{-1}\theta_{\beta-1}}
$$

By the descriptions in Sections~\ref{sec_charfreenonfree} and~\ref{blockdecomnonfreerec}, the graph determined by the phase equalities has two connected components on each non-free piece. At each common interface, the two shared vertices lie in distinct components of each of the two adjacent pieces. Thus, at each step, the two components of the next piece are glued to distinct components of the union formed so far and hence the resulting graph still has exactly two connected components with vertex sets $V_1$ and $V_2$ giving the partition
$$
\{1, \dots, n\} = V_1\sqcup V_2.
$$ 

By taking the phases $\theta_\bullet$'s to take an independent constant value on each of $V_1$ and $V_2$, we obtain a subgroup $K \simeq \mathrm{S}^1\times \mathrm{S}^1$ of the stabilizer of the chosen point in $\mathrm{T}$. Its image in $\mathrm{T}_\mathrm{eff}$ is $K / \operatorname{diag}(\mathrm{S}^1) \simeq \mathrm{S}^1$, contradicting the freeness of the $\mathrm{T}_\mathrm{eff}$-action.
\end{proof}

We now prove the main theorem of this section.

\begin{proof}[Proof of Theorem~\ref{theorem_main}]
By Lemma~\ref{at-least}, there exists at least one free rectangle. Let
\begin{itemize}
\item $m \coloneqq \max \{ j \in \{1, 2, \dots, \nu \} \mid \mbox{ $\mathsf{R}_j$ is a free rectangle} \}$ and 
\item $\mathfrak{m} \coloneqq \max \{ i \in \{1, 2, \dots, n \} \mid \mbox{ the interior of $\mathsf{R}_m$ intersects $\mathsf{\delta}_i$} \} + 1$.
\end{itemize} 
By Lemma~\ref{lemma_RU2notfree}, the rectangle $\mathsf{R}_{m}$ is not of $\mathrm{RU}(2)$-type. For each element in $\mathrm{T}_{\mathrm{eff}}$, choose its unique representative $D_{\boldsymbol \theta} \in \mathrm{T}$ whose $\mathfrak{m}$-th diagonal entry is $1$, and write $\theta_{\mathfrak{m}}=0$. This identifies $\mathrm T_{\mathrm{eff}}$ with $(\mathrm{S}^1)^{n-1}$.  

If $\#_2=0$, then $\Phi_\lambda^{-1}(\mathbf{u}) \simeq \mathrm{U}(1)^{\#_1}$, so the conclusion follows from Proposition~\ref{only-U(1)}. From now on, we assume $\ell \coloneqq \#_2 \geq 1$.  We denote the $\mathrm{RU}(2)$-rectangles ordered from bottom to top by 
\begin{equation}\label{equ_rk1rkell}
\mathsf{R}_{k_1}, \dots, \mathsf{R}_{k_\ell}.
\end{equation}

We first treat the case $k_\ell < m$. For each $i \in \{1, \dots, \ell\}$, let $\alpha_i$ be the smallest index such that the diagonal $\delta_{\alpha_i}$ intersects the interior of the $i$-th $\mathrm{RU}(2)$-rectangle $\mathsf{R}_{k_i}$. We define
$$	
	\mathscr{I}{(k_i)} \coloneqq 
	\begin{cases}
	\{\alpha_{i} + 1\} &\mbox{if $\mathsf{R}_{k_i}$ is of $\mathrm{SO}(3)$-type} \\
	 \{\alpha_i, \alpha_{i} + 1\} &\mbox{if $\mathsf{R}_{k_i}$ is of $\mathrm{S}^2$-type.}
	\end{cases}
$$

Set
$$
\mathscr{I}_2 \coloneqq \bigcup_{i=1}^{\ell} \mathscr{I}{(k_i)} \, \mbox{ and } \, \mathscr{I}_1 \coloneqq \{1, \dots, \mathfrak{m}-1, \mathfrak{m}+1, \dots, n\} \setminus \mathscr{I}_2. 
$$
For $j = 1,2$, define
$$
\mathrm{T}_{\mathscr{I}_j} \coloneqq \prod_{\alpha \in \mathscr{I}_j} \mathrm{T}^{\alpha}_{\alpha}.
$$
Thus, $\mathrm{T}_\mathrm{eff} \simeq \mathrm{T}_{\mathscr{I}_1} \times \mathrm{T}_{\mathscr{I}_2}$. Since $\mathrm{T}_{\mathscr{I}_1}$ is a closed normal subgroup of $\mathrm{T}_\mathrm{eff}$, the quotient $\mathrm{T}_\mathrm{eff} / \mathrm{T}_{\mathscr{I}_1}$ acts on $\Phi_\lambda^{-1}(\mathbf{u}) / \mathrm{T}_{\mathscr{I}_1}$. By the successive quotients and~\eqref{topologyofGZfiber2n}, we obtain 
\begin{equation}\label{equ_firstquotientstep1}
\Phi_{\lambda}^{-1}(\mathbf{u}) / \mathrm{T}_\mathrm{eff} \simeq (\mathrm{U}(1)^{\#_1} \times \mathrm{U}(2)^{\#_2}) /\mathrm{T}_\mathrm{eff} \simeq \bigl( (\mathrm{U}(1)^{\#_1} \times \mathrm{U}(2)^{\#_2}) / \mathrm{T}_{\mathscr{I}_1} \bigr) / \bigl(\mathrm{T}_\mathrm{eff} / \mathrm{T}_{\mathscr{I}_1} \bigr).
\end{equation}
Furthermore, by Lemma~\ref{lemma_U12domain}, we may assume that the $\mathrm{T}$-action on $\Phi_{\lambda}^{-1}(\mathbf{u})$ is given by~\eqref{equ_actionU1} on $\mathrm{U}(1)$-factors and by~\eqref{equ_actionU12conv} on $\mathrm{U}(2)$-factors.

We first compute the quotient $(\mathrm{U}(1)^{\#_1} \times \mathrm{U}(2)^{\#_2})  /\mathrm{T}_{\mathscr{I}_1}$. Write $(A_{k_1},\ldots,A_{k_\ell})$ for the $\mathrm U(2)$-coordinates corresponding to $\mathsf R_{k_1},\ldots,\mathsf R_{k_\ell}$. For this purpose, we construct a $\mathrm{T}_{\mathscr{I}_1} $-equivariant diffeomorphism 
\begin{equation}\label{equ_diffeocou2}
\mathrm{U}(1)^{\#_1} \times \mathrm{U}(2)^{\#_{2}} \longrightarrow \mathrm{U}(1)^{\#_1} \times \mathrm{U}(2)^{\#_{2}}, \quad ((\zeta), (A_{k_i})) \longmapsto ((\zeta), (A_{k_i}^\prime))
\end{equation}
where the domain is equipped with the $\mathrm{T}_{\mathscr{I}_1}$-action induced by the $\mathrm{T}$-action on the $\mathrm{U}(1)$-factors in~\eqref{equ_actionU1} and on the $\mathrm{U}(2)$-factors in~\eqref{equ_actionU12conv} and the codomain is equipped with the same action on $\mathrm{U}(1)$-factors in~\eqref{equ_actionU1} and the trivial action on the $\mathrm{U}(2)$-factors. 

To define the above diffeomorphism, we keep the $\mathrm{U}(1)$-factors unchanged and modify only the $\mathrm{U}(2)$-factors. We construct the new $\mathrm{U}(2)$-factors $(A_{k_i}^\prime)$ inductively, proceeding from $k_\ell$ down to $k_1$ as follows. For each $j$, we define a $(2 \times 2)$ matrix $C_j$ by the following rules$\colon$
\begin{enumerate}
\item If $\mathsf{R}_{j}$ is an $\mathrm{RU}(2)$-rectangle, then set $C_{j} \coloneqq A_{j}.$
\item If $\mathsf{R}_{j}$ is not an $\mathrm{RU}(2)$-rectangle for $k_1\leq j \leq m$, then set 
$$
C_{j} \coloneqq
\begin{cases}
 \mathrm{diag}(\zeta, \eta) &\mbox{if the $\mathrm{T}$-action on $\zeta$ is $e^{\sqrt{-1}(\theta_\alpha - \theta_{\beta-1})} \zeta$,}\\
 \mathrm{diag}(\zeta, \eta) J &\mbox{if the $\mathrm{T}$-action on $\zeta$ is $e^{\sqrt{-1}(\theta_\alpha - \theta_{\beta})} \zeta$.}\
 \end{cases}
$$
Here $\zeta$ and $\eta$ are the $\mathrm U(1)$-valued monomials given in Corollary~\ref{cor_unimodulartrans} if $\mathsf{R}_j$ is free and in Corollary~\ref{corollary_coordinatechange} if $\mathsf{R}_j$ is non-free. Here, $J$ denotes the anti-diagonal matrix defined in~\eqref{equ_Jmatrix}.
\end{enumerate}

This construction gives the sequence $(C_{k_1}, C_{k_1 +1}, \dots, C_m)$. Suppose that the interior of $\mathsf{R}_{j}$ intersects precisely the diagonals $\delta_\alpha, \dots, \delta_{\beta-1}$. Then the induced $\mathrm{T}$-action on $C_j$ is given by 
$$
D_{\boldsymbol{\theta}} * C_j = \mathrm{diag}(e^{\sqrt{-1} \theta_\alpha}, e^{\sqrt{-1} \theta_{\alpha+1}}) \, C_j \,  \mathrm{diag}(e^{-\sqrt{-1} \theta_{\beta-1}}, e^{-\sqrt{-1} \theta_{\beta}}).
$$
Also, observe that the interior of $\mathsf{R}_{j+1}$ intersects the diagonals $\delta_{\beta-1}, \dots, \delta_{\alpha^\prime -1}$ for some $\alpha^\prime (> \beta)$. Then the induced $\mathrm{T}$-action on $C_j C_{j+1}$ is given by
$$
D_{\boldsymbol{\theta}} * C_j C_{j+1} = \mathrm{diag}(e^{\sqrt{-1} \theta_\alpha}, e^{\sqrt{-1} \theta_{\alpha+1}}) \, C_j C_{j+1} \,  \mathrm{diag}(e^{-\sqrt{-1} \theta_{\alpha^\prime-1}}, e^{-\sqrt{-1} \theta_{\alpha^\prime}}).
$$

If $\mathsf{R}_j$ is free, by Corollary~\ref{free-coor}, we have a $\mathrm{U}(1)$-valued monomial $\chi_j$ satisfying 
\begin{equation}\label{equ_Dthetabetachi}
D_{\boldsymbol{\theta}} *  \chi_j = e^{\sqrt{-1}(\theta_{\beta-1} - \theta_{\beta})} \chi_j.
\end{equation}
For each index $k_i$ in~\eqref{equ_rk1rkell}, we define 
$$
A_{k_i}^\prime \coloneqq 
\begin{cases}
\mathrm{diag}(\chi^{-1}_{k_i-1},1) C_{k_i}  C_{k_i+1} \dots C_{m} \mathrm{diag}(\chi_m,1) &\mbox{if $\mathsf{R}_{k_i}$ is of $\mathrm{SO}(3)$-type,}  \\
C_{k_i}  C_{k_i+1} \dots C_{m} \mathrm{diag}(\chi_m,1) &\mbox{if $\mathsf{R}_{k_i}$ is of $\mathrm{S}^2$-type.}
\end{cases}
$$
Then the induced $\mathrm{T}$-action on $A_{k_i}^\prime$ is given by 
$$
D_{\boldsymbol{\theta}} * A_{k_i}^\prime = 
\begin{cases}
\mathrm{diag}(e^{\sqrt{-1} \theta_{\alpha_i+1}}, e^{\sqrt{-1} \theta_{\alpha_i+1}}) \, A_{k_i}^\prime &\mbox{if $\mathsf{R}_{k_i}$ is of $\mathrm{SO}(3)$-type,} \\
\mathrm{diag}(e^{\sqrt{-1} \theta_{\alpha_i}}, e^{\sqrt{-1} \theta_{\alpha_i+1}}) \, A_{k_i}^\prime &\mbox{if $\mathsf{R}_{k_i}$ is of $\mathrm{S}^2$-type.}
\end{cases}
$$
In particular, the $\mathrm{T}_{\mathscr{I}_1}$-action on $(A_{k_i}^\prime) \in \mathrm{U}(2)^{\#_2}$ is trivial. Since the change of variables is ``triangular", the map~\eqref{equ_diffeocou2} is a diffeomorphism. Moreover, by our construction, it is $\mathrm{T}_{\mathscr{I}_1} $-equivariant.

Next, we compute the quotient using the diffeomorphism in~\eqref{equ_diffeocou2}.  
Since the $\mathrm{T}_{\mathscr{I}_1}$-action on the $\mathrm{U}(2)^{\# 2}$-factor is trivial, the $\mathrm{T}_{\mathscr{I}_1}$-action on $\mathrm U(1)^{\#_1}$ is free, $|\mathscr{I}_1| \leq \#_1$, and Proposition~\ref{only-U(1)} yields
\begin{equation}\label{equ_firstquotientstep2}
	(\mathrm{U}(1)^{\#_1} \times \mathrm{U}(2)^{\#_2})  /\mathrm{T}_{\mathscr{I}_1} \simeq \mathrm{U}(1)^{\#_1} /\mathrm{T}_{\mathscr{I}_1} \times \mathrm{U}(2)^{\#_2}.
\end{equation}

Finally, we compute the quotient
$$
((\mathrm{U}(1)^{\#_1} / \mathrm{T}_{\mathscr{I}_1}) \times \mathrm{U}(2)^{\#_2}) / \mathrm{T}_{\mathscr{I}_2}
$$
We claim that the $\mathrm{T}_{\mathscr{I}_2}$-action on the $\mathrm{U}(1)^{\#_1-|\mathscr{I}_1|}$-factor is trivial. It suffices to show that each left translation on $\mathrm{U}(1)^{\#_1}$ induced by an element of $\mathrm T_{\mathscr I_2}$ is also induced by an element of $\mathrm{T}_{\mathscr{I}_1}$. Let 
$$
\rho \colon \mathrm{T} \longrightarrow \mathrm{U}(1)^{\#_1} \, \mbox{ given by $\rho(D_{\boldsymbol{\theta}}) = D_{\boldsymbol{\theta}} * (1,1, \dots, 1)$}  
$$ 
be the homomorphism defining the action by left translations. To show the above claim, it suffices to show that 
\begin{equation}\label{equ_rhotrho}
\rho ( \mathrm{T} ) =  \rho ( \mathrm{T}_{\mathscr{I}_1}).
\end{equation}
Since $\mathrm{T}_{\mathscr{I}_1}$ acts freely on $\mathrm{U}(1)^{\#_1}$, its image under $\rho$ is of dimension $|\mathscr{I}_1|$.  

For each rectangle $\mathsf{R}_j$, let $\rho_j$ be the projection of $\rho$ to the $\mathrm U(1)$-factors contained in $\mathsf{R}_j$. Since $\rho = (\rho_1, \dots, \rho_\nu)$, we have $\dim \rho(\mathrm{T}) \leq \sum_j \dim \rho_j (\mathrm{T})$. We estimate each term using the height of $\mathsf{R}_j$. Suppose that a rectangle $\mathsf{R}_j$ of height $h$. The local torus of $\mathsf{R}_j$ in Definition~\ref{free} has $(h+2)$ phase $\theta$-parameters and the diagonal circle acts trivially. 
\begin{enumerate}
\item If $\mathsf{R}_j$ is free, then it contributes at most $(h+1)$ to $\dim \rho(\mathrm{T})$.
\item If $\mathsf{R}_j$ is a non-free rectangle consisting of $\mathrm{U}(1)$-blocks and $\mathrm{U}(0)$-blocks, the stabilizer has dimension at least two. Therefore, $\mathsf{R}_j$ contributes at most $h$ to $\dim \rho(\mathrm{T})$.
\item If $\mathsf{R}_j$ is an $\mathrm{RU}(2)$-rectangle, then $\mathsf{R}_j$ contains exactly $(h - 2)$ unit blocks and hence $\mathsf{R}_j$ contributes at most $(h - 2)$ to $\dim \rho(\mathrm{T})$.
\end{enumerate} 

Let $f$ be the number of free rectangles. Since the height of the ladder diagram $\Gamma_\lambda$ is $(n-2)$, the sum of the heights of free rectangles and those of the non-free rectangles is equal to $(n-2)$. Since every free rectangle other than $\mathsf{R}_m$ is immediately followed by an $\mathrm{RU}(2)$-rectangle of $\mathrm{SO}(3)$-type, the number of free rectangles is $\#_{\mathrm{SO}(3)} + 1$ and 
$$
\dim \rho (\mathrm{T}) \leq n - 2 + f - 2 \#_2 = n - 1 - \#_{\mathrm{SO}(3)} - 2\#_{\mathrm S^2} = |\mathscr I_1|.
$$
Thus $\rho(\mathrm T_{\mathscr I_1})$ is a subtorus of $\rho(\mathrm T)$ of the same dimension and~\eqref{equ_rhotrho} follows as desired.

Since the $\mathrm{T}_{\mathscr{I}_2}$-action on the $\mathrm{U}(1)^{\#_1-|\mathscr{I}_1|}$-factor is trivial, we have 
$$
(\mathrm{U}(1)^{\#_1 - |\mathscr{I}_1|} \times \mathrm{U}(2)^{\#_2}) / \mathrm{T}_{\mathscr{I}_2} \simeq \mathrm{U}(1)^{\#_1 - |\mathscr{I}_1|} \times (\mathrm{U}(2)^{\#_2} / \mathrm{T}_{\mathscr{I}_2}).
$$
By Lemma~\ref{quotient}, we have
$$
\mathrm{U}(2)^{\#_2} /\mathrm{T}_{\mathscr{I}_2} \simeq \mathrm{SO}(3)^{\#_{\mathrm{SO}(3)}} \times (\mathrm{S}^2)^{\#_{\mathrm{S}^2}}.
$$
Since $|\mathscr{I}_1| = (n-1 - \#_{\mathrm{SO}(3)} - 2 \#_{\mathrm{S}^2})$, the desired diffeomorphism~\eqref{equ_diffeomorphismsmain} follows.

It remains to consider the case where $k_\ell > m$. For $m < j \leq k_\ell$, define $C_j$ by the same rules used for the rectangles below
$\mathsf{R}_m$. Let $\mathsf{R}_k$ be an $\mathrm{RU}(2)$-rectangle above $\mathsf{R}_m$. Such a rectangle is of $\mathrm{S}^2$-type. Denote its upper indices by $\beta_k-1$ and $\beta_k$, and set $\mathscr{I}(k) = \{\beta_k-1,\beta_k\}$. With $\theta_{\mathfrak{m}} = 0$, define
$$
B_k^\prime = \operatorname{diag}(\chi_m^{-1},1)\,C_{m+1}\cdots C_k.
$$
Then
$$
D_{\boldsymbol \theta} * B_k^\prime = B_k^\prime \operatorname{diag} \bigl( e^{-\sqrt{-1} \theta_{\beta_k-1}}, e^{-\sqrt{-1} \theta_{\beta_k}} \bigr).
$$
Keep the previous definitions of $\mathscr I(k)$ and $A_k^\prime$ for the $\mathrm{RU}(2)$-rectangles below $\mathsf R_m$, and use the new definitions of $\mathscr I(k)$ and $B_k^\prime$ above it. Redefine $\mathscr I_2$ as the union of all these sets. The lower substitutions are inverted from top to bottom and the upper substitutions from bottom to top so that they give rise to a diffeomorphism. Each upper $\mathrm U(2)$-factor is quotiented by right multiplication by its two residual circles, which gives rise to $\mathrm{S}^2$ by Lemma~\ref{quotient}. This completes the proof.
\end{proof}


\providecommand{\bysame}{\leavevmode\hbox to3em{\hrulefill}\thinspace}
\providecommand{\MR}{\relax\ifhmode\unskip\space\fi MR }
\providecommand{\MRhref}[2]{%
  \href{http://www.ams.org/mathscinet-getitem?mr=#1}{#2}
}
\providecommand{\href}[2]{#2}
	
\end{document}